\documentclass[11pt, reqno]{amsart}

\usepackage{amsmath, amsthm, amscd, amsfonts, amssymb, graphicx, color, mathtools, mathrsfs}
\usepackage[bookmarksnumbered, colorlinks, plainpages]{hyperref}
\usepackage{enumerate}
\usepackage{doi}
\usepackage{enumitem}
\usepackage{setspace}
\usepackage{multicol}
\usepackage[margin=1in]{geometry}
\usepackage{comment}
\usepackage{booktabs}
\usepackage{caption}
\usepackage{subcaption}
\usepackage{pgfplots}
\pgfplotsset{compat=1.18}
\usepgfplotslibrary{groupplots}
\usepackage{algorithm}

\newcounter{lititem}[subsection]

\theoremstyle{definition}
\newtheorem{theorem}{Theorem}[section]
\newtheorem{lemma}[theorem]{Lemma}
\newtheorem{proposition}[theorem]{Proposition}

\newtheorem{corollary}[theorem]{Corollary}

\newtheorem{remark}[theorem]{Remark}
\numberwithin{equation}{section}

\makeatletter
\let\c@algorithm\c@theorem

\@ifundefined{theHtheorem}{}{}
\makeatother

\newcommand{\bff}{\boldsymbol}

\newcommand{\dt}{\mathrm{d}t}

\newcommand{\dx}{\mathrm{d}x}
\newcommand{\ds}{\mathrm{d}s}

\newcommand{\norm}[2]{\left\|{#1}\right\|_{#2}}
\newcommand{\bnorm}[2]{\big\|{#1}\big\|_{#2}}
\newcommand{\inpro}[2]{\left\langle#1,#2\right\rangle}
\newcommand{\binpro}[2]{\bigl\langle#1,#2\bigr\rangle}

\newcommand{\D}{\mathrm{D}}

\allowdisplaybreaks

\begin{document}
	\setcounter{page}{1}
	
	\title[Sequential tangent-plane FEM for coupled stochastic heat flows]
	{Sequential tangent-plane finite element method for coupled stochastic heat flows with competitive interactions and $L^2$ constraints}
	
	\author[Agus L. Soenjaya]{Agus L. Soenjaya}
	\address{Institute of Analysis and Scientific Computing, TU Wien, Wiedner Hauptstrasse 8--10, 1040 Vienna, Austria}
	\email{\textcolor[rgb]{0.00,0.00,0.84}{agus.soenjaya@asc.tuwien.ac.at}}
	
	\thanks{\textbf{Acknowledgment.} This work is completed during the author's postdoctoral appointment at the Institute of Analysis and Scientific Computing of TU Wien, supported by the Austrian Science Fund (FWF) through the international project I6802 ``Functional error estimates for PDEs on unbounded domains'' (\href{https://doi.org/10.55776/I6802}{DOI: 10.55776/I6802}), led by Prof. Dirk Praetorius. The author is also supported by an Australian Mathematical Society Lift-off Fellowship.}
	
\begin{abstract}
	We study stochastic nonlocal heat flows with competitive interactions, componentwise $L^2$ constraints, and projected multiplicative noise. This problem is motivated by ground-state computations of multicomponent Bose--Einstein condensates, spatial segregation dynamics, and optimal spectral partitioning.
	Exploiting the component-wise convexity of the energy, we develop a sequential tangent-plane finite element method with an explicit normalized stochastic update. Each deterministic stage requires only a linear solve in the absence of self-interaction, or a strictly convex minimization otherwise.
	The scheme is uniquely solvable, preserves all norm constraints exactly, satisfies an energy dissipation identity, and is consistent with the discrete stationary equations.
	In dimensions $d\leq 3$, we establish global pathwise well-posedness
	and higher regularity on bounded domains admitting $H^2$ elliptic
	regularity, for initial data in $(H^2\cap H_0^1)^m$ and suitable
	coefficients. On convex polytopal domains, we derive optimal error
	estimates in both the deterministic and stochastic settings
	(in probability in the latter case), without mesh--time-step coupling conditions. Numerical experiments illustrate convergence and segregation dynamics, and demonstrate the potential of the scheme combined with intermittent diffusion for non-convex constrained energy minimization.
\end{abstract}

\maketitle

\section{Introduction}
\label{sec:introduction}

Nonlocal norm-preserving heat flows arise naturally as constrained gradient flows of energies on $L^2$-spheres. Results on their well-posedness, regularity, and long-time behavior have been established in the deterministic
setting~\cite{AntCanSha24,BawBrzMoh25,BrzHus24,CafLin09,MaChe09},
with related stochastic models studied in~\cite{BawBrzMoh26,BrzHus20,BrzHus26}.
An important application is the computation of ground states of
multicomponent Bose--Einstein condensates, whose stationary equations
describe standing-wave profiles with prescribed masses and corresponding chemical potentials~\cite{Bao04,BaoCai18,NorTavVer15}. Strong repulsive interactions may lead to spatial segregation~\cite{BerLinWeiZha13,Tim98}, connecting the underlying
variational problem to optimal spectral partitioning~\cite{ChaLinLinLin04,CafLin07,HelHofTer09}.
Beyond stationary-state computations, the corresponding gradient flows
are of interest in studying the evolution of spatial segregation and the associated interfacial dynamics~\cite{CafLin09,DuLin09,Sne15}.
Motivated by these analytical and computational problems, this paper studies competitively coupled gradient flows on a product of $L^2$-spheres with projected multiplicative noise. We establish solution regularity and develop a structure-preserving finite element method with optimal error estimates in both the
deterministic and stochastic settings.

\subsection{Model formulation and motivation}
\label{subsec:model}

To describe the problem considered in this paper, let
$\mathcal O\subset\mathbb R^d$, $d=1,2,3$, be a bounded domain,
let $m\geq 1$, and write $\bff u=(u_1,\ldots,u_m)$. For $\mu_i\geq 0$ and $\beta_{ij}=\beta_{ji}\geq0$, we consider the \emph{competitive Gross--Pitaevskii energy}:
\begin{equation}\label{eq:energy}
	\mathcal E(\bff u)
	\coloneq \frac12\sum_{i=1}^m
	\left(\norm{\nabla u_i}{L^2}^2+\inpro{V_i u_i}{u_i}\right)
	+\frac14\sum_{i=1}^m\mu_i\norm{u_i}{L^4}^4
	+\frac12\sum_{1\leq i<j\leq m}\beta_{ij}
	\int_{\mathcal O}u_i^2u_j^2\,\dx
\end{equation}
on $(H_0^1(\mathcal O))^m$, restricted to $\mathcal M^m$, where
\[ 
\mathcal M\coloneq \bigl\{v\in L^2(\mathcal O):\norm{v}{L^2}=1 \bigr\}.
\]
For $d\leq3$, all quartic terms are finite on $(H_0^1)^m$.
In this setting, $V_i$ represents the trapping potential, $\mu_i$ measures the repulsive self-interaction of component $i$, and $\beta_{ij}$ measures the repulsion between components $i$
and $j$. The unit $L^2$ norms represent the normalized prescribed masses of the individual components.
Each $V_i$ is a real-valued potential bounded from below. Replacing $V_i$ by $V_i+C_i$ adds the constant
$\frac12\sum_{i=1}^mC_i$ on $\mathcal M^m$ and leaves the constrained gradient unchanged. Therefore, we work with non-negative shifted potentials throughout the analysis.

For $v\in\mathcal M$, set $P_v f\coloneq f-\inpro{v}{f}v$.
The corresponding constrained gradient flow is
\begin{equation}\label{eq:intro-det}
	\partial_tu_i
	=-P_{u_i}\left[-\Delta u_i+V_i u_i+\mu_i u_i^3
	+u_i\sum_{\substack{j=1\\j\ne i}}^m\beta_{ij}u_j^2\right],
	\qquad i=1,\ldots,m,
\end{equation}
with homogeneous Dirichlet boundary conditions. Sufficiently regular
solutions preserve every component norm and satisfy
\begin{equation}\label{eq:energy-dissipation}
\frac{\mathrm d}{\mathrm dt}\mathcal E(\bff u(t))
=-\sum_{i=1}^m\norm{\partial_tu_i(t)}{L^2}^2.
\end{equation}
The stationary equations are
\[
-\Delta u_i+V_i u_i+\mu_i u_i^3
+u_i\sum_{\substack{j=1\\j\ne i}}^m\beta_{ij}u_j^2
=\lambda_i(\bff u)u_i,\qquad \norm{u_i}{L^2}=1,
\]
where $\lambda_i(\bff u)$, given explicitly by \eqref{eq:lambda},
is the \emph{nonlocal} Lagrange multiplier associated with the $i$th
$L^2$ constraint. In the Gross--Pitaevskii setting, a solution of the stationary
problem determines a standing wave with components $\psi_i(t,x)=\mathrm e^{-\mathrm i\lambda_i t}\,u_i(x)$, in a corresponding non-dimensionalization. A solution of the stationary
system need not, however, be a ground state. In particular, directly solving the nonlinear eigenvalue equations does not distinguish energy minimizers from other critical points. The energy dissipation property~\eqref{eq:energy-dissipation} motivates its use as an auxiliary relaxation in the computation of ground states, as in the imaginary-time method~\cite{Bao04,BaoDu04}.

A second application concerns the optimal spectral partition problem for the Dirichlet Laplacian, which seeks a partition of $\mathcal O$ into $m$ subdomains minimizing the sum of their first Dirichlet
eigenvalues. For $V_i=\mu_i=0$ and $\beta_{ij}=\beta$ for $i\ne j$, the energy \eqref{eq:energy} provides a penalty formulation of this problem: as $\beta\to\infty$, minimizers approach segregated
configurations satisfying $u_i u_j=0$ almost everywhere for $i\ne j$, and the limiting minimum energy equals one half of the optimal sum of eigenvalues~\cite{CafLin07}.
The corresponding gradient flow can be viewed as a diffuse-interface approximation of a constrained free-boundary evolution problem, avoiding explicit parametrization of the evolving
interfaces~\cite{BouBucOud09,CafLin09,DuLin09,DuZha11}.
For non-negative segregated initial data, the strong-competition limit yields a nonlocal heat flow into a singular target space~\cite{CafLin09}, for which free-interface regularity and strong convergence as $t\to\infty$ to a stationary configuration have been established~\cite{Sne15}.
Related partition problems arise in segregated multicomponent Bose--Einstein condensates~\cite{ChaLinLinLin04}, chemical segregation, quantum-dot arrays, and heat transfer~\cite{CybHol05}.

A further application concerns competitive multi-population mean field games arising, for instance, in models of residential segregation~\cite{AchBarCir17}. For quadratic Hamiltonians and linear density-dependent costs, the Hopf--Cole transformation reduces the two-population systems in~\cite{CarPorTon17,CirVer17} to normalized elliptic systems of the same form as the stationary equations associated with \eqref{eq:intro-det}, where $p_i=u_i^2$
is the spatial probability density of population $i$. The variational structure allows for the selection of energy-minimizing equilibria among possibly multiple solutions and connects these systems to optimal partition problems in the strong-competition limit~\cite{CarPorTon17}.

The non-convexity of the underlying constrained minimization problems
poses a significant computational challenge in these applications. Although the deterministic flow \eqref{eq:intro-det} dissipates energy, it may become trapped in
metastable configurations, as observed in multicomponent Bose--Einstein
condensates~\cite{KasYasTsu01,PuBig98}.
Stochastic perturbations provide a means of exploring energy landscapes
and escaping local minima or unstable critical
points~\cite{AluParZir85,FatKovVan10,HuLiLiLiu19,YanHuLi21,YuaGuLaiWen19}.
In our numerical experiments, we exploit this mechanism by alternating
stochastic exploration with deterministic relaxation to compute lower-energy partition configurations, as in intermittent diffusion methods~\cite{ChoYanZho13}.
For a related scalar heat equation with a single $L^2$ constraint,
the large deviation principle in~\cite{BrzHus26}
provides a framework for studying rare departures from deterministic
trajectories in the small-noise regime.

Motivated by these considerations, we introduce randomness through the potential terms of \eqref{eq:energy}, thereby perturbing the relative energetic costs of competing spatial configurations. We consider the following stochastic perturbation of~\eqref{eq:intro-det}:
\begin{equation}\label{eq:intro-spde}
	\mathrm du_i
	=-P_{u_i}\left[-\Delta u_i+V_i u_i+\mu_i u_i^3
	+u_i\sum_{\substack{j=1\\j\ne i}}^m\beta_{ij}u_j^2\right]\dt
	+P_{u_i}(g_i u_i)\circ\mathrm dW^i,
	\qquad i=1,\ldots,m,
\end{equation}
with $\bff u(0)=\bff u_0\in\mathcal M^m$.
Here, $W^1,\ldots,W^m$ are independent real-valued Brownian motions and $g_i=g_i(x)$ is a prescribed spatial noise profile.
The perturbation arises formally by replacing $V_i(x)$ with
$V_i(x)-g_i(x)\dot W^i(t)$ in \eqref{eq:intro-det}, while the projection ensures preservation of the prescribed componentwise masses. From a computational perspective, stochastic exploration followed by deterministic relaxation may facilitate the computation of lower-energy stationary states.

\subsection{Related work and main contributions}
\label{subsec:related-work}

In the deterministic setting, normalized gradient-flow methods
based on finite difference and spectral discretizations have been
developed for ground-state computations of Bose--Einstein
condensates~\cite{Bao04,BaoDu04}, while eigenvalue-based and splitting
schemes for optimal spectral partitioning were studied in~\cite{DuLin09}. Particularly relevant is the normalized implicit-explicit FEM in~\cite{ChuDaiWuZho26} for the \emph{scalar} Gross--Pitaevskii gradient flow, where optimal $L^2$ error estimates are established under a CFL-type condition.

In the stochastic setting, the works~\cite{BrzHus20,BawBrzMoh26}
establish global well-posedness for \emph{scalar} nonlinear heat equation
with a single $L^2$ constraint and projected state-independent forcing,
without addressing their numerical approximation. Here, additional
analytical and numerical difficulties arise from the competitive nonlinearities,
multiple norm constraints, and projected linear \emph{multiplicative noise}.

Exploiting the convexity of the energy with respect to each
individual component, we develop a sequential tangent-plane scheme
(TPS) in which each component is updated using the most recent
values of the other components. The deterministic sweep is followed
by an explicit normalized stochastic Euler step incorporating the
tangent It\^o correction. The main contributions of this paper are as follows:

\begin{enumerate}
	\renewcommand{\labelenumi}{\textnormal{(\roman{enumi})}}
	
	\item \textbf{Structure-preserving discretization.}
	We construct a uniquely solvable fully discrete finite element
	scheme that preserves all componentwise $L^2$ constraints exactly
	for arbitrary time-step sizes. Each deterministic stage requires
	only a linear solve when $\mu_i=0$, or a strictly convex
	minimization if $\mu_i>0$, while the stochastic update is explicit.
	
	\item \textbf{Deterministic energy dissipation and stationary-state
		consistency.}
	We establish an unconditional energy identity in the deterministic case. The fixed points of the scheme coincide with the discrete stationary solutions. We also establish stationarity
	of all accumulation points and derive an iteration bound for a
	practical stopping criterion.
	
	\item \textbf{Global well-posedness and higher regularity.}
	Complementing the results in~\cite{BrzHus20,BawBrzMoh26}
	for scalar constrained stochastic heat equations, we establish
	global pathwise well-posedness for a coupled competitive system
	on bounded convex polytopal domains in dimensions $d\leq3$.
	For initial data in $\D(A)^m$ and under the stated assumptions
	on the potentials and noise profiles, we obtain higher-order
	moment bounds in
	$C\bigl([0,T];\D(A)^m\bigr)\cap L^2\bigl(0,T;\D(A^{3/2})^m\bigr)$.
	A weighted-gradient estimate for the coupled nonlinearities
	is central to establishing the regularity required for the
	error analysis. Non-negativity preservation is also proved
	under weaker spatial regularity.
	
	\item \textbf{Optimal stochastic error estimates.}
	We establish mean-square error estimates for our scheme on events of arbitrarily
	large probability, yielding convergence rates in probability of
	order $h^2+\tau^{1/2}$ in the maximum-in-time $L^2$ norm and
	$h+\tau^{1/2}$ in the discrete time-integrated $H^1$ seminorm.
	The analysis relies on uniform stochastic energy moment bounds,
	an auxiliary semi-discrete parabolic problem, and energy-localized
	discrete elliptic estimates.
	
	\item \textbf{Unconditional optimal deterministic error estimates.}
	In the absence of noise, the convergence rates improve to
	$h^2+\tau$ and $h+\tau$, which are optimal in the corresponding norms.
	In the scalar and deterministic setting, this removes the mesh--time-step coupling required in~\cite{ChuDaiWuZho26}, under the assumptions of the
	present analysis.
\end{enumerate}
The theoretical results are complemented by numerical experiments
illustrating the convergence rates, structure-preserving properties,
and segregation dynamics of the proposed scheme.
In particular, we demonstrate how intermittent stochastic perturbations,
combined with energy-dissipative deterministic relaxation, enable
transitions between competing local minima and the computation of
lower-energy partition configurations that are not reached by
deterministic evolution from the same initial configuration.

This paper is organized as follows.
Section~\ref{sec:preliminaries} collects the notation, assumptions,
and preliminary estimates. Section~\ref{sec:scheme} introduces
the sequential TPS and establishes its stability. The error analysis
and numerical experiments are presented in Sections~\ref{sec:error-analysis}
and \ref{sec:numerics}, respectively. Global well-posedness, regularity,
and non-negativity of the exact solution are established in
Appendix~\ref{sec:regularity}, while the proofs of auxiliary finite
element estimates are collected in Appendix~\ref{sec:aux-est}.

\section{Preliminaries}
\label{sec:preliminaries}

\subsection{Notation}
\label{subsec:notation}

Throughout the paper, $\mathcal O\subset\mathbb R^d$, $d=1,2,3$, denotes
the spatial domain and $T>0$ is a fixed final time. For $r\in[1,\infty]$
and $s\geq0$, we write
\[
 L^r:=L^r(\mathcal O;\mathbb R),\qquad
 H^s:=H^s(\mathcal O;\mathbb R),\qquad
 H_0^1:=H_0^1(\mathcal O;\mathbb R).
\]
The scalar product in $L^2$ is denoted by
\[
 \inpro{u}{v}:=\int_{\mathcal O}uv\,\dx,
\]
and $\norm{\cdot}{X}$ denotes the norm of a Banach space $X$. We use the
same brackets for the duality pairing between $H^{-1}$ and $H_0^1$ whenever
there is no risk of confusion.

Bold symbols denote vectors with $m$ components, e.g.,
$\bff v=(v_1,\ldots,v_m)$. For a Hilbert space $X$, we equip
the product space $X^m$ with the scalar product and norm
\[
\inpro{\bff v}{\bff w}_X
:=\sum_{i=1}^m\inpro{v_i}{w_i}_X,
\qquad
\norm{\bff v}{X}^2:=\sum_{i=1}^m\norm{v_i}{X}^2.
\]
For vector-valued functions, $|\bff v|$ denotes the pointwise
Euclidean norm, i.e., $|\bff v|^2=\sum_{i=1}^m|v_i|^2$.
For $r\in[1,\infty]$, we use the notation
\[
\norm{\bff v}{L^r}
:=\norm{|\bff v|}{L^r}
=\norm{\bff v}{L^r(\mathcal O;\mathbb R^m)},
\]
which agrees with the above Hilbert space norm for $r=2$.
Unless otherwise stated, differential operators and projections
acting on vector-valued functions are understood componentwise.

Let
\[
 A:=-\Delta,\qquad \D(A):=H^2(\mathcal O)\cap H_0^1(\mathcal O),
\]
denote the Dirichlet Laplacian under the domain assumptions below. Thus,
\[
 \inpro{Au}{v}=\inpro{\nabla u}{\nabla v},
 \quad \text{for all }\; u\in\D(A),\; v\in H_0^1.
\]
For $s\geq0$, $\D(A^s)$ denotes the domain of its spectral fractional
power. In particular,
$\D(A^{1/2})=H_0^1$ and
$\bnorm{A^{1/2}v}{L^2}=\norm{\nabla v}{L^2}$.

Let $(\Omega,\mathcal F,\mathbb F,\mathbb P)$ be a filtered probability
space satisfying the usual conditions, with
$\mathbb F=(\mathcal F_t)_{t\geq0}$.
Let $\bff W=(W^1,\ldots,W^m)$ be a standard $m$-dimensional
$\mathbb F$-Wiener process, so that
\[
\mathrm d[W^i,W^j]_t=\delta_{ij}\,\dt,
\qquad 1\leq i,j\leq m.
\]
We denote expectation by $\mathbb E$ and conditional expectation
with respect to $\mathcal F_{t_n}$ by
$\mathbb E_n[\,\cdot\,] \coloneq \mathbb E[\,\cdot\,|\mathcal F_{t_n}]$.

For a square-integrable predictable process
$\bff f=(f_1,\ldots,f_m)$ with values in a product Hilbert space
$X^m$, we use the notation
\begin{equation}\label{eq:diagonal-stochastic-integral}
	\int_0^t\bff f\,\mathrm d\bff W
	:=\left(\int_0^t f_i\,\mathrm dW^i\right)_{i=1}^m.
\end{equation}
Identifying $\bff f$ with the corresponding diagonal operator
from $\mathbb R^m$ into $X^m$, its Hilbert--Schmidt norm is
$\norm{\bff f}{X}$. In particular, the It\^o isometry gives
\[
\mathbb E\left[\norm{\int_a^b\bff f(s)\,\mathrm d\bff W(s)}{X}^2\right]
=\mathbb E\left[\int_a^b\norm{\bff f(s)}{X}^2\,\ds\right],
\qquad 0\leq a\leq b\leq T.
\]
For real-valued integrands $f_i$, the scalar martingale
$M(t):=\sum_{i=1}^m\int_0^t f_i\,\mathrm dW^i$ has quadratic variation
\[
[M]_t=\sum_{i=1}^m\int_0^t|f_i(s)|^2\,\ds.
\]

Throughout, $C>0$ denotes a generic constant, independent of the
discretization parameters $h$ and $\tau$, whose value may change
from line to line. Unless otherwise stated, $C$ may depend on
$\mathcal O$, $T$, $m$, the interaction coefficients, and the
problem data. Dependence on moment exponents and localization
levels is indicated by subscripts.

\subsection{Assumptions}
\label{subsec:assumptions}

We impose the following assumptions throughout the paper:

\begin{enumerate}
 \renewcommand{\labelenumi}{\textnormal{(A\arabic{enumi})}}
 \renewcommand{\theenumi}{A\arabic{enumi}}
 \item\label{ass:domain} The domain $\mathcal O\subset\mathbb R^d$,
 $d\in\{1,2,3\}$, is either a bounded convex polytopal domain
 or a bounded domain of class $C^{1,1}$.
 For the finite element analysis, we restrict ourselves to the
 convex polytopal case.
\item\label{ass:power} The number of components $m\geq 1$ is fixed,
as are the self-interaction coefficients $\mu_i\geq 0$ and the
symmetric competition coefficients $\beta_{ij}=\beta_{ji}\geq 0$
for $i\ne j$. When $m=1$, all sums over distinct components are
understood to be zero.
 \item\label{ass:initial} The initial vector is deterministic,
 $\bff u_0\in(\D(A))^m$, and $\norm{u_{i,0}}{L^2}=1$ for every $i$.
 \item\label{ass:potential} Each potential satisfies
 $V_i\in W^{1,\infty}(\mathcal O)$ and $V_i\geq0$.
 \item\label{ass:noise} Each deterministic multiplicative noise profile
 satisfies $g_i\in W^{2,\infty}(\mathcal O)$.
 The Brownian motions $W^1,\ldots,W^m$ are independent, and $W^i$
 drives component $i$.
\end{enumerate}

Since $\D(A)\hookrightarrow L^\infty$ for $d\leq3$,
the initial energy is finite. We note that multiplication by a $W^{2,\infty}$
function preserves $\D(A)$. For simplicity, we restrict the analysis to one noise mode per component. The arguments extend to countably many independent
noise modes under suitable summability and spatial regularity
assumptions on the noise profiles. The exact-solution regularity required for the
analysis is proved in Appendix~\ref{sec:regularity}.

\subsection{Analytical preliminaries}
\label{subsec:analytical-preliminaries}

In this subsection, we derive the It\^o formulation of~\eqref{eq:intro-spde} and collect several auxiliary estimates and identities used throughout the analysis.

\subsubsection{It\^o formulation}

For our analysis, we write \eqref{eq:intro-spde}
in It\^o form. For $\bff u\in(H_0^1)^m\cap\mathcal M^m$, define
\begin{align}
	\lambda_i(\bff u)
	&\coloneq\norm{\nabla u_i}{L^2}^2+\inpro{V_i u_i}{u_i}
	+\mu_i\norm{u_i}{L^4}^4
	+\sum_{\substack{j=1\\j\ne i}}^m\beta_{ij}\norm{u_i u_j}{L^2}^2,
	\label{eq:lambda}
	\\
	c_i(u_i)&\coloneq\inpro{g_i u_i}{u_i}, \label{eq:c}\\
	q_i(u_i)&\coloneq P_{u_i}(g_i u_i) = (g_i-c_i(u_i))u_i. \label{eq:q}
\end{align}
Here, $\lambda_i(\bff u)$ is the Lagrange multiplier associated
with the $i$th norm constraint.

To compute the Stratonovich--It\^o correction, we extend $c_i$
and $q_i$ to $L^2$ using the same formulas.
Differentiating \eqref{eq:q} and using the orthogonality
of the projection $P_{u_i}$, we obtain
\begin{equation}\label{eq:multiplicative-noise-coefficients}
	\begin{aligned}
		Dq_i(u_i)v&=(g_i-c_i(u_i))v-2\inpro{g_i u_i}{v}u_i,\\
		\inpro{g_i u_i}{q_i(u_i)}&=\norm{q_i(u_i)}{L^2}^2,
	\end{aligned}
\end{equation}
where the second identity holds for $u_i\in\mathcal M$.
Consequently,
\begin{equation}\label{eq:kappa}
	\kappa_i(u_i)\coloneq Dq_i(u_i)q_i(u_i)
	=\bigl((g_i-c_i(u_i))^2-2\norm{q_i(u_i)}{L^2}^2\bigr)u_i,
	\qquad u_i\in\mathcal M.
\end{equation}

Since each noise coefficient $q_i$ depends only on $u_i$,
the Stratonovich--It\^o conversion is performed componentwise.
Writing $\bff q(\bff u)=(q_i(u_i))_{i=1}^m$ and
$\bff\kappa(\bff u)=(\kappa_i(u_i))_{i=1}^m$, we obtain
\begin{equation}\label{eq:error-Ito-equation}
	\mathrm d\bff u+A\bff u\,\dt
	=\mathscr F(\bff u)\,\dt
	+\bff q(\bff u)\,\mathrm d\bff W,
\end{equation}
where $\mathscr F(\bff u)=(\mathscr F_i(\bff u))_{i=1}^m$ with
\begin{equation}\label{eq:F-u}
	\mathscr F_i(\bff u)
	\coloneq -V_i u_i-\mu_i u_i^3-u_i\sum_{\substack{j=1\\j\ne i}}^m\beta_{ij}u_j^2
	+\lambda_i(\bff u)u_i+\frac12\kappa_i(u_i).
\end{equation}

For the construction of the numerical scheme, we distinguish
the normal and tangent parts of the It\^o correction.
By \eqref{eq:q} and \eqref{eq:kappa}, for $u_i\in\mathcal M$,
\[
\inpro{u_i}{q_i(u_i)}=0,
\qquad
\inpro{u_i}{\kappa_i(u_i)}=-\norm{q_i(u_i)}{L^2}^2.
\]
Hence, although $q_i(u_i)$ is tangent to $\mathcal M$ at $u_i$,
the It\^o correction has the decomposition
\[
\kappa_i(u_i)
=-\norm{q_i(u_i)}{L^2}^2u_i+P_{u_i}\kappa_i(u_i).
\]

\subsubsection{Auxiliary estimates and identities}

We record several embeddings and interpolation inequalities.
By elliptic regularity on convex polytopal or smooth domains,
\begin{equation}\label{eq:elliptic-regularity}
	\norm{v}{H^2}\leq C\norm{Av}{L^2},
	\qquad \forall v\in\D(A).
\end{equation}
For $d\leq3$, the Sobolev embeddings yield
\begin{alignat}{2}
	\norm{v}{L^6}&\leq C\norm{\nabla v}{L^2},
	&&\qquad\forall v\in H_0^1,
	\label{eq:sobolev-interpolation-L6}\\
	\norm{v}{L^\infty}+\norm{\nabla v}{L^6}
	&\leq C\norm{v}{H^2},
	&&\qquad\forall v\in H^2.
	\label{eq:H2-embedding}
\end{alignat}
We also use the following Gagliardo--Nirenberg inequalities:
\begin{alignat}{2}
	\norm{v}{L^3}^2
	&\leq C\norm{v}{L^2}^{2-d/3}\norm{\nabla v}{L^2}^{d/3},
	&&\qquad\forall v\in H_0^1,
	\label{eq:sobolev-interpolation-L3}\\
	\norm{v}{L^\infty}
	&\leq C\norm{v}{L^2}^{1-d/4}\norm{v}{H^2}^{d/4},
	&&\qquad\forall v\in H^2\cap H_0^1,
	\label{eq:continuous-Agmon}\\
	\norm{v}{L^4}
	&\leq C\norm{v}{L^2}^{1-d/4}\norm{\nabla v}{L^2}^{d/4},
	&&\qquad\forall v\in H_0^1.
	\label{eq:sobolev-interpolation-L4}
\end{alignat}
In particular, for $v\in H_0^1\cap\mathcal M$,
\[
\norm{v}{L^4}^2\leq C(1+\norm{\nabla v}{L^2}^2).
\]

For the uniform time grid $t_n=n\tau$, we set
$\Delta W^{i,n}:=W^i(t_{n+1})-W^i(t_n)$ and
$\Delta\bff W^n:=(\Delta W^{i,n})_{i=1}^m$.
The Wiener increments are independent of $\mathcal F_{t_n}$
and satisfy, for $r\geq1$,
\begin{equation}\label{eq:Wiener-increments}
	\begin{aligned}
		\mathbb E_n\left[\Delta W^{i,n}\right]&=0,
		&\mathbb E_n\left[\Delta W^{i,n}\Delta W^{j,n}\right]
		&=\tau\delta_{ij},\\
		\mathbb E_n\left[|\Delta W^{i,n}|^r\right]&=C_r\tau^{r/2},
		&\mathbb E_n\left[|\Delta\bff W^n|^r\right]
		&=C_{m,r}\tau^{r/2}.
	\end{aligned}
\end{equation}
Consistently with \eqref{eq:diagonal-stochastic-integral},
we write $\bff f\Delta\bff W^n:=(f_i\Delta W^{i,n})_{i=1}^m$.
All stochastic integrals are interpreted in the It\^o sense
unless otherwise stated.

\subsection{Finite element approximation}
\label{subsec:finite-elements}

Let $\{\mathcal T_h\}_{h>0}$ be a shape-regular, quasi-uniform family of
conforming simplicial triangulations of $\mathcal O$, and let
$h=\max_{K\in\mathcal T_h}\operatorname{diam}(K)$. We use the conforming piecewise affine finite element space
\[
 \mathcal V_h:=\{v_h\in C(\overline{\mathcal O}):
       v_h|_K\in\mathcal P_1(K),\ K\in\mathcal T_h,
       \ v_h|_{\partial\mathcal O}=0\}\subset H_0^1.
\]
The $L^2$-orthogonal projection $\Pi_h:L^2\to\mathcal V_h$ and the Ritz
projection $R_h:H_0^1\to\mathcal V_h$ are, respectively, defined by
\begin{alignat}{2}
 \inpro{\Pi_hv}{\phi_h}&=\inpro{v}{\phi_h}, &&\qquad \forall\phi_h\in\mathcal V_h
 \\
 \inpro{\nabla R_hv}{\nabla\phi_h}&=\inpro{\nabla v}{\nabla\phi_h},
 &&\qquad\forall\phi_h\in\mathcal V_h.
\end{alignat}
They satisfy the standard stability property~\cite{CroTho87,DieStoTsc21} for $p\in [1,\infty]$:
\begin{align}
 \norm{\Pi_hv}{L^p}&\leq C_p \norm{v}{L^p},\label{eq:Ph-L2-stability}\\
 \norm{\nabla\Pi_hv}{L^2}+\norm{\nabla R_hv}{L^2}
       &\leq C\norm{\nabla v}{L^2},\label{eq:Ph-stability}
 \end{align}
For all $v\in \D(A)$, we also have the approximation property:
\begin{align}
 \norm{v-\Pi_hv}{L^2}+h\norm{\nabla(v-\Pi_hv)}{L^2}
       &\leq Ch^2\norm{v}{H^2},\label{eq:Ph-approximation}\\
 \norm{v-R_hv}{L^2}+h\norm{\nabla(v-R_hv)}{L^2}
       &\leq Ch^2\norm{v}{H^2},\label{eq:Ritz-approximation}
\end{align}
The above approximation property is also satisfied by the nodal interpolant $I_h$; see~\cite{Tho06}.

We define the discrete Dirichlet Laplacian $A_h:\mathcal V_h\to\mathcal V_h$ by
$\inpro{A_hv_h}{\phi_h}=\inpro{\nabla v_h}{\nabla\phi_h}$ for all $v_h,\phi_h\in \mathcal V_h$. Then,
\begin{equation}\label{eq:AhRh}
 A_hR_hv=\Pi_hAv,\qquad v\in\D(A).
\end{equation}
The projections and the operators $A$ and $A_h$ are applied
componentwise to vectors, and the corresponding product norms
are defined by summing the squared component norms.

We also define the discrete negative norm
\begin{equation}\label{eq:discrete-negative-norm}
	\norm{\bff\phi_h}{-1,h}^2
	:=\sum_{i=1}^m\bnorm{A_h^{-1/2}\phi_{i,h}}{L^2}^2,
	\qquad \bff\phi_h\in\mathcal V_h^m.
\end{equation}
It satisfies
\begin{equation}\label{eq:cauchy-schwarz-negative}
	\bigl|\inpro{\bff\phi_h}{\bff\psi_h}\bigr|
	\leq\norm{\bff\phi_h}{-1,h}
	\norm{\nabla\bff\psi_h}{L^2},
	\qquad \bff\phi_h,\bff\psi_h\in\mathcal V_h^m.
\end{equation}
Moreover, the $L^2$-orthogonality of $\Pi_h$ implies
\[
\norm{\Pi_h\bff f}{-1,h}
\leq\norm{\bff f}{H^{-1}},
\qquad \forall\bff f\in L^2(\mathcal O)^m.
\]

Finally, we introduce the discrete $L^2$-sphere
\[
\mathcal M_h
:=
\bigl\{
v_h\in \mathcal V_h:
\norm{v_h}{L^2}=1
\bigr\}
\]
and, for $v_h\in\mathcal M_h$, its tangent space
\[
\mathcal K_h(v_h)
:=
\bigl\{
\phi_h\in \mathcal V_h:
\inpro{v_h}{\phi_h}=0
\bigr\}.
\]

The discrete constraint manifold is the product
$\mathcal M_h^m$, with tangent space
$\prod_{i=1}^m\mathcal K_h(v_{i,h})$ at $\bff v_h$.


\section{The numerical scheme and stability estimates}
\label{sec:scheme}

We now introduce a fully discrete finite element approximation of
\eqref{eq:intro-spde}. The deterministic drift and the Stratonovich noise
are tangent to the product of $L^2$-spheres. We perform a sequential
deterministic sweep, followed by a tangent stochastic increment and
componentwise normalization. At each deterministic stage, the other
components are frozen at their most recently computed values. The
self-interaction is treated implicitly, giving a convex scalar
component problem. Thus, a component solve is linear when $\mu_i=0$ and nonlinear
when $\mu_i>0$.

\subsection{The tangent-plane scheme}
\label{subsec:scheme}

Let $N\in\mathbb N$, $\tau=T/N$, and $t_n=n\tau$. We use the increments
$\Delta W^{i,n}=W^i(t_{n+1})-W^i(t_n)$ of the independent Brownian
motions, for $i=1,\ldots,m$ and $n=0,\ldots,N-1$. Set
\[
 u_{i,h}^0:=\frac{R_hu_{i,0}}{\norm{R_hu_{i,0}}{L^2}},
 \qquad i=1,\ldots,m.
\]
The Ritz approximation estimate and $\norm{u_{i,0}}{L^2}=1$ imply
that $\norm{R_hu_{i,0}}{L^2}\geq1/2$ for all sufficiently small $h$,
uniformly in the finitely many components. The $H^1$-stability of
$R_h$, the embedding $H_0^1(\mathcal O)\hookrightarrow L^4(\mathcal O)$,
and $A_hR_h=\Pi_hA$ thus give
\begin{equation}\label{eq:discrete-data-bound}
 \mathcal E(\bff u_h^0)
       +\sum_{i=1}^m\norm{A_hu_{i,h}^0}{L^2}\leq C.
\end{equation}
Indeed, the quadratic energy terms are bounded by the $H^1$ norms,
the self-quartic terms by the fourth powers of the $L^4$ norms, and
$\bnorm{u_{i,h}^0u_{j,h}^0}{L^2}
\leq\bnorm{u_{i,h}^0}{L^4}\bnorm{u_{j,h}^0}{L^4}$ bounds every interaction
term. Moreover,
$\bnorm{A_hu_{i,h}^0}{L^2}\leq 2\bnorm{Au_{i,0}}{L^2}$.

For $y_h\in\mathcal V_h$, define the discrete noise operator
\begin{equation}\label{eq:ambient-noise-h}
	\mathscr G_{i,h}y_h:=\Pi_h(g_i y_h).
\end{equation}
Analogously to \eqref{eq:lambda}--\eqref{eq:kappa}, for
$\bff y_h\in\mathcal V_h^m$, we define
\begin{align}
	\lambda_{i,h}(\bff y_h)
	&\coloneq\norm{\nabla y_{i,h}}{L^2}^2
	+\inpro{V_i y_{i,h}}{y_{i,h}}
	+\mu_i\norm{y_{i,h}}{L^4}^4
	+\sum_{\substack{j=1\\j\ne i}}^m\beta_{ij}
	\norm{y_{i,h}y_{j,h}}{L^2}^2,
	\label{eq:lambda-h}\\
	c_{i,h}(y_{i,h})
	&\coloneq\inpro{\mathscr G_{i,h}y_{i,h}}{y_{i,h}},
	\label{eq:c-h}\\
	q_{i,h}(y_{i,h})
	&\coloneq\mathscr G_{i,h}y_{i,h}-c_{i,h}(y_{i,h})y_{i,h},
	\label{eq:q-h}\\
	\kappa_{i,h}(y_{i,h})
	&\coloneq Dq_{i,h}(y_{i,h})q_{i,h}(y_{i,h}).
	\label{eq:kappa-h}
\end{align}
We write $\bff q_h(\bff y_h)=(q_{i,h}(y_{i,h}))_{i=1}^m$ and
$\bff\kappa_h(\bff y_h)=(\kappa_{i,h}(y_{i,h}))_{i=1}^m$.
For $y_h\in\mathcal M_h$, the $L^2$-orthogonal projection onto
$\mathcal K_h(y_h)$ is given by
$P_{y_h}\phi_h=\phi_h-\inpro{\phi_h}{y_h}y_h$, so that
$q_{i,h}(y_h)=P_{y_h}\mathscr G_{i,h}y_h$.

Since $\Pi_h$ is the $L^2$-orthogonal projection onto $\mathcal V_h$,
the operator $\mathscr G_{i,h}$ is self-adjoint in $L^2$.
Proceeding as in the derivation of \eqref{eq:kappa}, we obtain
\begin{equation}\label{eq:multiplicative-kappa-h}
	\kappa_{i,h}(y_h)
	=\mathscr G_{i,h}q_{i,h}(y_h)
	-c_{i,h}(y_h)q_{i,h}(y_h)
	-2\norm{q_{i,h}(y_h)}{L^2}^2y_h,
	\qquad y_h\in\mathcal M_h.
\end{equation}
By self-adjointness of $\mathscr G_{i,h}$ and orthogonality of
$q_{i,h}(y_h)$ to $y_h$, we have
\[
\inpro{\kappa_{i,h}(y_h)}{y_h}
=\inpro{q_{i,h}(y_h)}{\mathscr G_{i,h}y_h}
-2\norm{q_{i,h}(y_h)}{L^2}^2
=-\norm{q_{i,h}(y_h)}{L^2}^2.
\]
Consequently, the discrete It\^o correction admits the decomposition
\begin{equation}\label{eq:kappa-h-decomposition}
	\kappa_{i,h}(y_h)
	=-\norm{q_{i,h}(y_h)}{L^2}^2y_h
	+P_{y_h}\kappa_{i,h}(y_h),
	\qquad y_h\in\mathcal M_h.
\end{equation}

Our sequential tangent-plane scheme is stated in Algorithm~\ref{alg:tangent-scheme}.
The coefficients $B_{i,h}^n$ are known before the corresponding solve
and are non-negative, since $V_i\geq0$ and $\beta_{ij}\geq0$.
The tangent correction in \eqref{eq:tangent-increment} supplies the tangent part of
the It\^o correction; normalization produces its normal part to
leading order. All spatial scalar products are evaluated exactly in
the analysis.

\begin{algorithm}[!h]
\caption{Sequential stochastic tangent-plane scheme}
\label{alg:tangent-scheme}
\raggedright Given $\bff u_h^0\in\mathcal M_h^m$, for
$n=0,\ldots,N-1$ do the following:
\begin{enumerate}
\item Set $\bff u_h^{n,0}=\bff u_h^n$. For $i=1,\ldots,m$, define
\begin{equation}\label{eq:stage-potential}
 B_{i,h}^n:=V_i+\sum_{j=1}^{i-1}\beta_{ij}(w_{j,h}^n)^2
                    +\sum_{j=i+1}^m\beta_{ij}(u_{j,h}^n)^2.
\end{equation}
\begin{enumerate}[label=(\roman*)]
\item Find $v_{i,h}^n\in\mathcal K_h(u_{i,h}^n)$ such that, for all $\phi_h\in\mathcal K_h(u_{i,h}^n)$,
\begin{equation}\label{eq:tangent-solve}
 \inpro{v_{i,h}^n}{\phi_h}
       +\inpro{\nabla z_{i,h}^n}{\nabla\phi_h}
       +\inpro{B_{i,h}^n z_{i,h}^n}{\phi_h}
       +\mu_i\inpro{(z_{i,h}^n)^3}{\phi_h}=0,
\end{equation}
where $z_{i,h}^n=u_{i,h}^n+\tau v_{i,h}^n$.
\item Set
\begin{equation}\label{eq:deterministic-normalization}
\begin{aligned}
 w_{i,h}^n&:=\frac{z_{i,h}^n}{\bnorm{z_{i,h}^n}{L^2}},\\
 \bff u_h^{n,i}&:=(w_{1,h}^n,\ldots,w_{i,h}^n,
                  u_{i+1,h}^n,\ldots,u_{m,h}^n).
\end{aligned}
\end{equation}
\item After the sweep, write $\bff w_h^n:=\bff u_h^{n,m}$,
$\bff z_h^n:=(z_{i,h}^n)_{i=1}^m$, and
$\bff v_h^n:=(v_{i,h}^n)_{i=1}^m$.
\end{enumerate}
\item For $i=1,\ldots,m$, set
\begin{align}
 q_{i,h}^n&:=q_{i,h}(w_{i,h}^n),
       \label{eq:qh-definition}\\
 \xi_{i,h}^n&:=q_{i,h}^n\Delta W^{i,n}
       +\frac{\tau}{2}P_{w_{i,h}^n}
                            \kappa_{i,h}(w_{i,h}^n).
       \label{eq:tangent-increment}
\end{align}
\item Normalize componentwise:
\begin{equation}\label{eq:normalization-step}
 u_{i,h}^{n+1}:=
 \frac{w_{i,h}^n+\xi_{i,h}^n}
      {\bnorm{w_{i,h}^n+\xi_{i,h}^n}{L^2}},
 \qquad i=1,\ldots,m.
\end{equation}
\end{enumerate}
\end{algorithm}

Before stating the next lemma, we define the following operators. For each $i=1,\ldots,m$ and $n=0,\ldots,N-1$, define
\begin{equation}\label{eq:Lh-sym}
\begin{aligned}
 \mathcal L_{i,h}^n y_h&:=A_hy_h+\Pi_h(B_{i,h}^n y_h),\\
 b_{i,h}^n(y_h,\phi_h)&:=\inpro{\nabla y_h}{\nabla\phi_h}
                          +\inpro{B_{i,h}^n y_h}{\phi_h}.
\end{aligned}
\end{equation}
Thus, $\binpro{\mathcal L_{i,h}^ny_h}{\phi_h}
=b_{i,h}^n(y_h,\phi_h)$, and $\mathcal L_{i,h}^n$ is symmetric
and non-negative.

\begin{lemma}\label{lem:scheme-wellposed}
For every $\bff u_h^n\in\mathcal M_h^m$ and $\tau>0$, each problem
\eqref{eq:tangent-solve} has a unique solution. All deterministic and
stochastic normalizations are well-defined. More precisely,
\begin{equation}\label{eq:discrete-constraint}
\begin{aligned}
 \norm{z_{i,h}^n}{L^2}^2&=1+\tau^2\norm{v_{i,h}^n}{L^2}^2,\\
 \norm{w_{i,h}^n+\xi_{i,h}^n}{L^2}^2
       &=1+\norm{\xi_{i,h}^n}{L^2}^2,
 \\
 \bnorm{u_{i,h}^{n+1}}{L^2}&=1.
\end{aligned}
\end{equation}
All deterministic stage variables are $\mathcal F_{t_n}$-measurable,
and the numerical iterates are adapted.
\end{lemma}
\begin{proof}
We proceed inductively through the deterministic stages. Suppose
that the first $i-1$ components have already been computed. Then,
$B_{i,h}^n$ is a known nonnegative function. Consider the functional
\begin{equation}\label{eq:convex-stage-functional}
 \mathcal J_{i,h}^n(y_h) \coloneq 
 \frac{1}{2\tau}\norm{y_h-u_{i,h}^n}{L^2}^2
       +\frac12 b_{i,h}^n(y_h,y_h)
       +\frac{\mu_i}{4}\norm{y_h}{L^4}^4
\end{equation}
on the affine hyperplane
$\bigl\{y_h\in\mathcal V_h:\binpro{u_{i,h}^n}{y_h}=1 \bigr\}$.
This set is closed and nonempty, since it contains $u_{i,h}^n$.
All terms in the functional are nonnegative, and the first term
tends to infinity as $\norm{y_h}{L^2}\to\infty$. In the
finite-dimensional space $\mathcal V_h$, bounded sublevel sets are
compact, so a minimizer exists. Moreover, the second derivative in
a direction $\phi_h\in\mathcal V_h$ is
\[
 \tau^{-1}\norm{\phi_h}{L^2}^2
       +b_{i,h}^n(\phi_h,\phi_h)
       +3\mu_i\int_{\mathcal O}y_h^2\phi_h^2\,\dx
       \geq\tau^{-1}\norm{\phi_h}{L^2}^2.
\]
Therefore, the functional is strictly convex and its minimizer
$z_{i,h}^n$ is unique.

The directions preserving the affine constraint are precisely
$\mathcal K_h(u_{i,h}^n)$. Differentiating at the minimizer in these
directions yields
\[
 \tau^{-1}\inpro{z_{i,h}^n-u_{i,h}^n}{\phi_h}
       +b_{i,h}^n(z_{i,h}^n,\phi_h)
       +\mu_i\inpro{(z_{i,h}^n)^3}{\phi_h}=0,
 \qquad \phi_h\in\mathcal K_h(u_{i,h}^n).
\]
Thus, $v_{i,h}^n=(z_{i,h}^n-u_{i,h}^n)/\tau$ solves
\eqref{eq:tangent-solve}; conversely, any solution of that equation
is a stationary point of the strictly convex functional, and hence
its unique minimizer. The affine constraint gives
$\binpro{u_{i,h}^n}{z_{i,h}^n}=1$, so
$\binpro{u_{i,h}^n}{v_{i,h}^n}=0$. Consequently,
\[
 \norm{z_{i,h}^n}{L^2}^2
 =\norm{u_{i,h}^n}{L^2}^2
       +2\tau\inpro{u_{i,h}^n}{v_{i,h}^n}
       +\tau^2\norm{v_{i,h}^n}{L^2}^2
 =1+\tau^2\norm{v_{i,h}^n}{L^2}^2,
\]
implying that the deterministic normalization is well-defined and
$w_{i,h}^n\in\mathcal M_h$. This completes the induction through
the sweep.

By \eqref{eq:q-h} and the definition of the projector, both
$q_{i,h}(w_{i,h}^n)$ and
$P_{w_{i,h}^n}\kappa_{i,h}(w_{i,h}^n)$ are orthogonal to
$w_{i,h}^n$. Hence, $\binpro{w_{i,h}^n}{\xi_{i,h}^n}=0$ for every
realization of the Brownian increment, and
\[
 \norm{w_{i,h}^n+\xi_{i,h}^n}{L^2}^2
 =\norm{w_{i,h}^n}{L^2}^2
       +2\inpro{w_{i,h}^n}{\xi_{i,h}^n}
       +\norm{\xi_{i,h}^n}{L^2}^2
 =1+\norm{\xi_{i,h}^n}{L^2}^2.
\]
Thus the stochastic normalization is also well-defined and preserves
the componentwise unit norms.

Finally, measurability and adaptedness follow by induction.
Indeed, by strict convexity and coercivity of
$\mathcal J_{i,h}^n$, its unique minimizer depends continuously
on the data in $\mathcal V_h$.
Since the remaining operations in the algorithm are continuous
and $\Delta W^{i,n}$ is $\mathcal F_{t_{n+1}}$-measurable,
$\bff u_h^{n+1}$ is $\mathcal F_{t_{n+1}}$-measurable
whenever $\bff u_h^n$ is $\mathcal F_{t_n}$-measurable.
This proves adaptedness.
\end{proof}

The following proposition provides an equivalent multiplier
formulation of \eqref{eq:tangent-solve} and a resolvent
representation when $\mu_i=0$.

\begin{proposition}\label{pro:multiplier-equivalence}
	Let $\mathcal L_{i,h}^n$ and $b_{i,h}^n$ be given by~\eqref{eq:Lh-sym}.
	For each $n=0,\ldots,N-1$ and $i=1,\ldots,m$, there exists
	a unique real number $\lambda_{i,h}^n$ such that
	\begin{equation}\label{eq:error-multiplier-form}
		v_{i,h}^n+\mathcal L_{i,h}^n z_{i,h}^n
		+\mu_i\Pi_h\bigl((z_{i,h}^n)^3\bigr)
		=\lambda_{i,h}^n u_{i,h}^n.
	\end{equation}
Together with $\binpro{u_{i,h}^n}{z_{i,h}^n}=1$, this equation is
equivalent to \eqref{eq:tangent-solve}. The multiplier satisfies
\begin{equation}\label{eq:numerical-multiplier-bound}
 0\leq\lambda_{i,h}^n
 =\tau\norm{v_{i,h}^n}{L^2}^2
       +b_{i,h}^n(z_{i,h}^n,z_{i,h}^n)
       +\mu_i\norm{z_{i,h}^n}{L^4}^4
 \leq 4\mathcal E(\bff u_h^{n,i-1}).
\end{equation}
When $\mu_i=0$, set
$y_{i,h}^n=(I+\tau\mathcal L_{i,h}^n)^{-1}u_{i,h}^n$. Then,
\begin{equation}\label{eq:predictor-resolvent}
 z_{i,h}^n=\frac{y_{i,h}^n}{\binpro{u_{i,h}^n}{y_{i,h}^n}},
 \qquad
 w_{i,h}^n=\frac{y_{i,h}^n}{\bnorm{y_{i,h}^n}{L^2}}.
\end{equation}
\end{proposition}

\begin{proof}
The residual on the left-hand side of
\eqref{eq:error-multiplier-form} belongs to $\mathcal V_h$ and
is orthogonal to $\mathcal K_h(u_{i,h}^n)$ by
\eqref{eq:tangent-solve}. Since $\bnorm{u_{i,h}^n}{L^2}=1$,
the orthogonal decomposition
\[
 \phi_h=\bigl(\phi_h-\inpro{\phi_h}{u_{i,h}^n}u_{i,h}^n\bigr)
              +\inpro{\phi_h}{u_{i,h}^n}u_{i,h}^n,
 \qquad \phi_h\in\mathcal V_h,
\]
shows that the orthogonal complement of
$\mathcal K_h(u_{i,h}^n)$ is exactly
$\operatorname{span}\{u_{i,h}^n\}$. Therefore, the residual is a
unique scalar multiple of $u_{i,h}^n$, which proves
\eqref{eq:error-multiplier-form}. 
Conversely, the affine constraint
$\binpro{u_{i,h}^n}{z_{i,h}^n}=1$ and $\bnorm{u_{i,h}^n}{L^2}=1$ imply that
$v_{i,h}^n=(z_{i,h}^n-u_{i,h}^n)/\tau \in\mathcal K_h(u_{i,h}^n)$.
Testing \eqref{eq:error-multiplier-form} with $\phi_h\in\mathcal K_h(u_{i,h}^n)$ then yields \eqref{eq:tangent-solve}.

Next, testing \eqref{eq:error-multiplier-form} with $z_{i,h}^n$ and
using $\binpro{u_{i,h}^n}{z_{i,h}^n}=1$ gives
\[
 \lambda_{i,h}^n
 =\inpro{v_{i,h}^n}{z_{i,h}^n}
       +b_{i,h}^n(z_{i,h}^n,z_{i,h}^n)
       +\mu_i\norm{z_{i,h}^n}{L^4}^4.
\]
The first term equals $\tau\bnorm{v_{i,h}^n}{L^2}^2$, by
tangency and $z_{i,h}^n=u_{i,h}^n+\tau v_{i,h}^n$.
This proves the equality and non-negativity in
\eqref{eq:numerical-multiplier-bound}.

To prove the upper bound, recall that $z_{i,h}^n$ is the
unique minimizer of $\mathcal J_{i,h}^n$ defined in
\eqref{eq:convex-stage-functional}. Since $u_{i,h}^n$
belongs to the corresponding affine hyperplane, we have
\[
\mathcal J_{i,h}^n(z_{i,h}^n)
\leq \mathcal J_{i,h}^n(u_{i,h}^n).
\]
Using $z_{i,h}^n-u_{i,h}^n=\tau v_{i,h}^n$, we obtain
\begin{align*}
	&\frac{\tau}{2}\norm{v_{i,h}^n}{L^2}^2
	+\frac12 b_{i,h}^n(z_{i,h}^n,z_{i,h}^n)
	+\frac{\mu_i}{4}\norm{z_{i,h}^n}{L^4}^4
	\leq
	\frac12 b_{i,h}^n(u_{i,h}^n,u_{i,h}^n)
	+\frac{\mu_i}{4}\norm{u_{i,h}^n}{L^4}^4
	\leq \mathcal E(\bff u_h^{n,i-1}),
\end{align*}
where the last inequality follows from the non-negativity
of all remaining energy terms. Consequently, we have
\[
\lambda_{i,h}^n
=\tau\norm{v_{i,h}^n}{L^2}^2
+b_{i,h}^n(z_{i,h}^n,z_{i,h}^n)
+\mu_i\norm{z_{i,h}^n}{L^4}^4
\leq 4\mathcal E(\bff u_h^{n,i-1}),
\]
which completes the proof of
\eqref{eq:numerical-multiplier-bound}.

If $\mu_i=0$, substitution of
$\tau v_{i,h}^n=z_{i,h}^n-u_{i,h}^n$ in
\eqref{eq:error-multiplier-form} gives
\[
 (I+\tau\mathcal L_{i,h}^n)z_{i,h}^n
       =(1+\tau\lambda_{i,h}^n)u_{i,h}^n.
\]
The operator on the left is positive definite because
\[
 \inpro{(I+\tau\mathcal L_{i,h}^n)\phi_h}{\phi_h}
 =\norm{\phi_h}{L^2}^2+\tau b_{i,h}^n(\phi_h,\phi_h)
 \geq\norm{\phi_h}{L^2}^2.
\]
In particular, its inverse is well-defined. With $y_{i,h}^n$ as in
the statement, we infer that
\[
 \inpro{u_{i,h}^n}{y_{i,h}^n}
 =\norm{y_{i,h}^n}{L^2}^2
       +\tau b_{i,h}^n(y_{i,h}^n,y_{i,h}^n)>0,
\]
since $u_{i,h}^n\ne0$ implies $y_{i,h}^n\ne0$.
Since
$z_{i,h}^n=(1+\tau\lambda_{i,h}^n)y_{i,h}^n$,
the affine constraint $\binpro{u_{i,h}^n}{z_{i,h}^n}=1$
implies
$1=(1+\tau\lambda_{i,h}^n) \binpro{u_{i,h}^n}{y_{i,h}^n}$.
Since $\lambda_{i,h}^n\geq0$, we have
$1+\tau\lambda_{i,h}^n>0$, and hence
\[
z_{i,h}^n
=\frac{y_{i,h}^n}
{\binpro{u_{i,h}^n}{y_{i,h}^n}}.
\]
Moreover, $\binpro{u_{i,h}^n}{y_{i,h}^n}>0$,
so normalizing $z_{i,h}^n$ yields \eqref{eq:predictor-resolvent}. This completes the proof.
\end{proof}

\begin{remark}[Computational aspects]
	The sequential update in Algorithm~\ref{alg:tangent-scheme}
	avoids coupled nonlinear solves. For $\mu_i>0$, the
	strictly convex minimization problem \eqref{eq:convex-stage-functional}
	can be solved by a damped Newton method initialized at $u_{i,h}^n$.
	Eliminating the scalar multiplier in the Newton linearization
	of \eqref{eq:error-multiplier-form} reduces each Newton iteration
	to two linear solves with the same symmetric positive definite
	matrix, allowing reuse of its factorization or preconditioner.
	
	For $\mu_i=0$, the representation \eqref{eq:predictor-resolvent}
	requires only one symmetric positive definite linear solve
	followed by scalar rescaling. Hence, in the absence of
	self-interactions, each time step requires only $m$ sequential
	linear solves and explicit stochastic updates with normalization.
\end{remark}

\subsection{Energy estimate for the tangent predictor}
\label{subsec:predictor-energy}

We establish an exact energy identity for the deterministic sweep. It
holds pathwise, including when the input is a stochastic iterate.

\begin{lemma}\label{lem:predictor-energy}
For each stage of Algorithm~\ref{alg:tangent-scheme}, define
\begin{align}\label{eq:Dhn}
 \mathcal D_{i,h}^n:={}&
       \tau\norm{v_{i,h}^n}{L^2}^2
       +\frac{\tau^2}{2}b_{i,h}^n(v_{i,h}^n,v_{i,h}^n)
       +\frac{\mu_i}{4}\int_{\mathcal O}
       (u_{i,h}^n-z_{i,h}^n)^2
       \bigl((u_{i,h}^n)^2+2u_{i,h}^nz_{i,h}^n
                                 +3(z_{i,h}^n)^2\bigr)\,\dx
                                 \nonumber\\
 &+\frac{\tau^2}{2}\norm{v_{i,h}^n}{L^2}^2
                         b_{i,h}^n(w_{i,h}^n,w_{i,h}^n)+\frac{\mu_i}{4}
       \bigl(\norm{z_{i,h}^n}{L^2}^4-1\bigr)
                                  \norm{w_{i,h}^n}{L^4}^4,
\end{align}
and $\mathcal D_h^n:=\sum_{i=1}^m\mathcal D_{i,h}^n$.
Then, every term in $\mathcal D_{i,h}^n$ is nonnegative, and
\begin{equation}\label{eq:stage-energy-identity}
 \mathcal E(\bff u_h^{n,i})+\mathcal D_{i,h}^n
       =\mathcal E(\bff u_h^{n,i-1}).
\end{equation}
Consequently,
\begin{equation}\label{eq:predictor-energy-identity}
 \mathcal E(\bff w_h^n)+\mathcal D_h^n=\mathcal E(\bff u_h^n),
\end{equation}
and
\begin{equation}\label{eq:deterministic-dissipation-bound}
 \mathcal D_h^n\geq
 \tau\sum_{i=1}^m\norm{v_{i,h}^n}{L^2}^2
       +\frac{\tau^2}{2}\sum_{i=1}^m
                              \norm{\nabla v_{i,h}^n}{L^2}^2
       +\frac{\tau^4}{12}\sum_{i=1}^m
                              \mu_i\norm{v_{i,h}^n}{L^4}^4.
\end{equation}
The intermediate functions $z_{i,h}^n=u_{i,h}^n+\tau v_{i,h}^n$ satisfy
\begin{equation}\label{eq:predictor-H1-bound}
	\begin{aligned}
 \sum_{i=1}^m\norm{\nabla z_{i,h}^n}{L^2}^2
       &\leq
       2m\mathcal E(\bff u_h^n),
 \\
 0\leq\lambda_{i,h}^n&\leq 4\mathcal E(\bff u_h^n).
 \end{aligned}
\end{equation}
\end{lemma}

\begin{proof}
	Fix $n=0,\ldots,N-1$ and $i=1,\ldots,m$.
	Since only the $i$-th component changes from
	$\bff u_h^{n,i-1}$ to $\bff u_h^{n,i}$,
	the symmetry of $\beta_{ij}$ and
	\eqref{eq:stage-potential} imply that
	\begin{equation}\label{eq:component-energy-difference}
			\mathcal E(\bff u_h^{n,i-1})
			-\mathcal E(\bff u_h^{n,i})
			=
			\frac12 b_{i,h}^n(u_{i,h}^n,u_{i,h}^n)
			+\frac{\mu_i}{4}\norm{u_{i,h}^n}{L^4}^4
			-
			\frac12 b_{i,h}^n(w_{i,h}^n,w_{i,h}^n)
			-\frac{\mu_i}{4}\norm{w_{i,h}^n}{L^4}^4.
	\end{equation}
	We evaluate the right-hand side by first considering
	the update from $u_{i,h}^n$ to $z_{i,h}^n$,
	followed by the normalization from $z_{i,h}^n$
	to $w_{i,h}^n$.
	
	Testing \eqref{eq:tangent-solve} with
	$\phi_h=v_{i,h}^n$ gives
	\begin{equation}\label{eq:test-phi-vhn}
		\norm{v_{i,h}^n}{L^2}^2
		+b_{i,h}^n(z_{i,h}^n,v_{i,h}^n)
		+\mu_i\inpro{(z_{i,h}^n)^3}{v_{i,h}^n}=0.
	\end{equation}
	Since $u_{i,h}^n=z_{i,h}^n-\tau v_{i,h}^n$,
	direct expansion and the symmetry of $b_{i,h}^n$
	yield
	\begin{align}
		&\frac12 b_{i,h}^n(u_{i,h}^n,u_{i,h}^n)
		-\frac12 b_{i,h}^n(z_{i,h}^n,z_{i,h}^n)
		+\frac{\mu_i}{4}
		\left(
		\norm{u_{i,h}^n}{L^4}^4
		-\norm{z_{i,h}^n}{L^4}^4
		\right)
		\notag\\
		&\quad=
		-\tau b_{i,h}^n(z_{i,h}^n,v_{i,h}^n)
		-\tau\mu_i\inpro{(z_{i,h}^n)^3}{v_{i,h}^n}
		+\frac{\tau^2}{2}
		b_{i,h}^n(v_{i,h}^n,v_{i,h}^n)
		\notag\\
		&\qquad+
		\frac{\mu_i}{4}
		\int_{\mathcal O}
		(u_{i,h}^n-z_{i,h}^n)^2
		\left(
		(u_{i,h}^n)^2+2u_{i,h}^nz_{i,h}^n
		+3(z_{i,h}^n)^2
		\right)\,\dx
		\notag\\
		&\quad=
		\tau\norm{v_{i,h}^n}{L^2}^2
		+\frac{\tau^2}{2}
		b_{i,h}^n(v_{i,h}^n,v_{i,h}^n)
		+
		\frac{\mu_i}{4}
		\int_{\mathcal O}
		(u_{i,h}^n-z_{i,h}^n)^2
		\left(
		(u_{i,h}^n)^2+2u_{i,h}^nz_{i,h}^n
		+3(z_{i,h}^n)^2
		\right)\,\dx,
		\label{eq:unnormalized-energy-identity}
	\end{align}
	where the last equality follows from
	\eqref{eq:test-phi-vhn}.
	
	Next, by the normalization step and
	$v_{i,h}^n\in\mathcal K_h(u_{i,h}^n)$,
	we have
	\[
	z_{i,h}^n
	=\norm{z_{i,h}^n}{L^2}w_{i,h}^n,
	\qquad
	\norm{z_{i,h}^n}{L^2}^2
	=1+\tau^2\norm{v_{i,h}^n}{L^2}^2.
	\]
	Consequently,
	\begin{align}
		&\frac12 b_{i,h}^n(z_{i,h}^n,z_{i,h}^n)
		+\frac{\mu_i}{4}\norm{z_{i,h}^n}{L^4}^4
		-\frac12 b_{i,h}^n(w_{i,h}^n,w_{i,h}^n)
		-\frac{\mu_i}{4}\norm{w_{i,h}^n}{L^4}^4
		\notag\\
		&\quad=
		\frac{\tau^2}{2}\norm{v_{i,h}^n}{L^2}^2
		b_{i,h}^n(w_{i,h}^n,w_{i,h}^n)
		+
		\frac{\mu_i}{4}
		\left(\norm{z_{i,h}^n}{L^2}^4-1\right)
		\norm{w_{i,h}^n}{L^4}^4.
		\label{eq:normalization-energy-identity}
	\end{align}
	Adding \eqref{eq:unnormalized-energy-identity}
	and \eqref{eq:normalization-energy-identity},
	and using \eqref{eq:component-energy-difference}
	and \eqref{eq:Dhn}, we obtain
	\[
	\mathcal E(\bff u_h^{n,i-1})
	-\mathcal E(\bff u_h^{n,i})
	=\mathcal D_{i,h}^n,
	\]
	which proves \eqref{eq:stage-energy-identity}.
	
	Next, since $B_{i,h}^n\geq0$, we have
	$b_{i,h}^n(\phi_h,\phi_h)\geq0$
	for all $\phi_h\in\mathcal V_h$.
	Moreover,
	\[
		(u_{i,h}^n)^2+2u_{i,h}^nz_{i,h}^n
		+3(z_{i,h}^n)^2=
		\frac13(u_{i,h}^n-z_{i,h}^n)^2
		+\frac23(u_{i,h}^n+2z_{i,h}^n)^2
		\geq\frac{\tau^2}{3}(v_{i,h}^n)^2.
	\]
	It follows that
	\begin{align}
		\frac{\mu_i}{4}
		\int_{\mathcal O}
		(u_{i,h}^n-z_{i,h}^n)^2
		\left(
		(u_{i,h}^n)^2+2u_{i,h}^nz_{i,h}^n
		+3(z_{i,h}^n)^2
		\right)\,\dx
		\geq
		\frac{\mu_i\tau^4}{12}
		\norm{v_{i,h}^n}{L^4}^4.
		\label{eq:quartic-remainder-bound}
	\end{align}
	Since $\mu_i\geq0$ and
	$\bnorm{z_{i,h}^n}{L^2}\geq1$,
	all terms in \eqref{eq:Dhn} are nonnegative.
	Summing \eqref{eq:stage-energy-identity}
	over $i=1,\ldots,m$ and using
	$\bff u_h^{n,0}=\bff u_h^n$ and
	$\bff u_h^{n,m}=\bff w_h^n$
	proves \eqref{eq:predictor-energy-identity}.
	Furthermore, using
	$b_{i,h}^n(v_{i,h}^n,v_{i,h}^n)
	\geq\bnorm{\nabla v_{i,h}^n}{L^2}^2$
	and \eqref{eq:quartic-remainder-bound}
	in \eqref{eq:Dhn} proves
	\eqref{eq:deterministic-dissipation-bound}.
	
	Finally, the nonnegativity of the right-hand side of
	\eqref{eq:unnormalized-energy-identity} gives
	\begin{align*}
		\frac12\norm{\nabla z_{i,h}^n}{L^2}^2
		&\leq
		\frac12b_{i,h}^n(z_{i,h}^n,z_{i,h}^n)
		+\frac{\mu_i}{4}\norm{z_{i,h}^n}{L^4}^4
		\leq
		\frac12b_{i,h}^n(u_{i,h}^n,u_{i,h}^n)
		+\frac{\mu_i}{4}\norm{u_{i,h}^n}{L^4}^4
		\leq\mathcal E(\bff u_h^{n,i-1})
		\leq\mathcal E(\bff u_h^n),
	\end{align*}
	where the last inequality follows from
	\eqref{eq:stage-energy-identity}.
	Summing over $i=1,\ldots,m$ then gives
	\[
	\sum_{i=1}^m
	\norm{\nabla z_{i,h}^n}{L^2}^2
	\leq 2m\mathcal E(\bff u_h^n).
	\]
	Moreover, by \eqref{eq:numerical-multiplier-bound}
	and \eqref{eq:stage-energy-identity}, we obtain
	\[
	0\leq\lambda_{i,h}^n
	\leq4\mathcal E(\bff u_h^{n,i-1})
	\leq4\mathcal E(\bff u_h^n).
	\]
	This proves \eqref{eq:predictor-H1-bound}.
\end{proof}

\begin{remark}\label{rem:deterministic-energy}
When all noise profiles vanish, $\bff u_h^{n+1}=\bff w_h^n$ and
\[
 \mathcal E(\bff u_h^{n+1})+\mathcal D_h^n
       =\mathcal E(\bff u_h^n)
\]
for every $h, \tau>0$. Thus, deterministic energy dissipation and
all componentwise $L^2$-constraints are preserved without any restriction coupling $h$ and $\tau$.
\end{remark}

We next investigate the long-time behavior of the deterministic
scheme when used to compute stationary solutions. In particular,
we show that its fixed points coincide with the solutions of the
discrete stationary problem, independently of the time-step size.

\begin{proposition}\label{pro:discrete-stationary}
	Suppose $g_i=0$ for all $i=1,\ldots,m$.
	Fix $h,\tau>0$ and let
	$\{\bff u_h^n\}_{n\geq0}$ be the sequence generated by
	Algorithm~\ref{alg:tangent-scheme} from
	$\bff u_h^0\in\mathcal M_h^m$.
	Then the following assertions hold:
	\begin{enumerate}
		\item A configuration $\bff u_h^\ast\in\mathcal M_h^m$
		is a fixed point of Algorithm~\ref{alg:tangent-scheme},
		in the sense that $\bff u_h^{n+1}=\bff u_h^\ast$
		whenever $\bff u_h^n=\bff u_h^\ast$,
		if and only if, for all $\phi_h\in\mathcal V_h$,
		\begin{equation}\label{eq:discrete-stationary}
				\inpro{\nabla u_{i,h}^\ast}{\nabla\phi_h}
				+\inpro{V_i u_{i,h}^\ast}{\phi_h}
				+\mu_i\inpro{(u_{i,h}^\ast)^3}{\phi_h}
				+\sum_{\substack{j=1\\j\ne i}}^m
				\beta_{ij}\inpro{u_{i,h}^\ast(u_{j,h}^\ast)^2}{\phi_h}
				=\lambda_{i,h}(\bff u_h^\ast)
				\inpro{u_{i,h}^\ast}{\phi_h},
		\end{equation}
		for $i=1,\ldots,m$, where $\lambda_{i,h}$ is
		defined in \eqref{eq:lambda-h}.
		
		\item For any number of iterations $N\geq1$,
		\begin{equation}\label{eq:deterministic-min-increment}
			\min_{0\leq n<N}\norm{\bff v_h^n}{L^2}
			\leq
			\left(
			\frac{\mathcal E(\bff u_h^0)-\mathcal E(\bff u_h^N)}
			{N\tau}
			\right)^{1/2}
			\leq
			\frac{\mathcal E(\bff u_h^0)^{1/2}}{\sqrt{N\tau}}.
		\end{equation}
		
		\item Every accumulation point of
		$\{\bff u_h^n\}_{n\geq0}$ in $(H_0^1)^m$
		satisfies \eqref{eq:discrete-stationary}.
	\end{enumerate}
\end{proposition}

\begin{proof}
	Since $g_i=0$ for all $i=1,\ldots,m$, we have
	$\bff u_h^{n+1}=\bff w_h^n$.
	Suppose first that
	$\bff u_h^{n+1}=\bff u_h^n=\bff u_h^\ast$.
	By \eqref{eq:predictor-energy-identity} and
	\eqref{eq:deterministic-dissipation-bound},
	\[
	\tau\norm{\bff v_h^n}{L^2}^2
	\leq\mathcal D_h^n
	=\mathcal E(\bff u_h^n)-\mathcal E(\bff u_h^{n+1})=0.
	\]
	Consequently, $v_{i,h}^n=0$ and
	$z_{i,h}^n=w_{i,h}^n=u_{i,h}^\ast$ for all $i=1,\ldots,m$.
	Substituting these identities into
	\eqref{eq:stage-potential} and
	\eqref{eq:numerical-multiplier-bound} gives
	$\lambda_{i,h}^n=\lambda_{i,h}(\bff u_h^\ast)$.
	Thus, \eqref{eq:error-multiplier-form} yields
	\eqref{eq:discrete-stationary}.
	
	Conversely, suppose that $\bff u_h^\ast$ satisfies
	\eqref{eq:discrete-stationary} and set
	$\bff u_h^n=\bff u_h^\ast$.
	Then $v_{1,h}^n=0$ solves \eqref{eq:tangent-solve}
	for $i=1$. By uniqueness in Lemma~\ref{lem:scheme-wellposed},
	we have $w_{1,h}^n=u_{1,h}^\ast$.
	Proceeding successively for $i=2,\ldots,m$ gives
	$v_{i,h}^n=0$ and $w_{i,h}^n=u_{i,h}^\ast$.
	Hence $\bff u_h^{n+1}=\bff u_h^\ast$,
	which proves the first assertion.
	
	Next, summing \eqref{eq:predictor-energy-identity}
	over $n=0,\ldots,N-1$ and using
	\eqref{eq:deterministic-dissipation-bound}, we obtain
	\begin{equation}\label{eq:deterministic-long-time-dissipation}
		\sum_{n=0}^{N-1}
		\left(
		\tau\norm{\bff v_h^n}{L^2}^2
		+\frac{\tau^2}{2}\norm{\nabla\bff v_h^n}{L^2}^2
		\right)
		\leq
		\mathcal E(\bff u_h^0)-\mathcal E(\bff u_h^N).
	\end{equation}
	Since
	\[
	N\tau\min_{0\leq n<N}\norm{\bff v_h^n}{L^2}^2
	\leq\sum_{n=0}^{N-1}\tau\norm{\bff v_h^n}{L^2}^2,
	\]
	\eqref{eq:deterministic-min-increment} follows from
	\eqref{eq:deterministic-long-time-dissipation}
	and the nonnegativity of $\mathcal E$.
	
	Moreover, since $\tau>0$ is fixed, letting $N\to\infty$
	in \eqref{eq:deterministic-long-time-dissipation} gives
	\[
	\sum_{n=0}^\infty\norm{\bff v_h^n}{H^1}^2<\infty,
	\qquad
	\lim_{n\to\infty}\norm{\bff v_h^n}{H^1}=0.
	\]
	For fixed $h$, the discrete constraint manifold
	$\mathcal M_h^m$ is compact in $(H_0^1)^m$.
	Let $\{\bff u_h^{n_k}\}_{k\geq1}$ be any subsequence
	converging to some $\bff u_h^\ast\in\mathcal M_h^m$
	in $(H_0^1)^m$.
	By $z_{i,h}^{n_k}=u_{i,h}^{n_k}+\tau v_{i,h}^{n_k}$
	and \eqref{eq:deterministic-normalization}, we have
	\[
	\bff z_h^{n_k}\to\bff u_h^\ast,
	\qquad
	\bff w_h^{n_k}\to\bff u_h^\ast
	\qquad\text{in }(H_0^1)^m.
	\]
	Consequently, \eqref{eq:stage-potential} and
	\eqref{eq:numerical-multiplier-bound} yield
	\[
	\lambda_{i,h}^{n_k}\to\lambda_{i,h}(\bff u_h^\ast),
	\qquad i=1,\ldots,m.
	\]
	Passing to the limit in \eqref{eq:error-multiplier-form}
	along this subsequence gives \eqref{eq:discrete-stationary},
	which proves the third assertion.
	This completes the proof of the proposition.
\end{proof}

\begin{remark}[Computation of stationary states]
	Proposition~\ref{pro:discrete-stationary} shows that
	the time discretization introduces no additional
	consistency error in the stationary equations.
	Moreover, \eqref{eq:deterministic-min-increment}
	suggests the stopping criterion
	\begin{equation}\label{eq:stationary-stopping-criterion}
		\norm{\bff v_h^n}{L^2}\leq\varepsilon
	\end{equation}
	for a prescribed tolerance $\varepsilon>0$.
	In particular, this criterion is satisfied within $N$
	iterations whenever
	\[
	N\tau\geq\frac{\mathcal E(\bff u_h^0)}{\varepsilon^2}.
	\]
	Since the tangent increments are already computed in
	Algorithm~\ref{alg:tangent-scheme}, checking
	\eqref{eq:stationary-stopping-criterion}
	requires no additional finite element solve.
	
	For a direct assessment of the accuracy of the stationary
	equations, one may also monitor the discrete residual
	\[
	R_{i,h}^n \coloneq
	A_hu_{i,h}^n+
	\Pi_h\left(
	V_i u_{i,h}^n+\mu_i(u_{i,h}^n)^3
	+u_{i,h}^n\sum_{\substack{j=1\\j\ne i}}^m
	\beta_{ij}(u_{j,h}^n)^2
	\right)
	-\lambda_{i,h}(\bff u_h^n)u_{i,h}^n.
	\]
	Indeed, projecting \eqref{eq:error-multiplier-form}
	onto $\mathcal K_h(u_{i,h}^n)$ and using
	\eqref{eq:stage-potential}, we obtain
	\[
	\norm{R_{i,h}^n}{L^2}
	\leq\norm{v_{i,h}^n}{L^2}
	+C_h\left(
	\norm{z_{i,h}^n-u_{i,h}^n}{L^2}
	+\sum_{j=1}^{i-1}
	\norm{w_{j,h}^n-u_{j,h}^n}{L^2}
	\right),
	\]
	where we used \eqref{eq:predictor-H1-bound},
	the energy dissipation, and equivalence of norms
	on $\mathcal V_h$.
	Since
	\[
	\norm{w_{i,h}^n-u_{i,h}^n}{L^2}
	\leq2\norm{z_{i,h}^n-u_{i,h}^n}{L^2}
	=2\tau\norm{v_{i,h}^n}{L^2},
	\]
	it follows that
	\begin{equation}\label{eq:stationary-residual-bound}
		\left(\sum_{i=1}^m\norm{R_{i,h}^n}{L^2}^2\right)^{1/2}
		\leq(1+C_h\tau)\norm{\bff v_h^n}{L^2},
	\end{equation}
	where $C_h$ is independent of $n$ and $\tau$.
	Thus, for fixed $h$ and $\tau$, a sufficiently small
	tangent increment ensures a correspondingly small
	residual of the discrete stationary problem.
\end{remark}


\subsection{Stochastic energy stability and moment bounds}
\label{subsec:stochastic-stability}

We now estimate the change in energy caused by the stochastic
increment following the deterministic component sweep.
The following corollary of
Lemma~\ref{lem:discrete-noise-multiplier}
provides the bounds needed to expand the quadratic and
quartic terms of the energy.

\begin{corollary}[Energy bounds for the stochastic increment]
	\label{cor:noise-multiplier-energy}
	Let $\bff w_h\in\mathcal M_h^m$. For each
	$i=1,\ldots,m$, let $y_{i,h}$ be any one of
	\begin{equation}\label{eq:choice}
	w_{i,h},\qquad
	q_{i,h}(w_{i,h}),\qquad
	P_{w_{i,h}}\kappa_{i,h}(w_{i,h}).
	\end{equation}
	Then,
	\begin{equation}\label{eq:noise-factor-H1}
		\begin{aligned}
			\norm{y_{i,h}}{L^2}&\leq C,
			\\
			\norm{y_{i,h}}{H^1}
			&\leq C(1+\norm{w_{i,h}}{H^1}).
		\end{aligned}
	\end{equation}
	For any $i,j\in\{1,\ldots,m\}$, let
	$y_{i,h}$ and $\widetilde y_{j,h}$ be chosen
	independently from the three functions \eqref{eq:choice} associated with
	components $i$ and $j$, respectively. Then
	\begin{equation}\label{eq:noise-factor-product}
		\norm{y_{i,h}\widetilde y_{j,h}}{L^2}^2
		\leq C\left(
		1+\norm{\nabla w_{i,h}}{L^2}^2
		+\norm{\nabla w_{j,h}}{L^2}^2
		+\norm{w_{i,h}w_{j,h}}{L^2}^2
		\right).
	\end{equation}
	In particular, \eqref{eq:noise-factor-product}
	also holds for two independently chosen functions
	associated with the same component $i=j$.
	
	Moreover, for fixed $\bff w_h$, consider the polynomial
	\[
	\mathcal E\Bigl(
	\bigl(
	w_{i,h}+s_iq_{i,h}(w_{i,h})
	+t_iP_{w_{i,h}}\kappa_{i,h}(w_{i,h})
	\bigr)_{i=1}^m
	\Bigr)
	\]
	in the real variables
	$s_1,\ldots,s_m,t_1,\ldots,t_m$.
	Every coefficient of this polynomial is bounded
	in absolute value by
	$C(1+\mathcal E(\bff w_h))$.
	The constants are independent of $h$.
\end{corollary}

\begin{proof}
	Since $\norm{w_{i,h}}{L^2}=1$, the $L^2$-stability
	of $\Pi_h$ and the definition of $c_{i,h}$ give
	\[
	\norm{\mathscr G_{i,h}w_{i,h}}{L^2}
	\leq\norm{g_i}{L^\infty},
	\qquad
	|c_{i,h}(w_{i,h})|
	\leq\norm{g_i}{L^\infty}.
	\]
	By \eqref{eq:q-h},
	\eqref{eq:multiplicative-kappa-h}, and
	\eqref{eq:kappa-h-decomposition}, we have
	\begin{align*}
		q_{i,h}(w_{i,h})
		&=\mathscr G_{i,h}w_{i,h}
		-c_{i,h}(w_{i,h})w_{i,h},\\
		P_{w_{i,h}}\kappa_{i,h}(w_{i,h})
		&=\mathscr G_{i,h}^2w_{i,h}
		-2c_{i,h}(w_{i,h})\mathscr G_{i,h}w_{i,h}
		+
		\left(
		2c_{i,h}(w_{i,h})^2
		-\norm{\mathscr G_{i,h}w_{i,h}}{L^2}^2
		\right)w_{i,h}.
	\end{align*}
	Thus, each $y_{i,h}$ in the statement is a linear
	combination of $\mathscr G_{i,h}^k w_{i,h}$,
	$k=0,1,2$, with uniformly bounded coefficients.
	Applying \eqref{eq:noise-multiplier-stability}
	and noting that $\norm{w_{i,h}}{L^2}=1$ proves
	\eqref{eq:noise-factor-H1}.
	
	Similarly, applying \eqref{eq:noise-multiplier-product}
	with $v_h=w_{i,h}$ and $z_h=w_{j,h}$ gives
	\[
	\norm{y_{i,h}\widetilde y_{j,h}}{L^2}
	\leq C\left(
	\norm{w_{i,h}w_{j,h}}{L^2}
	+\norm{w_{i,h}}{H^1}
	+\norm{w_{j,h}}{H^1}
	+1
	\right).
	\]
	Squaring this inequality and using
	$\norm{w_{i,h}}{L^2}
	=\norm{w_{j,h}}{L^2}=1$
	proves \eqref{eq:noise-factor-product},
	including when $i=j$.
	
	It remains to estimate the coefficients of the
	polynomial in the statement.
	By \eqref{eq:noise-factor-H1} and the boundedness
	of $V_i$, the quadratic energy terms satisfy
	\begin{equation}\label{eq:noise-quadratic-bound}
		\left|
		\inpro{\nabla y_{i,h}}{\nabla\widetilde y_{i,h}}
		+\inpro{V_i y_{i,h}}{\widetilde y_{i,h}}
		\right|
		\leq C\left(
		1+\norm{\nabla w_{i,h}}{L^2}^2
		\right),
	\end{equation}
	for any two independently chosen functions
	$y_{i,h}$ and $\widetilde y_{i,h}$
	associated with component $i$.
	
	For the quartic terms, let
	$y_{i,h},\widetilde y_{i,h}$ and
	$y_{j,h},\widetilde y_{j,h}$ be independently
	chosen from their respective three functions \eqref{eq:choice}.
	By the Cauchy--Schwarz and Young inequalities,
	followed by \eqref{eq:noise-factor-product}, we obtain
	\begin{align}
		\left|
		\int_{\mathcal O}
		y_{i,h}\widetilde y_{i,h}
		y_{j,h}\widetilde y_{j,h}\,\dx
		\right|
		&\leq
		\norm{y_{i,h}y_{j,h}}{L^2}
		\norm{\widetilde y_{i,h}\widetilde y_{j,h}}{L^2}
		\notag\\
		&\leq
		C\left(
		1+\norm{\nabla w_{i,h}}{L^2}^2
		+\norm{\nabla w_{j,h}}{L^2}^2
		+\norm{w_{i,h}w_{j,h}}{L^2}^2
		\right).
		\label{eq:noise-quartic-bound}
	\end{align}
	For $i=j$, this bounds all coefficients arising
	from the self-interaction energy
	$\frac{\mu_i}{4}\norm{u_i}{L^4}^4$.
	For $i\ne j$, it bounds those arising from
	the competition energy
	$\frac{\beta_{ij}}{2}\norm{u_i u_j}{L^2}^2$.
	
	Indeed, expanding the polynomial in the statement,
	each coefficient is a finite linear combination of
	the quadratic and quartic expressions estimated in
	\eqref{eq:noise-quadratic-bound} and
	\eqref{eq:noise-quartic-bound}.
	Since $m$ is fixed, these estimates give the bound
	\begin{align*}
		1+\sum_{i=1}^m\norm{\nabla w_{i,h}}{L^2}^2
		+\sum_{i=1}^m\mu_i\norm{w_{i,h}}{L^4}^4+\sum_{i=1}^{m-1}\sum_{j=i+1}^m
		\beta_{ij}\norm{w_{i,h}w_{j,h}}{L^2}^2
		\leq C\bigl(1+\mathcal E(\bff w_h)\bigr),
	\end{align*}
	where $C$ is independent of $h$.
	This completes the proof.
\end{proof}

We now estimate the energy change caused by the stochastic
increment following the deterministic component sweep.
The following lemma combines the deterministic energy identity
\eqref{eq:predictor-energy-identity} with the stochastic
energy increment and establishes bounds for the latter.

\begin{lemma}\label{lem:stochastic-energy}
	Let $\mathcal D_h^n$ be defined by \eqref{eq:Dhn}.
	For every $n=0,\ldots,N-1$, the scheme satisfies,
	almost surely,
	\begin{equation}\label{eq:stochastic-energy-inequality}
		\mathcal E(\bff u_h^{n+1})+\mathcal D_h^n
		\leq \mathcal E(\bff u_h^n)+\mathfrak S_h^{n+1},
	\end{equation}
	where
	\begin{align}
		\mathfrak S_h^{n+1}
		&\coloneq
		\mathcal E\bigl((w_{i,h}^n+\xi_{i,h}^n)_{i=1}^m\bigr)
		-\mathcal E(\bff w_h^n)
		\notag\\
		&=
		\sum_{i=1}^m
		\left(
		\inpro{\nabla w_{i,h}^n}{\nabla\xi_{i,h}^n}
		+\inpro{V_iw_{i,h}^n}{\xi_{i,h}^n}
		\right)
		+\frac12\sum_{i=1}^m
		\left(
		\norm{\nabla\xi_{i,h}^n}{L^2}^2
		+\inpro{V_i\xi_{i,h}^n}{\xi_{i,h}^n}
		\right)
		\notag\\
		&\quad+\frac14\sum_{i=1}^m\mu_i
		\sum_{a=1}^4\binom4a
		\int_{\mathcal O}
		(w_{i,h}^n)^{4-a}(\xi_{i,h}^n)^a\,\dx
		\notag\\
		&\quad+\frac12\sum_{i=1}^{m-1}
		\sum_{j=i+1}^m\beta_{ij}
		\sum_{a=0}^2
		\sum_{\substack{b=0\\a+b\geq1}}^2
		\binom2a\binom2b
		\int_{\mathcal O}
		(w_{i,h}^n)^{2-a}(\xi_{i,h}^n)^a
		(w_{j,h}^n)^{2-b}(\xi_{j,h}^n)^b\,\dx.
		\label{eq:frak-Shn}
	\end{align}
	Moreover, there exists $C>0$, independent of
	$h$, $\tau$, and $n$, such that
	\begin{equation}\label{eq:stochastic-coefficient-bound}
		|\mathfrak S_h^{n+1}|
		\leq C\bigl(1+\mathcal E(\bff u_h^n)\bigr)
		\sum_{\ell=1}^4
		(|\Delta\bff W^n|+\tau)^\ell.
	\end{equation}
\end{lemma}

\begin{proof}
	By the tangency of $\xi_{i,h}^n$ and
	$\norm{w_{i,h}^n}{L^2}=1$, we have
	\[
	\norm{w_{i,h}^n+\xi_{i,h}^n}{L^2}^2
	=1+\norm{\xi_{i,h}^n}{L^2}^2
	\geq1.
	\]
	Consequently, the normalization step in
	Algorithm~\ref{alg:tangent-scheme} and the
	nonnegativity of $V_i$, $\mu_i$, and $\beta_{ij}$
	imply that
	\begin{equation}\label{eq:stochastic-normalization-energy}
		\mathcal E(\bff u_h^{n+1})
		\leq
		\mathcal E\bigl(
		(w_{i,h}^n+\xi_{i,h}^n)_{i=1}^m
		\bigr).
	\end{equation}
	Expanding the energy on the right-hand side of
	\eqref{eq:stochastic-normalization-energy}
	gives \eqref{eq:frak-Shn}. Hence,
	\[
	\mathcal E(\bff u_h^{n+1})
	\leq
	\mathcal E(\bff w_h^n)+\mathfrak S_h^{n+1}.
	\]
	Combining this inequality with
	\eqref{eq:predictor-energy-identity}
	proves \eqref{eq:stochastic-energy-inequality}.
	
	We next prove \eqref{eq:stochastic-coefficient-bound}.
	By the definition of the stochastic increment,
	\[
	\xi_{i,h}^n
	=
	q_{i,h}(w_{i,h}^n)\Delta W^{i,n}
	+\frac{\tau}{2}
	P_{w_{i,h}^n}\kappa_{i,h}(w_{i,h}^n).
	\]
	With $\bff w_h^n$ fixed, substituting the stochastic increments into
	\eqref{eq:frak-Shn} and applying
	Corollary~\ref{cor:noise-multiplier-energy},
	we see that $\mathfrak S_h^{n+1}$ is a polynomial
	in $\Delta W^{1,n},\ldots,\Delta W^{m,n}$ and $\tau$,
	of total degree at most four, with no term independent
	of both $\tau$ and the Brownian increments.
	Its coefficients are $\mathcal F_{t_n}$-measurable
	and bounded by $C(1+\mathcal E(\bff w_h^n))$.
	Consequently,
	\[
	|\mathfrak S_h^{n+1}|
	\leq C(1+\mathcal E(\bff w_h^n))
	\sum_{\ell=1}^4
	(|\Delta\bff W^n|+\tau)^\ell.
	\]
	Using \eqref{eq:predictor-energy-identity}
	proves \eqref{eq:stochastic-coefficient-bound}.
\end{proof}

The stochastic energy inequality in the previous lemma yields uniform moment
bounds for the discrete energy.

\begin{proposition}\label{pro:energy-moments}
	Let $\mathcal E$ and $\mathcal D_h^n$ be defined by
	\eqref{eq:energy} and \eqref{eq:Dhn}, respectively.
	For every $r\geq2$ and $0<\tau\leq1$, there exists
	$C_r>0$, independent of $h$ and $\tau$, such that
	\begin{equation}\label{eq:energy-moment-bound}
		\mathbb E\left[
		\max_{0\leq n\leq N}\bigl(1+\mathcal E(\bff u_h^n)\bigr)^r
		+\left(\sum_{n=0}^{N-1}\mathcal D_h^n\right)^r
		\right]\leq C_r.
	\end{equation}
	In particular,
	\begin{align}
		&\mathbb E\Biggl[
		\left(\sum_{n=0}^{N-1}\sum_{i=1}^m
		\tau\norm{v_{i,h}^n}{L^2}^2\right)^r
		+\left(\sum_{n=0}^{N-1}\sum_{i=1}^m
		\tau^2\norm{\nabla v_{i,h}^n}{L^2}^2\right)^r
		\notag\\
		&\qquad+
		\left(\sum_{n=0}^{N-1}\sum_{i=1}^m
		\mu_i\tau^4\norm{v_{i,h}^n}{L^4}^4\right)^r
		+\left(\sum_{n=0}^{N-1}\sum_{i=1}^m
		\tau^2\norm{v_{i,h}^n}{L^2}^2
		b_{i,h}^n(w_{i,h}^n,w_{i,h}^n)\right)^r
		\Biggr]\leq C_r.
		\label{eq:v-L2-L4-H1-moment}
	\end{align}
\end{proposition}

\begin{proof}
	Set $Y_h^n:=1+\mathcal E(\bff u_h^n)$.
	By \eqref{eq:discrete-data-bound}, $Y_h^0$ is
	uniformly bounded. We first estimate the conditional moments
	of $\mathfrak S_h^{n+1}$ defined in~\eqref{eq:frak-Shn}.
	
	Since $\Delta\bff W^n\sim \mathcal N(0,\tau I_m)$ is independent of
	$\mathcal F_{t_n}$, we have, for every $s\geq1$ and $\tau\in (0,1)$,
	\begin{equation}\label{eq:Gaussian-moment-bounds}
		\begin{aligned}
			\mathbb E_n[\Delta W^{i,n}]&=0,
			\\
			\mathbb E_n[\Delta W^{i,n}\Delta W^{j,n}]
			&=\tau\delta_{ij},
			\\
			\mathbb E_n\left[
			(|\Delta\bff W^n|+\tau)^s
			\right] &\leq C_{m,s}\tau^{s/2}.
		\end{aligned}
	\end{equation}
	By \eqref{eq:frak-Shn} and the definition of
	$\xi_{i,h}^n$, the stochastic energy increment
	$\mathfrak S_h^{n+1}$ is a polynomial in
	$\Delta W^{1,n},\ldots,\Delta W^{m,n}$ and $\tau$,
	whose coefficients are $\mathcal F_{t_n}$-measurable
	and bounded by $CY_h^n$.
	The terms linear in $\Delta W^{i,n}$ have zero
	conditional expectation, while all remaining
	monomials contain either a factor $\tau$ or at
	least two Brownian increments.
	Thus, by \eqref{eq:Gaussian-moment-bounds}, we infer that
	\begin{equation}\label{eq:En-Sn1}
		\left|\mathbb E_n[\mathfrak S_h^{n+1}]\right|
		\leq CY_h^n\left(\tau+\sum_{\ell=2}^4\tau^{\ell/2}\right)
		\leq C\tau Y_h^n.
	\end{equation}
	Moreover, \eqref{eq:stochastic-coefficient-bound}
	and \eqref{eq:Gaussian-moment-bounds} give
	\begin{align*}
		\mathbb E_n[|\mathfrak S_h^{n+1}|^r]
		&\leq C_r(Y_h^n)^r
		\sum_{\ell=1}^4
		\mathbb E_n\left[
		(|\Delta\bff W^n|+\tau)^{\ell r}
		\right]
		\\
		&\leq C_r(Y_h^n)^r
		\sum_{\ell=1}^4\tau^{\ell r/2}
		\leq C_r\tau^{r/2}(Y_h^n)^r.
	\end{align*}
	Define
	$\Delta M_h^{n+1}
	:=\mathfrak S_h^{n+1}
	-\mathbb E_n[\mathfrak S_h^{n+1}]$.
	Then, $\mathbb E_n[\Delta M_h^{n+1}]=0$, and
	conditional Jensen's inequality yields
	\begin{equation}\label{eq:Delta-M-moment}
		\mathbb E_n[|\Delta M_h^{n+1}|^r]
		\leq C_r\mathbb E_n[|\mathfrak S_h^{n+1}|^r]
		\leq C_r\tau^{r/2}(Y_h^n)^r.
	\end{equation}
	
	By \eqref{eq:stochastic-energy-inequality}
	and \eqref{eq:En-Sn1}, we obtain
	\begin{equation}\label{eq:energy-recursion}
		Y_h^{n+1}+\mathcal D_h^n
		\leq(1+C\tau)Y_h^n+\Delta M_h^{n+1}.
	\end{equation}
	Summing over $n=0,\ldots,k-1$ gives
	\begin{equation}\label{eq:summed-energy-recursion}
		Y_h^k+\sum_{n=0}^{k-1}\mathcal D_h^n
		\leq Y_h^0+C\tau\sum_{n=0}^{k-1}Y_h^n
		+\sum_{n=0}^{k-1}\Delta M_h^{n+1},
		\qquad 0\leq k\leq N.
	\end{equation}
	Since $\mathcal D_h^n\geq0$, taking the maximum
	over $0\leq k\leq\ell$, raising to the power $r$,
	and taking expectations, we obtain
	\begin{align}
		\mathbb E\left[
		\max_{0\leq k\leq\ell}(Y_h^k)^r
		\right]
		&\leq C_r
		+C_r\mathbb E\left[
		\left(\tau\sum_{n=0}^{\ell-1}Y_h^n\right)^r
		\right]
		+C_r\mathbb E\left[
		\max_{0\leq k\leq\ell}
		\left|\sum_{n=0}^{k-1}\Delta M_h^{n+1}\right|^r
		\right]
		\notag\\
		&\leq C_{r,T}
		+C_{r,T}\tau\sum_{n=0}^{\ell-1}
		\mathbb E\left[
		\max_{0\leq j\leq n}(Y_h^j)^r
		\right]
		+C_r\mathbb E\left[
		\max_{0\leq k\leq\ell}
		\left|\sum_{n=0}^{k-1}\Delta M_h^{n+1}\right|^r
		\right],
		\label{eq:energy-before-BDG}
	\end{align}
	where we also used the discrete Jensen inequality.
	
	Since $\Delta M_h^{n+1}$ are martingale
	differences, the discrete Burkholder--Davis--Gundy
	inequality and \eqref{eq:Delta-M-moment} imply that
	\begin{align}
		\mathbb E\left[
		\max_{0\leq k\leq\ell}
		\left|\sum_{n=0}^{k-1}\Delta M_h^{n+1}\right|^r
		\right]
		&\leq C_r\mathbb E\left[
		\left(\sum_{n=0}^{\ell-1}|\Delta M_h^{n+1}|^2\right)^{r/2}
		\right]
		\notag\\
		&\leq C_r\ell^{r/2-1}
		\sum_{n=0}^{\ell-1}
		\mathbb E\bigl[|\Delta M_h^{n+1}|^r\bigr]
		\notag\\
		&\leq C_r(\ell\tau)^{r/2-1}
		\tau\sum_{n=0}^{\ell-1}\mathbb E[(Y_h^n)^r]
		\notag\\
		&\leq C_{r,T}\tau
		\sum_{n=0}^{\ell-1}
		\mathbb E\left[
		\max_{0\leq j\leq n}(Y_h^j)^r
		\right].
		\label{eq:BDG-est-Mh}
	\end{align}
	Substituting \eqref{eq:BDG-est-Mh}
	into \eqref{eq:energy-before-BDG}, we obtain
	\[
	\mathbb E\left[
	\max_{0\leq k\leq\ell}(Y_h^k)^r
	\right]
	\leq C_{r,T}
	+C_{r,T}\tau\sum_{n=0}^{\ell-1}
	\mathbb E\left[
	\max_{0\leq j\leq n}(Y_h^j)^r
	\right].
	\]
	Therefore, the discrete Gronwall inequality gives
	\begin{equation}\label{eq:energy-max-moment}
		\mathbb E\left[
		\max_{0\leq n\leq N}(Y_h^n)^r
		\right]\leq C_r.
	\end{equation}
	
	Next, taking $k=N$ in
	\eqref{eq:summed-energy-recursion} and using
	$Y_h^N\geq0$, we have
	\[
	\sum_{n=0}^{N-1}\mathcal D_h^n
	\leq Y_h^0+C\tau\sum_{n=0}^{N-1}Y_h^n
	+\left|\sum_{n=0}^{N-1}\Delta M_h^{n+1}\right|.
	\]
	Raising to the power $r$, taking expectations,
	and applying \eqref{eq:BDG-est-Mh} with
	$\ell=N$, we obtain
	\begin{align*}
		\mathbb E\left[
		\left(\sum_{n=0}^{N-1}\mathcal D_h^n\right)^r
		\right]
		\leq C_r
		+C_{r,T}\tau\sum_{n=0}^{N-1}
		\mathbb E[(Y_h^n)^r]
		\leq C_r,
	\end{align*}
	where the last inequality follows from
	\eqref{eq:energy-max-moment}.
	Together with \eqref{eq:energy-max-moment},
	this proves \eqref{eq:energy-moment-bound}.
	
	Finally, \eqref{eq:Dhn} and
	\eqref{eq:deterministic-dissipation-bound}
	imply that
	\begin{align*}
		&\sum_{n=0}^{N-1}\sum_{i=1}^m
		\Bigl(
		\tau\norm{v_{i,h}^n}{L^2}^2
		+\tau^2\norm{\nabla v_{i,h}^n}{L^2}^2
		+\mu_i\tau^4\norm{v_{i,h}^n}{L^4}^4
		+\tau^2\norm{v_{i,h}^n}{L^2}^2
		b_{i,h}^n(w_{i,h}^n,w_{i,h}^n)
		\Bigr)
		\leq12\sum_{n=0}^{N-1}\mathcal D_h^n.
	\end{align*}
	Since all terms on the left-hand side are
	nonnegative, raising this inequality to
	the power $r$ and applying
	\eqref{eq:energy-moment-bound} proves
	\eqref{eq:v-L2-L4-H1-moment}.
\end{proof}

\section{Error estimates}
\label{sec:error-analysis}

In this section, we establish error estimates in the maximum
$L^2$-norm and the time-integrated $H^1$-seminorm.
We first compare the exact solution with a linear parabolic projection and then estimate the difference between this projection and the fully discrete solution.

The exact-solution estimates proved in Appendix~\ref{sec:regularity}
give, for every $r\geq2$ and $\varepsilon\in(0,1/2)$,
\begin{equation}\label{eq:regularity-required}
 \bff u\in L^r\Bigl(\Omega;
 C\bigl([0,T];\D(A)^m\bigr)\cap
 C^{1/2-\varepsilon}\bigl([0,T];(H_0^1)^m\bigr)\cap
 L^2\bigl(0,T;\D(A^{3/2})^m\bigr)\Bigr).
\end{equation}
We also use the moment bounds for the drift and diffusion
in \eqref{eq:exact-sup-forcing} and the integrated temporal
regularity estimate~\eqref{eq:exact-integrated-time-regularity}.

\subsection{The auxiliary semi-discrete problem}
\label{subsec:semidiscrete-problem}

To derive optimal-order error estimates, we introduce an auxiliary semi-discrete problem.
Let $\bff w_h(t)$ solve
\begin{equation}\label{eq:parabolic-projection}
 \begin{aligned}
  \inpro{\mathrm d\bff w_h}{\bff\phi_h}
  +\inpro{\nabla\bff w_h}{\nabla\bff\phi_h}\dt
  &=\inpro{\mathscr F(\bff u)}{\bff\phi_h}\dt
    +\sum_{i=1}^m\inpro{q_i(u_i)}{\phi_{i,h}}\,\mathrm dW^i,
       \qquad\bff\phi_h\in\mathcal V_h^m,\\
  \bff w_h(0)&=\bff u_h^0.
 \end{aligned}
\end{equation}
Equivalently,
\begin{equation}\label{eq:dwh-symbolic}
 \mathrm d\bff w_h+A_h\bff w_h\,\dt
 =\Pi_h\mathscr F(\bff u)\,\dt
       +\Pi_h\bff q(\bff u)\,\mathrm d\bff W.
\end{equation}
This linear finite-dimensional equation has a unique continuous adapted
solution. The process $\bff w_h(t)$ is only used for comparison and need
not belong to $\mathcal M_h^m$.

Set $S(t)=e^{-tA}$ and $S_h(t)=e^{-tA_h}$. We can write $\bff u$ and $\bff w_h$ in their mild formulations:
\begin{align}
 \bff u(t)&=S(t)\bff u_0
 +\int_0^tS(t-s)\mathscr F(\bff u(s))\,\ds
 +\int_0^tS(t-s)\bff q(\bff u(s))\,\mathrm d\bff W(s),
 \label{eq:u-mild}\\
 \bff w_h(t)&=S_h(t)\bff u_h^0
 +\int_0^tS_h(t-s)\Pi_h\mathscr F(\bff u(s))\,\ds
 +\int_0^tS_h(t-s)\Pi_h\bff q(\bff u(s))\,\mathrm d\bff W(s).
 \label{eq:wh-mild}
\end{align}

We first establish uniform higher-order spatial estimates for
the parabolic projection $\bff w_h$ defined by
\eqref{eq:parabolic-projection}.

\begin{proposition}\label{pro:parabolic-projection-H2}
	For every $r\geq2$, there exists $C_r>0$, independent
	of $h$, such that
	\begin{equation}\label{eq:parabolic-projection-H2}
		\mathbb E\left[
		\sup_{0\leq t\leq T}\norm{A_h\bff w_h(t)}{L^2}^{2r}
		+\left(\int_0^T\norm{A_h^{3/2}\bff w_h(t)}{L^2}^2\dt\right)^r
		\right]\leq C_r.
	\end{equation}
\end{proposition}

\begin{proof}
	Applying It\^o's formula to
	$\norm{A_h\bff w_h(t)}{L^2}^2$
	in \eqref{eq:dwh-symbolic}, and using the independence
	of $W^1,\ldots,W^m$, we obtain
	\begin{align*}
		&\norm{A_h\bff w_h(t)}{L^2}^2
		+2\int_0^t\norm{A_h^{3/2}\bff w_h}{L^2}^2\ds\\
		&\quad=
		\norm{A_h\bff u_h^0}{L^2}^2
		+2\int_0^t
		\inpro{A_h^{1/2}\Pi_h\mathscr F(\bff u)}
		{A_h^{3/2}\bff w_h}\ds
		+\int_0^t\norm{A_h\Pi_h\bff q(\bff u)}{L^2}^2\ds\\
		&\qquad+
		2\sum_{i=1}^m\int_0^t
		\inpro{A_hw_{i,h}}{A_h\Pi_hq_i(u_i)}
		\,\mathrm dW^i.
	\end{align*}
	By Young's inequality, we have
	\begin{align}
		&\norm{A_h\bff w_h(t)}{L^2}^2
		+\int_0^t\norm{A_h^{3/2}\bff w_h}{L^2}^2\ds
		\notag\\
		&\quad\leq
		\norm{A_h\bff u_h^0}{L^2}^2
		+\int_0^t\left(
		\norm{A_h^{1/2}\Pi_h\mathscr F(\bff u)}{L^2}^2
		+\norm{A_h\Pi_h\bff q(\bff u)}{L^2}^2
		\right)\ds
		\notag\\
		&\qquad+
		2\sum_{i=1}^m\int_0^t
		\inpro{A_hw_{i,h}}{A_h\Pi_hq_i(u_i)}
		\,\mathrm dW^i.
		\label{eq:parabolic-projection-H2-energy}
	\end{align}
	We observe that, by \eqref{eq:Ph-stability},
	\eqref{eq:Ah-Ph-stability}, and
	\eqref{eq:exact-sup-forcing},
	\begin{align}
		&\mathbb E\left[
		\left(\int_0^T
		\left(
		\norm{A_h^{1/2}\Pi_h\mathscr F(\bff u)}{L^2}^2
		+\norm{A_h\Pi_h\bff q(\bff u)}{L^2}^2
		\right)\dt\right)^r
		\right]
		\notag\\
		&\quad\leq
		C_{r,T}\mathbb E\left[
		\sup_{0\leq t\leq T}
		\left(
		\norm{\mathscr F(\bff u(t))}{H^1}^{2r}
		+\norm{\bff q(\bff u(t))}{H^2}^{2r}
		\right)
		\right]
		\leq C_r.
		\label{eq:parabolic-projection-forcing-bound}
	\end{align}
	Moreover, since the Brownian motions are independent,
	the Burkholder--Davis--Gundy inequality gives
	\begin{align*}
		&\mathbb E\left[
		\sup_{0\leq t\leq T}
		\left|
		\sum_{i=1}^m\int_0^t
		\inpro{A_hw_{i,h}}{A_h\Pi_hq_i(u_i)}
		\,\mathrm dW^i
		\right|^r
		\right]\\
		&\quad\leq
		C_r\mathbb E\left[
		\left(
		\int_0^T\sum_{i=1}^m
		\left|
		\inpro{A_hw_{i,h}}{A_h\Pi_hq_i(u_i)}
		\right|^2\dt
		\right)^{r/2}
		\right]\\
		&\quad\leq
		C_r\mathbb E\left[
		\sup_{0\leq t\leq T}
		\norm{A_h\bff w_h(t)}{L^2}^{r}
		\left(
		\int_0^T\norm{A_h\Pi_h\bff q(\bff u)}{L^2}^2\dt
		\right)^{r/2}
		\right]\\
		&\quad\leq
		\delta\mathbb E\left[
		\sup_{0\leq t\leq T}
		\norm{A_h\bff w_h(t)}{L^2}^{2r}
		\right]
		+C_{r,\delta},
	\end{align*}
	where the last inequality follows from Young's inequality
	and \eqref{eq:parabolic-projection-forcing-bound}.
	
	Consequently, taking the supremum over $t\in[0,T]$ in
	\eqref{eq:parabolic-projection-H2-energy}, and also
	evaluating that inequality at $t=T$, we infer from
	\eqref{eq:discrete-data-bound} and
	\eqref{eq:parabolic-projection-forcing-bound} that
	\begin{align*}
		\mathbb E\left[
		\sup_{0\leq t\leq T}
		\norm{A_h\bff w_h(t)}{L^2}^{2r}
		+\left(
		\int_0^T\norm{A_h^{3/2}\bff w_h(t)}{L^2}^2\dt
		\right)^r
		\right]
		\leq
		C_r+\delta\mathbb E\left[
		\sup_{0\leq t\leq T}
		\norm{A_h\bff w_h(t)}{L^2}^{2r}
		\right].
	\end{align*}
	Choosing $\delta>0$ sufficiently small and absorbing
	the last term proves
	\eqref{eq:parabolic-projection-H2}.
\end{proof}

The standard parabolic finite element estimates~\cite[Lemma~4.1(i)]{Kru14} give, for all $t>0$,
\begin{alignat}{2}
 \norm{(S(t)-S_h(t)\Pi_h)\bff v}{L^2}
 &\leq Ch^2\norm{\bff v}{H^2},
 &&\quad\bff v\in\D(A)^m,
 \label{eq:semigroup-error-H2}\\
 \norm{(S(t)-S_h(t)\Pi_h)\bff v}{L^2}
 &\leq Ch^2t^{-1/2}\norm{\bff v}{H^1},
 &&\quad\bff v\in(H_0^1)^m.
 \label{eq:semigroup-error-H1}
\end{alignat}
Consequently,
\begin{equation}\label{eq:deterministic-convolution-error}
 \sup_{t\leq T}\norm{
 \int_0^t(S(t-s)-S_h(t-s)\Pi_h)\bff f(s)\,\ds}{L^2}
 \leq C_Th^2\norm{\bff f}{L^\infty(0,T;H^1_0)}.
\end{equation}

The following lemma establishes the spatial approximation
error of the parabolic projection $\bff w_h$ defined by
\eqref{eq:parabolic-projection}.

\begin{lemma}\label{lem:parabolic-projection}
	For every $r\geq2$, there exists $C_r>0$, independent
	of $h$, such that
	\begin{align}
		\mathbb E\left[
		\sup_{0\leq t\leq T}
		\norm{\bff u(t)-\bff w_h(t)}{L^2}^r
		\right]
		&\leq C_rh^{2r},
		\label{eq:parabolic-projection-L2}\\
		\mathbb E\left[
		\left(\int_0^T
		\norm{\nabla(\bff u-\bff w_h)}{L^2}^2\dt
		\right)^{r/2}
		\right]
		&\leq C_rh^r.
		\label{eq:parabolic-projection-H1}
	\end{align}
\end{lemma}

\begin{proof}
	Let $E_h(t):=S(t)-S_h(t)\Pi_h$.
	Subtracting the mild formulations
	\eqref{eq:u-mild} and \eqref{eq:wh-mild}, we obtain
	\begin{equation}\label{eq:parabolic-projection-error-mild}
		\begin{aligned}
			\bff u(t)-\bff w_h(t)
			&=E_h(t)\bff u_0
			+S_h(t)(\Pi_h\bff u_0-\bff u_h^0)\\
			&\quad+\int_0^tE_h(t-s)\mathscr F(\bff u(s))\,\ds
			+\int_0^tE_h(t-s)\bff q(\bff u(s))\,\mathrm d\bff W(s).
		\end{aligned}
	\end{equation}
	By the definition of $\bff u_h^0$ and
	$\norm{u_{i,0}}{L^2}=1$, we have
	\begin{align}
		\norm{\Pi_h\bff u_0-\bff u_h^0}{L^2}
		\leq\norm{\Pi_h\bff u_0-\bff u_0}{L^2}
		+2\norm{R_h\bff u_0-\bff u_0}{L^2}
		\leq Ch^2\norm{\bff u_0}{H^2}.
		\label{eq:Pih-u0-u0}
	\end{align}
	Consequently, \eqref{eq:semigroup-error-H2},
	\eqref{eq:deterministic-convolution-error},
	and the contractivity of $S_h$ imply
	\begin{align}
		&\sup_{0\leq t\leq T}
		\Biggl\|
		E_h(t)\bff u_0
		+S_h(t)(\Pi_h\bff u_0-\bff u_h^0)
		+\int_0^tE_h(t-s)\mathscr F(\bff u(s))\,\ds
		\Biggr\|_{L^2}
		\notag\\
		&\qquad\leq
		C_T h^2\Bigl(
		\norm{\bff u_0}{H^2}
		+\sup_{0\leq t\leq T}
		\norm{\mathscr F(\bff u(t))}{H^1}
		\Bigr).
		\label{eq:parabolic-projection-deterministic-bound}
	\end{align}
	Taking the $r$-th moment of
	\eqref{eq:parabolic-projection-deterministic-bound}
	and applying \eqref{eq:exact-sup-forcing}, we obtain
	\begin{align*}
		&\mathbb E\left[
		\sup_{0\leq t\leq T}
		\Biggl\|
		E_h(t)\bff u_0
		+S_h(t)(\Pi_h\bff u_0-\bff u_h^0)
		+\int_0^t E_h(t-s)\mathscr F(\bff u(s))\,\ds
		\Biggr\|_{L^2}^r
		\right]\\
		&\quad\leq
		C_{r,T}h^{2r}
		\left(
		\norm{\bff u_0}{H^2}^r
		+\mathbb E\Biggl[
		\sup_{0\leq t\leq T}
		\norm{\mathscr F(\bff u(t))}{H^1}^r
		\Biggr]
		\right)
		\leq C_rh^{2r}.
	\end{align*}

	We next estimate the stochastic convolution in
	\eqref{eq:parabolic-projection-error-mild}.
	Let $r>2$ and choose $\alpha\in (1/r,1/2)$. Define
	\begin{align*}
		\bff Y(s)
		&:=\int_0^s(s-a)^{-\alpha}S(s-a)
		\bff q(\bff u(a))\,\mathrm d\bff W(a),\\
		\bff Y_h(s)
		&:=\int_0^s(s-a)^{-\alpha}S_h(s-a)\Pi_h
		\bff q(\bff u(a))\,\mathrm d\bff W(a).
	\end{align*}
	By the Da Prato--Kwapie\'n--Zabczyk factorization formula~\cite[Proposition~5.9 and Theorem~5.10]{DaZab14}, we have
	\begin{align*}
		&\int_0^tE_h(t-s)\bff q(\bff u(s))\,\mathrm d\bff W(s)
		=
		\frac{\sin(\pi\alpha)}{\pi}
		\int_0^t(t-s)^{\alpha-1}
		\left[
		E_h(t-s)\bff Y(s)
		+S_h(t-s)(\Pi_h\bff Y(s)-\bff Y_h(s))
		\right]\ds.
	\end{align*}
	Applying \eqref{eq:semigroup-error-H2},
	the $L^2$-contractivity of $S_h$, and
	H\"older's inequality, we obtain
	\begin{align}
		&\mathbb E\left[
		\sup_{0\leq t\leq T}
		\left\|
		\int_0^tE_h(t-s)\bff q(\bff u(s))
		\,\mathrm d\bff W(s)
		\right\|_{L^2}^r
		\right]
		\notag\\
		&\quad\leq
		C_{r,\alpha,T}\int_0^T
		\left(
		h^{2r}\mathbb E\left[
		\norm{\bff Y(s)}{H^2}^r
		\right]
		+\mathbb E\left[
		\norm{\Pi_h\bff Y(s)-\bff Y_h(s)}{L^2}^r
		\right]
		\right)\ds,
		\label{eq:parabolic-factorization-bound}
	\end{align}
	where we used $\alpha>1/r$ to ensure that
	$(t-s)^{\alpha-1}\in L^{r/(r-1)}(0,t)$
	uniformly for $t\in[0,T]$.
	
	We now estimate the two terms on the right-hand side of \eqref{eq:parabolic-factorization-bound}. By the Burkholder--Davis--Gundy
	inequality, the boundedness of $S(t)$ on
	$\D(A)$, and \eqref{eq:exact-sup-forcing}, we have
	\begin{align*}
		\mathbb E\left[\norm{\bff Y(s)}{H^2}^r\right]
		&\leq C_r\mathbb E\left[
		\left(\int_0^s(s-a)^{-2\alpha}
		\norm{\bff q(\bff u(a))}{H^2}^2\,\mathrm da
		\right)^{r/2}\right]\\
		&\leq C_r
		\left(\int_0^s(s-a)^{-2\alpha}\,\mathrm da\right)^{r/2}
		\leq C_rs^{(1/2-\alpha)r}.
	\end{align*}
	Moreover, the definitions of $\bff Y$ and $\bff Y_h$
	give
	\[
	\Pi_h\bff Y(s)-\bff Y_h(s)
	=\int_0^s(s-a)^{-\alpha}\Pi_h E_h(s-a)
	\bff q(\bff u(a))\,\mathrm d\bff W(a).
	\]
	Hence, by the $L^2$-stability of $\Pi_h$,
	\eqref{eq:semigroup-error-H2}, and the
	Burkholder--Davis--Gundy inequality,
	\begin{align*}
		\mathbb E\bigl[
		\norm{\Pi_h\bff Y(s)-\bff Y_h(s)}{L^2}^r
		\bigr]
		&\leq
		C_rh^{2r}\mathbb E\left[
		\left(\int_0^s(s-a)^{-2\alpha}
		\norm{\bff q(\bff u(a))}{H^2}^2\,\mathrm da
		\right)^{r/2}\right]\\
		&\leq C_rh^{2r}s^{(1/2-\alpha)r}.
	\end{align*}
	Substituting these estimates into
	\eqref{eq:parabolic-factorization-bound} yields
	\[
	\mathbb E\left[
	\sup_{0\leq t\leq T}
	\left\|
	\int_0^tE_h(t-s)\bff q(\bff u(s))
	\,\mathrm d\bff W(s)
	\right\|_{L^2}^r
	\right]\leq 
	C_r h^{2r} \int_0^T s^{(1/2-\alpha)r} \,\ds \leq 
	C_rh^{2r}.
	\]
	Together with
	\eqref{eq:parabolic-projection-deterministic-bound}
	and \eqref{eq:parabolic-projection-error-mild},
	this proves \eqref{eq:parabolic-projection-L2}
	for $r>2$. The case $r=2$ follows from
	the estimate for $r=4$ by Jensen's inequality.
	
	It remains to prove \eqref{eq:parabolic-projection-H1}.
	For this purpose, set $\bff\zeta_h:=\Pi_h\bff u-\bff w_h$.
	Subtracting \eqref{eq:parabolic-projection}
	from the $L^2$-projection of the exact equation,
	and using \eqref{eq:AhRh}, we obtain
	\begin{equation}\label{eq:parabolic-projection-H1-error}
		\begin{aligned}
			\inpro{\mathrm d\bff\zeta_h}{\bff\phi_h}
			+\inpro{\nabla\bff\zeta_h}{\nabla\bff\phi_h}\dt
			&=
			\inpro{\nabla(\Pi_h\bff u-R_h\bff u)}
			{\nabla\bff\phi_h}\dt,
			\qquad \bff\phi_h\in\mathcal V_h^m,\\
			\bff\zeta_h(0)&=\Pi_h\bff u_0-\bff u_h^0.
		\end{aligned}
	\end{equation}
	In particular, the stochastic terms cancel, so
	$\bff\zeta_h$ satisfies a finite-dimensional evolution equation of finite variation.
	Testing \eqref{eq:parabolic-projection-H1-error}
	with $\bff\phi_h=\bff\zeta_h$, integrating over
	$[0,T]$, and applying Young's inequality yield
	\begin{align*}
		\int_0^T\norm{\nabla\bff\zeta_h}{L^2}^2\dt
		&\leq
		\norm{\Pi_h\bff u_0-\bff u_h^0}{L^2}^2
		+\int_0^T
		\norm{\nabla(\Pi_h\bff u-R_h\bff u)}{L^2}^2\dt\\
		&\leq
		Ch^4\norm{\bff u_0}{H^2}^2
		+Ch^2\int_0^T\norm{\bff u}{H^2}^2\dt,
	\end{align*}
	where we used \eqref{eq:Pih-u0-u0},
	\eqref{eq:Ph-approximation}, and
	\eqref{eq:Ritz-approximation}.
	Since
	$\bff u-\bff w_h=(\bff u-\Pi_h\bff u)+\bff\zeta_h$,
	the same projection estimates imply
	\[
	\int_0^T
	\norm{\nabla(\bff u-\bff w_h)}{L^2}^2\dt
	\leq
	Ch^4\norm{\bff u_0}{H^2}^2
	+Ch^2\int_0^T\norm{\bff u}{H^2}^2\dt.
	\]
	Taking the $r/2$-th moment and applying
	\eqref{eq:regularity-required} proves
	\eqref{eq:parabolic-projection-H1}. This completes the proof.
\end{proof}

\subsection{Temporal consistency of the numerical scheme}
\label{subsec:temporal-consistency}

We first establish Lipschitz and consistency estimates for
the coefficients in the It\^o equation. These will be used
to control their differences at consecutive time levels
and between the exact solution and its finite element
approximation.

For $\bff y_h\in\mathcal M_h^m$, define
\begin{equation}\label{eq:Fh-definition}
	\mathscr F_{i,h}(\bff y_h)
	\coloneq-\Pi_h\left[
	V_i y_{i,h}+\mu_i y_{i,h}^3
	+y_{i,h}\sum_{\substack{j=1\\j\ne i}}^m\beta_{ij}y_{j,h}^2
	\right]
	+\lambda_{i,h}(\bff y_h)y_{i,h}
	+\frac12\kappa_{i,h}(y_{i,h}).
\end{equation}
We write $\mathscr F_h(\bff y_h)
=\bigl(\mathscr F_{i,h}(\bff y_h)\bigr)_{i=1}^m$.
The noise coefficients are globally Lipschitz on
$\mathcal M_h^m$, whereas the nonlinear drift estimates
require bounds on the continuous and discrete elliptic
operators.

\begin{lemma}\label{lem:discrete-coefficient-Lipschitz}
	For all $\bff y_h,\bff z_h\in\mathcal M_h^m$,
	\begin{equation}\label{eq:qh-kappah-Lipschitz}
		\norm{\bff q_h(\bff y_h)-\bff q_h(\bff z_h)}{L^2}
		+\norm{\bff\kappa_h(\bff y_h)-\bff\kappa_h(\bff z_h)}{L^2}
		\leq C\norm{\bff y_h-\bff z_h}{L^2}.
	\end{equation}
	Moreover, if $\bff y_h,\bff z_h\in\mathcal M_h^m$
	satisfy
	$\norm{A_h\bff y_h}{L^2}
	+\norm{A_h\bff z_h}{L^2}\leq K$,
	then
	\begin{equation}\label{eq:Fh-local-Lipschitz}
		\norm{\mathscr F_h(\bff y_h)-\mathscr F_h(\bff z_h)}{L^2}
		\leq C_K\norm{\bff y_h-\bff z_h}{L^2}.
	\end{equation}
	Finally, for $\bff y,\bff z\in\D(A)^m\cap\mathcal M^m$
	with $\norm{A\bff y}{L^2}+\norm{A\bff z}{L^2}\leq K$,
	\begin{equation}\label{eq:F-local-Lipschitz}
		\norm{\mathscr F(\bff y)-\mathscr F(\bff z)}{L^2}
		\leq C_K\norm{\bff y-\bff z}{L^2}.
	\end{equation}
	The constants $C$ and $C_K$ are independent of $h$
	and $\tau$.
\end{lemma}

\begin{proof}
	We first prove \eqref{eq:qh-kappah-Lipschitz}.
	By the definition of $\mathscr G_{i,h}$ and the
	$L^2$-stability of $\Pi_h$, we have
	\[
	\norm{\mathscr G_{i,h}v_h}{L^2}
	\leq\norm{g_i}{L^\infty}\norm{v_h}{L^2}.
	\]
	Since $\mathscr G_{i,h}$ is self-adjoint and
	$\norm{y_{i,h}}{L^2}=\norm{z_{i,h}}{L^2}=1$,
	we obtain
	\begin{align*}
		|c_{i,h}(y_{i,h})-c_{i,h}(z_{i,h})|
		&=\left|
		\inpro{\mathscr G_{i,h}(y_{i,h}-z_{i,h})}
		{y_{i,h}+z_{i,h}}
		\right|\\
		&\leq2\norm{g_i}{L^\infty}
		\norm{y_{i,h}-z_{i,h}}{L^2}.
	\end{align*}
	Using \eqref{eq:q-h}, we have
	\begin{align*}
		q_{i,h}(y_{i,h})-q_{i,h}(z_{i,h})
		&=\mathscr G_{i,h}(y_{i,h}-z_{i,h})
		-c_{i,h}(y_{i,h})(y_{i,h}-z_{i,h})
		-
		\bigl(c_{i,h}(y_{i,h})-c_{i,h}(z_{i,h})\bigr)z_{i,h}.
	\end{align*}
	As $|c_{i,h}(y_{i,h})|\leq\norm{g_i}{L^\infty}$,
	it follows that
	\[
	\norm{q_{i,h}(y_{i,h})-q_{i,h}(z_{i,h})}{L^2}
	\leq C\norm{y_{i,h}-z_{i,h}}{L^2}.
	\]
	
	Next, by \eqref{eq:multiplicative-kappa-h},
	the It\^o correction can be written as
	\begin{equation}\label{eq:kappah-operator-expansion}
			\kappa_{i,h}(y_{i,h})
			=
			\mathscr G_{i,h}^2y_{i,h}
			-2c_{i,h}(y_{i,h})\mathscr G_{i,h}y_{i,h}
			+
			\left(
			3c_{i,h}(y_{i,h})^2
			-2\norm{\mathscr G_{i,h}y_{i,h}}{L^2}^2
			\right)y_{i,h}.
	\end{equation}
	Using the preceding bound for $c_{i,h}$,
	we obtain
	\begin{align*}
		|c_{i,h}(y_{i,h})^2-c_{i,h}(z_{i,h})^2|
		+
		\bigl|
		\norm{\mathscr G_{i,h}y_{i,h}}{L^2}^2
		-\norm{\mathscr G_{i,h}z_{i,h}}{L^2}^2
		\bigr|
		\leq C\norm{y_{i,h}-z_{i,h}}{L^2}.
	\end{align*}
	Therefore, subtracting \eqref{eq:kappah-operator-expansion}
	at $y_{i,h}$ and $z_{i,h}$, and using the
	$L^2$-boundedness of $\mathscr G_{i,h}$ and
	$\mathscr G_{i,h}^2$, gives
	\[
	\norm{\kappa_{i,h}(y_{i,h})
		-\kappa_{i,h}(z_{i,h})}{L^2}
	\leq C\norm{y_{i,h}-z_{i,h}}{L^2}.
	\]
	Summing the component estimates proves
	\eqref{eq:qh-kappah-Lipschitz}.
	The identity
	\[
	P_{y_{i,h}}\kappa_{i,h}(y_{i,h})
	=\kappa_{i,h}(y_{i,h})
	+\norm{q_{i,h}(y_{i,h})}{L^2}^2y_{i,h}
	\]
	also yields the corresponding Lipschitz estimate
	for the tangent It\^o correction.
	
	We now prove \eqref{eq:Fh-local-Lipschitz}.
	By \eqref{eq:discrete-elliptic} and the assumed
	bounds on $A_h\bff y_h$ and $A_h\bff z_h$,
	\[
	\norm{\bff y_h}{L^\infty}
	+\norm{\bff z_h}{L^\infty}
	\leq C_K.
	\]
	For the cubic nonlinearities, we use the identities
	\begin{equation}\label{eq:cubic-difference}
		\begin{aligned}
			y_i\sum_{\substack{j=1\\j\ne i}}^m\beta_{ij}y_j^2
			-z_i\sum_{\substack{j=1\\j\ne i}}^m\beta_{ij}z_j^2
			&=
			(y_i-z_i)\sum_{\substack{j=1\\j\ne i}}^m\beta_{ij}y_j^2
			+z_i\sum_{\substack{j=1\\j\ne i}}^m
			\beta_{ij}(y_j-z_j)(y_j+z_j),
			\\[1ex]
			y_i^3-z_i^3&=(y_i-z_i)(y_i^2+y_iz_i+z_i^2).
		\end{aligned}
	\end{equation}
	Consequently, we obtain
	\begin{align*}
		\sum_{i=1}^m
		\left[
		\mu_i\norm{y_{i,h}^3-z_{i,h}^3}{L^2}
		+\sum_{\substack{j=1\\j\ne i}}^m
		\beta_{ij}\norm{y_{i,h}y_{j,h}^2-z_{i,h}z_{j,h}^2}{L^2}
		\right]
		\leq
		C_K\norm{\bff y_h-\bff z_h}{L^2}.
	\end{align*}
	
	Next, we estimate the discrete multipliers.
	By the definition of $A_h$,
	\begin{align*}
		\left|
		\norm{\nabla y_{i,h}}{L^2}^2
		-\norm{\nabla z_{i,h}}{L^2}^2
		\right|=
		\left|
		\inpro{A_h(y_{i,h}+z_{i,h})}
		{y_{i,h}-z_{i,h}}
		\right|
		\leq K\norm{y_{i,h}-z_{i,h}}{L^2}.
	\end{align*}
	Moreover, the $L^\infty$-bounds and the
	unit $L^2$-norms imply that
	\begin{align*}
		&\bigl|
		\inpro{V_i y_{i,h}}{y_{i,h}}
		-\inpro{V_i z_{i,h}}{z_{i,h}}
		\bigr|
		+\mu_i\left|
		\norm{y_{i,h}}{L^4}^4-\norm{z_{i,h}}{L^4}^4
		\right|\\
		&\quad+
		\sum_{\substack{j=1\\j\ne i}}^m\beta_{ij}
		\left|
		\norm{y_{i,h}y_{j,h}}{L^2}^2
		-\norm{z_{i,h}z_{j,h}}{L^2}^2
		\right|
		\leq C_K\norm{\bff y_h-\bff z_h}{L^2}.
	\end{align*}
	Combining these estimates with
	\eqref{eq:lambda-h}, we obtain
	\[
	\sum_{i=1}^m
	|\lambda_{i,h}(\bff y_h)-\lambda_{i,h}(\bff z_h)|
	\leq C_K\norm{\bff y_h-\bff z_h}{L^2}.
	\]
	Furthermore, \eqref{eq:lambda-h} and the
	discrete elliptic bound give
	\[
	\max_{1\leq i\leq m}
	\bigl(
	|\lambda_{i,h}(\bff y_h)|
	+|\lambda_{i,h}(\bff z_h)|
	\bigr)\leq C_K.
	\]
	By utilizing the splitting
	\begin{align*}
		\lambda_{i,h}(\bff y_h)y_{i,h}
		-\lambda_{i,h}(\bff z_h)z_{i,h}=
		\lambda_{i,h}(\bff y_h)(y_{i,h}-z_{i,h})
		+\bigl(\lambda_{i,h}(\bff y_h)
		-\lambda_{i,h}(\bff z_h)\bigr)z_{i,h},
	\end{align*}
	together with \eqref{eq:cubic-difference},
	\eqref{eq:qh-kappah-Lipschitz}, and the
	$L^2$-contractivity of $\Pi_h$, we obtain
	\eqref{eq:Fh-local-Lipschitz}.
	
	Finally, we prove \eqref{eq:F-local-Lipschitz}. Let $\bff y,\bff z\in\D(A)^m\cap\mathcal M^m$
	satisfy
	$\norm{A\bff y}{L^2}+\norm{A\bff z}{L^2}\leq K$.
	By \eqref{eq:elliptic-regularity} and
	\eqref{eq:H2-embedding}, we infer that
	$\norm{\bff y}{L^\infty}
	+\norm{\bff z}{L^\infty}\leq C_K$.
	Integration by parts then gives
	\[
	\bigl|
	\norm{\nabla y_i}{L^2}^2
	-\norm{\nabla z_i}{L^2}^2
	\bigr|
	=
	\left|\inpro{A(y_i+z_i)}{y_i-z_i}\right|
	\leq K\norm{y_i-z_i}{L^2}.
	\]
	Similarly, noting that $\norm{y_i}{L^2}=\norm{z_i}{L^2}=1$, we have
	\begin{align*}
		\bigl|
		\inpro{V_i y_i}{y_i}-\inpro{V_i z_i}{z_i}
		\bigr|
		+\mu_i\bigl|
		\norm{y_i}{L^4}^4-\norm{z_i}{L^4}^4
		\bigr|
		+
		\sum_{\substack{j=1\\j\ne i}}^m\beta_{ij}
		\bigl|
		\norm{y_i y_j}{L^2}^2
		-\norm{z_i z_j}{L^2}^2
		\bigr|
		\leq C_K\norm{\bff y-\bff z}{L^2}.
	\end{align*}
	Combining this estimate with the preceding gradient
	estimate and the definition \eqref{eq:lambda}, we obtain
	\[
	\sum_{i=1}^m
	|\lambda_i(\bff y)-\lambda_i(\bff z)|
	\leq C_K\norm{\bff y-\bff z}{L^2}.
	\]
	The definitions \eqref{eq:q} and \eqref{eq:kappa}
	also give $\norm{\bff\kappa(\bff y)-\bff\kappa(\bff z)}{L^2}
	\leq C\norm{\bff y-\bff z}{L^2}$,
	since multiplication by each $g_i\in L^\infty$
	is bounded on $L^2$.
	Combining these bounds with the definition of
	$\mathscr F$ and \eqref{eq:cubic-difference}
	proves \eqref{eq:F-local-Lipschitz}, as required.
\end{proof}

We next establish consistency estimates between the
continuous and discrete coefficients.

\begin{lemma}\label{lem:nonlinear-coefficient-consistency}
	Let $\bff y\in\mathcal M^m\cap\D(A)^m$ and
	$\bff z_h\in\mathcal M_h^m$ satisfy
	$\norm{A\bff y}{L^2}+\norm{A_h\bff z_h}{L^2}\leq K$.
	Then
	\begin{equation}\label{eq:multiplier-consistency}
		\sum_{i=1}^m|\lambda_i(\bff y)-\lambda_{i,h}(\bff z_h)|
		\leq C_K\left(h^2+\norm{\bff y-\bff z_h}{L^2}\right),
	\end{equation}
	and
	\begin{equation}\label{eq:full-coefficient-consistency}
			\norm{\Pi_h\mathscr F(\bff y)-\mathscr F_h(\bff z_h)}{L^2}
			+\norm{\Pi_h\bff q(\bff y)-\bff q_h(\bff z_h)}{L^2}
			\leq C_K\left(h^2+\norm{\bff y-\bff z_h}{L^2}\right).
	\end{equation}
	Moreover, for all $\bff y\in\mathcal M^m$ and
	$\bff z_h\in\mathcal M_h^m$,
	\begin{equation}\label{eq:diffusion-coefficient-consistency}
		\norm{\Pi_h\bff q(\bff y)-\bff q_h(\bff z_h)}{L^2}
		\leq C\norm{\bff y-\bff z_h}{L^2}.
	\end{equation}
	The constants $C$ and $C_K$ are independent of $h$.
\end{lemma}

\begin{proof}
	We first prove \eqref{eq:multiplier-consistency}.
	By the Ritz orthogonality, approximation property \eqref{eq:Ritz-approximation},
	and identity \eqref{eq:AhRh}, we have
	\begin{align*}
		&\bigl|
		\norm{\nabla y_i}{L^2}^2
		-\norm{\nabla z_{i,h}}{L^2}^2
		\bigr|\\
		&\quad=
		\bigl|
		\norm{\nabla(y_i-R_hy_i)}{L^2}^2
		+\inpro{A_h(R_hy_i+z_{i,h})}{R_hy_i-z_{i,h}}
		\bigr|\\
		&\quad\leq
		Ch^2\norm{Ay_i}{L^2}^2
		+\left(\norm{Ay_i}{L^2}+\norm{A_hz_{i,h}}{L^2}\right)
		\left(\norm{y_i-z_{i,h}}{L^2}+Ch^2\norm{Ay_i}{L^2}\right)\\
		&\quad\leq C_K\left(h^2+\norm{y_i-z_{i,h}}{L^2}\right).
	\end{align*}
	Moreover, elliptic regularity \eqref{eq:elliptic-regularity} and
	\eqref{eq:discrete-elliptic} imply that
	$\norm{\bff y}{L^\infty}+\norm{\bff z_h}{L^\infty}
	\leq C_K$.
	Using the unit $L^2$-norms, we obtain
	\begin{align*}
		\bigl|
		\inpro{V_i y_i}{y_i}
		-\inpro{V_i z_{i,h}}{z_{i,h}}
		\bigr|
		+\mu_i\bigl|
		\norm{y_i}{L^4}^4-\norm{z_{i,h}}{L^4}^4
		\bigr|+
		\sum_{\substack{j=1\\j\ne i}}^m\beta_{ij}
		\bigl|
		\norm{y_i y_j}{L^2}^2
		-\norm{z_{i,h}z_{j,h}}{L^2}^2
		\bigr|
		\leq C_K\norm{\bff y-\bff z_h}{L^2}.
	\end{align*}
	Combining these estimates with the definitions
	\eqref{eq:lambda} and \eqref{eq:lambda-h},
	and summing over $i=1,\ldots,m$, proves
	\eqref{eq:multiplier-consistency}.
	In particular, the same estimates give
	\[
	\max_{1\leq i\leq m}
	\left(
	|\lambda_i(\bff y)|
	+|\lambda_{i,h}(\bff z_h)|
	\right)\leq C_K.
	\]
	
	Next, we estimate the noise coefficients.
	By \eqref{eq:c}, \eqref{eq:c-h}, and the
	$L^2$-orthogonality of $\Pi_h$, we have
	\begin{align*}
		|c_i(y_i)-c_{i,h}(z_{i,h})|
		=\left|
		\inpro{g_i(y_i-z_{i,h})}{y_i+z_{i,h}}
		\right|
		\leq 2\norm{g_i}{L^\infty}
		\norm{y_i-z_{i,h}}{L^2}.
	\end{align*}
	Consequently, recalling \eqref{eq:q} and
	\eqref{eq:q-h}, we obtain
	\begin{align*}
		\Pi_hq_i(y_i)-q_{i,h}(z_{i,h})
		=
		\Pi_h\bigl(g_i(y_i-z_{i,h})\bigr)
		-c_i(y_i)\Pi_h(y_i-z_{i,h})
		-
		\bigl(c_i(y_i)-c_{i,h}(z_{i,h})\bigr)z_{i,h},
	\end{align*}
	thus implying
	\[
	\norm{\Pi_hq_i(y_i)-q_{i,h}(z_{i,h})}{L^2}
	\leq C\norm{y_i-z_{i,h}}{L^2}.
	\]
	Summing over $i=1,\ldots,m$ proves
	\eqref{eq:diffusion-coefficient-consistency}.
	
	We now estimate the It\^o corrections.
	By \eqref{eq:kappa} and
	\eqref{eq:kappah-operator-expansion}, we can write
	\begin{align*}
		\kappa_i(y_i)
		&=g_i^2y_i-2c_i(y_i)g_i y_i
		+\left(3c_i(y_i)^2-2\norm{g_i y_i}{L^2}^2\right)y_i,\\
		\kappa_{i,h}(z_{i,h})
		&=\mathscr G_{i,h}^2z_{i,h}
		-2c_{i,h}(z_{i,h})\mathscr G_{i,h}z_{i,h}
		+
		\left(
		3c_{i,h}(z_{i,h})^2
		-2\norm{\mathscr G_{i,h}z_{i,h}}{L^2}^2
		\right)z_{i,h}.
	\end{align*}
	By \eqref{eq:noise-multiplier-consistency},
	for $k=1,2$,
	\[
	\norm{\Pi_h(g_i^k y_i)-\mathscr G_{i,h}^kz_{i,h}}{L^2}
	\leq C_K\left(h^2+\norm{y_i-z_{i,h}}{L^2}\right).
	\]
	Moreover, the $L^2$-stability and approximation
	properties of $\Pi_h$ give
	\begin{align*}
		\left|
		\norm{g_i y_i}{L^2}^2
		-\norm{\mathscr G_{i,h}z_{i,h}}{L^2}^2
		\right|
		&\leq
		C\norm{g_i y_i-\mathscr G_{i,h}z_{i,h}}{L^2}\\
		&\leq
		C\left(
		\norm{g_i y_i-\Pi_h(g_i y_i)}{L^2}
		+\norm{g_i(y_i-z_{i,h})}{L^2}
		\right)\\
		&\leq
		C_K\left(h^2+\norm{y_i-z_{i,h}}{L^2}\right),
	\end{align*}
	where we used $g_i\in W^{2,\infty}$
	and $y_i\in\D(A)$.
	Together with the estimate for
	$c_i(y_i)-c_{i,h}(z_{i,h})$ and
	$\norm{\Pi_h(y_i-z_{i,h})}{L^2}
	\leq\norm{y_i-z_{i,h}}{L^2}$,
	these bounds yield
	\begin{equation}\label{eq:kappa-coefficient-consistency}
		\norm{\Pi_h\kappa_i(y_i)-\kappa_{i,h}(z_{i,h})}{L^2}
		\leq C_K\left(h^2+\norm{y_i-z_{i,h}}{L^2}\right).
	\end{equation}
	
	Finally, by \eqref{eq:Fh-definition}, we have
	\begin{align*}
		\Pi_h\mathscr F_i(\bff y)-\mathscr F_{i,h}(\bff z_h)
		&=
		-\Pi_h\left[
		V_i(y_i-z_{i,h})
		+\mu_i(y_i^3-z_{i,h}^3)
		+\sum_{\substack{j=1\\j\ne i}}^m
		\beta_{ij}(y_i y_j^2-z_{i,h}z_{j,h}^2)
		\right]\\
		&\qquad+
		\lambda_i(\bff y)\Pi_h(y_i-z_{i,h})
		+\bigl(\lambda_i(\bff y)-\lambda_{i,h}(\bff z_h)\bigr)z_{i,h}
		+
		\frac12\bigl(
		\Pi_h\kappa_i(y_i)-\kappa_{i,h}(z_{i,h})
		\bigr).
	\end{align*}
	The $L^\infty$-bounds for $\bff y$ and
	$\bff z_h$, together with \eqref{eq:cubic-difference},
	give
	\[
	\sum_{i=1}^m
	\left\|
	V_i(y_i-z_{i,h})
	+\mu_i(y_i^3-z_{i,h}^3)
	+\sum_{\substack{j=1\\j\ne i}}^m
	\beta_{ij}(y_i y_j^2-z_{i,h}z_{j,h}^2)
	\right\|_{L^2}
	\leq C_K\norm{\bff y-\bff z_h}{L^2}.
	\]
	Applying \eqref{eq:multiplier-consistency},
	\eqref{eq:kappa-coefficient-consistency},
	and the $L^2$-contractivity of $\Pi_h$
	to the preceding decomposition, we obtain
	\[
	\norm{\Pi_h\mathscr F(\bff y)-\mathscr F_h(\bff z_h)}{L^2}
	\leq C_K\left(h^2+\norm{\bff y-\bff z_h}{L^2}\right).
	\]
	Combining this estimate with
	\eqref{eq:diffusion-coefficient-consistency}
	proves \eqref{eq:full-coefficient-consistency}.
\end{proof}

The following lemma establishes time-integrated $H^1$-regularity
estimates for the exact solution and its parabolic projection.

\begin{lemma}\label{lem:semidiscrete-time-regularity}
	Let $\theta$ be any stopping time with values in $[0,T]$.
	Then, for every $r\geq1$ and
	$\bff X\in\{\bff u,\bff w_h\}$, it holds that
	\begin{equation}\label{eq:semidiscrete-time-regularity}
			\mathbb E\Biggl[\Biggl(
			\sum_{n=0}^{N-1}\int_{t_n}^{t_{n+1}}
			\Bigl(
			\norm{\bff X(s\wedge\theta)-\bff X(t_n\wedge\theta)}{H^1}^2
			+
			\norm{\bff X(s\wedge\theta)-\bff X(t_{n+1}\wedge\theta)}{H^1}^2
			\Bigr)\,\ds\Biggr)^r\Biggr]
			\leq C_r\tau^r.
	\end{equation}
	The constant $C_r$ is independent of $h$, $\tau$, and $\theta$.
	If $\bff g=0$, the right-hand side improves to $C_r\tau^{2r}$.
\end{lemma}

\begin{proof}
	For $\bff X=\bff u$, the assertion follows from
	\eqref{eq:exact-integrated-time-regularity}.
	Thus, it remains to consider $\bff X=\bff w_h$.
	
	Using \eqref{eq:dwh-symbolic}, the $H^1$-stability of
	$\Pi_h$ in \eqref{eq:Ph-stability}, and
	\eqref{eq:parabolic-projection-H2}, we obtain by
	\eqref{eq:exact-sup-forcing}, for every $r\geq2$,
	\begin{align}
		&\mathbb E\left[
		\left(\int_0^T
		\norm{-A_h\bff w_h+\Pi_h\mathscr F(\bff u)}{H^1}^2\dt
		\right)^r
		+\sup_{t\in[0,T]}
		\norm{\Pi_h\bff q(\bff u(t))}{H^1}^{2r}
		\right]
		\notag\\
		&\quad\leq
		C_r\mathbb E\left[
		\left(\int_0^T
		\bnorm{A_h^{3/2}\bff w_h}{L^2}^2\dt\right)^r
		+\sup_{t\in[0,T]}
		\left(
		\norm{\mathscr F(\bff u(t))}{H^1}^{2r}
		+\norm{\bff q(\bff u(t))}{H^1}^{2r}
		\right)
		\right]
		\leq C_r,
		\label{eq:semidiscrete-drift-noise-H1-moments}
	\end{align}
	where we used the standard inequality
	$\norm{A_h\bff w_h}{H^1}
	\leq C\bnorm{A_h^{3/2}\bff w_h}{L^2}$.
	This estimate also holds for $1\leq r<2$
	by Jensen's inequality.
	
	For any stopping time $\theta\leq T$, integrating
	\eqref{eq:dwh-symbolic} over $[s,t]$ gives
	\begin{align*}
		\bff w_h(t\wedge\theta)-\bff w_h(s\wedge\theta)
		=
		\int_s^t\mathbf1_{\{a\leq\theta\}}
		\left(-A_h\bff w_h(a)+\Pi_h\mathscr F(\bff u(a))\right)\,\mathrm da
		+\int_s^t\mathbf1_{\{a\leq\theta\}}
		\Pi_h\bff q(\bff u(a))\,\mathrm d\bff W(a).
	\end{align*}
	Since $\mathcal V_h^m\subset(H_0^1)^m$, applying
	Cauchy--Schwarz to the deterministic integral
	and the Burkholder--Davis--Gundy inequality to
	the stochastic integral yields
	\begin{align*}
		&\mathbb E\left[
		\norm{\bff w_h(t\wedge\theta)
			-\bff w_h(s\wedge\theta)}{H^1}^{2r}
		\right]
		\notag\\
		&\quad\leq
		C_r(t-s)^r\mathbb E\left[
		\left(\int_s^t
		\norm{-A_h\bff w_h+\Pi_h\mathscr F(\bff u)}{H^1}^2
		\,\mathrm da\right)^r
		\right]
		+
		C_r\mathbb E\left[
		\left(\int_s^t
		\norm{\Pi_h\bff q(\bff u)}{H^1}^2
		\,\mathrm da\right)^r
		\right]
		\notag\\
		&\quad\leq C_r(t-s)^r,
	\end{align*}
	where the last inequality follows from
	\eqref{eq:semidiscrete-drift-noise-H1-moments}.
	This estimate, together with Minkowski's integral inequality, implies that
	\begin{align*}
		&\Biggl(\mathbb E\Biggl[\Biggl(
		\sum_{n=0}^{N-1}\int_{t_n}^{t_{n+1}}
		\Bigl(
		\norm{\bff w_h(s\wedge\theta)
			-\bff w_h(t_n\wedge\theta)}{H^1}^2+
		\norm{\bff w_h(t_{n+1}\wedge\theta)
			-\bff w_h(s\wedge\theta)}{H^1}^2
		\Bigr)\,\ds\Biggr)^r\Biggr]\Biggr)^{1/r}\\
		&\quad\leq
		C_r\sum_{n=0}^{N-1}\int_{t_n}^{t_{n+1}}
		\bigl((s-t_n)+(t_{n+1}-s)\bigr)\,\ds
		=C_rT\tau.
	\end{align*}
	Raising this inequality to the power $r$
	proves \eqref{eq:semidiscrete-time-regularity}.
	
	Finally, suppose that $\bff g=0$.
	Then $\bff q=0$, and \eqref{eq:dwh-symbolic}
	contains no stochastic integral.
	By the Cauchy--Schwarz inequality, we obtain
	\begin{align*}
		&\sum_{n=0}^{N-1}\int_{t_n}^{t_{n+1}}
		\Bigl(
		\norm{\bff w_h(s\wedge\theta)
			-\bff w_h(t_n\wedge\theta)}{H^1}^2+
		\norm{\bff w_h(t_{n+1}\wedge\theta)
			-\bff w_h(s\wedge\theta)}{H^1}^2
		\Bigr)\,\ds\\
		&\quad\leq
		\tau^2\int_0^T
		\norm{-A_h\bff w_h+\Pi_h\mathscr F(\bff u)}{H^1}^2
		\,\ds.
	\end{align*}
	Taking the $r$-th moment and using
	\eqref{eq:semidiscrete-drift-noise-H1-moments}
	gives the sharper bound $C_r\tau^{2r}$.
	Together with \eqref{eq:exact-integrated-time-regularity},
	this completes the proof.
\end{proof}

Next, we estimate the residual arising from the deterministic and stochastic normalization steps. To this end, we first localize the numerical solution using its discrete energy and accumulated dissipation.
For $R>1$, define the stopping index
\begin{equation}\label{eq:mu-R}
	\mu_R:=
	\inf\left\{
	n\in\{0,\ldots,N-1\}:
	\max_{0\leq k\leq n}
	\bigl(1+\mathcal E(\bff u_h^k)\bigr)
	+\sum_{k=0}^n\mathcal D_h^k>R
	\right\}\wedge N,
\end{equation}
where $\inf\varnothing=+\infty$ and
$\mathcal D_h^n$ is defined in \eqref{eq:Dhn}.
Since $\bff u_h^n$ and $\mathcal D_h^n$ are
$\mathcal F_{t_n}$-measurable, $\mu_R$ is a
grid stopping time and
$\{n<\mu_R\}\in\mathcal F_{t_n}$.

By the definition of $\mu_R$, we have, pathwise,
\begin{equation}\label{eq:max-nu-E-D}
	\max_{0\leq n<\mu_R}
	\bigl(1+\mathcal E(\bff u_h^n)\bigr)
	+\sum_{n<\mu_R}\mathcal D_h^n
	\leq R,
\end{equation}
where empty maxima and sums are understood as zero.
Consequently, inequalities \eqref{eq:stage-energy-identity}, \eqref{eq:deterministic-dissipation-bound}, and
\eqref{eq:predictor-H1-bound} yield
\begin{equation}\label{eq:stopped-discrete-bounds}
	\begin{aligned}
		&\max_{0\leq i\leq m}
		\norm{\bff u_h^{n,i}}{H^1}
		+\norm{\bff z_h^n}{H^1}
		\leq C_R,
		\qquad \text{for }\, 0\leq n<\mu_R,\\
		&\sum_{n<\mu_R}\sum_{i=1}^m
		\left(
		\tau\norm{v_{i,h}^n}{L^2}^2
		+\tau^2\norm{\nabla v_{i,h}^n}{L^2}^2
		\right)\leq CR.
	\end{aligned}
\end{equation}
Indeed, the energy of each intermediate state
$\bff u_h^{n,i}$ does not exceed
$\mathcal E(\bff u_h^n)$, while
\eqref{eq:predictor-H1-bound} controls
$\nabla\bff z_h^n$. Moreover,
\[
\norm{z_{i,h}^n}{L^2}^2
=1+\tau^2\norm{v_{i,h}^n}{L^2}^2
\leq1+\tau\mathcal D_{i,h}^n
\leq1+R
\qquad\text{for }n<\mu_R.
\]
These estimates prove \eqref{eq:stopped-discrete-bounds}.

Finally, Proposition~\ref{pro:energy-moments}
and Markov's inequality imply, for every $r\geq1$,
\begin{align}
	\mathbb P(\mu_R<N)
	&\leq R^{-r}\mathbb E\left[
	\left(
	\max_{0\leq n\leq N}
	\bigl(1+\mathcal E(\bff u_h^n)\bigr)
	+\sum_{n=0}^{N-1}\mathcal D_h^n
	\right)^r
	\right]
	\leq C_rR^{-r}.
	\label{eq:energy-stop-probability}
\end{align}
Here and below, sums over $n<\mu_R$ are understood
with the predictable indicators
$\mathbf1_{\{n<\mu_R\}}$.

The following lemma rewrites the fully discrete update
as an Euler--Maruyama increment and estimates the
conditional mean and centered part of its residual.

\begin{lemma}\label{lem:normalization-residual}
	Let $0<\tau\leq1$. For every $n=0,\ldots,N-1$,
	there exists an $\mathcal F_{t_{n+1}}$-measurable
	$\bff\rho_h^n\in\mathcal V_h^m$ such that
	\begin{equation}\label{eq:numerical-Ito-increment}
		\bff u_h^{n+1}-\bff u_h^n
		=\tau\bff v_h^n
		+\bff q_h(\bff u_h^n)\Delta\bff W^n
		+\frac\tau2\bff\kappa_h(\bff u_h^n)
		+\bff\rho_h^n.
	\end{equation}
	For every $R>1$, with $\mu_R$ defined by
	\eqref{eq:mu-R}, we have
	\begin{equation}\label{eq:normalization-residual-estimate}
			\mathbb E\left[
			\left(
			\sum_{n<\mu_R}
			\bnorm{\mathbb E_n[\bff\rho_h^n]}{L^2}
			\right)^2
			\right]+
			\mathbb E\left[
			\sum_{n<\mu_R}
			\bnorm{\bff\rho_h^n-\mathbb E_n[\bff\rho_h^n]}{L^2}^2
			\right]
			\leq C_R\tau,
	\end{equation}
	where $C_R$ is independent of $h$ and $\tau$.
	
	If $\bff g=0$, the second term in \eqref{eq:normalization-residual-estimate} vanishes, while the first is bounded by $C_R\tau^2$.
\end{lemma}

\begin{proof}
	We first consider the stochastic normalization step in
	\eqref{eq:normalization-step}. Since
	$\xi_{i,h}^n\in\mathcal K_h(w_{i,h}^n)$
	and $\bnorm{w_{i,h}^n}{L^2}=1$, we have
	$\bnorm{w_{i,h}^n+\xi_{i,h}^n}{L^2}^2 =1+\bnorm{\xi_{i,h}^n}{L^2}^2$.
	Expanding the normalization factor gives
	\begin{equation}\label{eq:normalization-expansion}
		u_{i,h}^{n+1}-w_{i,h}^n
		=\xi_{i,h}^n
		-\frac12\norm{\xi_{i,h}^n}{L^2}^2w_{i,h}^n
		+\mathcal R_{i,h}^n,
	\end{equation}
	where
	\[
		\mathcal R_{i,h}^n
		\coloneq
		\left[
		(1+\norm{\xi_{i,h}^n}{L^2}^2)^{-1/2}
		-1+\frac12\norm{\xi_{i,h}^n}{L^2}^2
		\right]w_{i,h}^n
		+
		\left[
		(1+\norm{\xi_{i,h}^n}{L^2}^2)^{-1/2}-1
		\right]\xi_{i,h}^n.
	\]
	By using the elementary inequalities
	\[
	|(1+a)^{-1/2}-1|\leq\frac a2,
	\qquad
	|(1+a)^{-1/2}-1+a/2|\leq\frac{3a^2}{8},
	\qquad \text{for }\, a\geq0,
	\]
	we obtain
	\begin{equation}\label{eq:normalization-Taylor-remainder}
		\norm{\mathcal R_{i,h}^n}{L^2}
		\leq C\left(
		\norm{\xi_{i,h}^n}{L^2}^3
		+\norm{\xi_{i,h}^n}{L^2}^4
		\right).
	\end{equation}
	
	By \eqref{eq:tangent-increment}, we have
	\[
	\xi_{i,h}^n
	=q_{i,h}^n\Delta W^{i,n}
	+\frac\tau2
	P_{w_{i,h}^n}\kappa_{i,h}(w_{i,h}^n).
	\]
	Since both coefficients are
	$\mathcal F_{t_n}$-measurable and uniformly
	bounded in $L^2$ by
	\eqref{eq:noise-factor-H1}, the Gaussian moment
	bounds give, for every $r\geq2$,
	\begin{equation}\label{eq:xi-conditional-moment}
		\mathbb E_n\left[
		\norm{\xi_{i,h}^n}{L^2}^r
		\right]
		\leq C_r\left(
		\mathbb E_n[|\Delta W^{i,n}|^r]+\tau^r
		\right)
		\leq C_r\tau^{r/2}.
	\end{equation}
	
	Moreover, expanding the square of $\xi_{i,h}^n$ yields
	\begin{align*}
		\norm{\xi_{i,h}^n}{L^2}^2
		-\tau\norm{q_{i,h}^n}{L^2}^2
		=
		\bigl((\Delta W^{i,n})^2-\tau\bigr)
		\norm{q_{i,h}^n}{L^2}^2
		+
		\tau\Delta W^{i,n}
		\binpro{q_{i,h}^n}
		{P_{w_{i,h}^n}\kappa_{i,h}(w_{i,h}^n)}
		+\frac{\tau^2}{4}
		\bnorm{P_{w_{i,h}^n}
			\kappa_{i,h}(w_{i,h}^n)}{L^2}^2.
	\end{align*}
	Substituting this identity into
	\eqref{eq:normalization-expansion} and using
	\eqref{eq:kappa-h-decomposition}, we obtain
	\begin{equation}\label{eq:stochastic-normalization-remainder}
		u_{i,h}^{n+1}-w_{i,h}^n
		=q_{i,h}^n\Delta W^{i,n}
		+\frac\tau2\kappa_{i,h}(w_{i,h}^n)
		+r_{S,i,h}^n,
	\end{equation}
	where
	\begin{equation}\label{eq:normalization-rho}
		\begin{aligned}
			r_{S,i,h}^n
			={}&
			-\frac12\bigl((\Delta W^{i,n})^2-\tau\bigr)
			\norm{q_{i,h}^n}{L^2}^2w_{i,h}^n
			-\frac\tau2\Delta W^{i,n}
			\inpro{q_{i,h}^n}
			{P_{w_{i,h}^n}\kappa_{i,h}(w_{i,h}^n)}
			w_{i,h}^n\\
			&-\frac{\tau^2}{8}
			\norm{P_{w_{i,h}^n}
				\kappa_{i,h}(w_{i,h}^n)}{L^2}^2w_{i,h}^n
			+\mathcal R_{i,h}^n.
		\end{aligned}
	\end{equation}
	
	The first two terms in \eqref{eq:normalization-rho}
	have zero conditional expectation. Furthermore,
	\eqref{eq:normalization-Taylor-remainder}
	and \eqref{eq:xi-conditional-moment} imply the estimates
	\begin{align*}
		\mathbb E_n\left[
		\norm{\mathcal R_{i,h}^n}{L^2}
		\right]
		&\leq C(\tau^{3/2}+\tau^2),\\
		\mathbb E_n\left[
		\norm{\mathcal R_{i,h}^n}{L^2}^2
		\right]
		&\leq C(\tau^3+\tau^4).
	\end{align*}
	By using \eqref{eq:Wiener-increments}, we have
	$\mathbb E_n[((\Delta W^{i,n})^2-\tau)^2]
	=2\tau^2$ and
	$\mathbb E_n[(\Delta W^{i,n})^2]=\tau$
	in \eqref{eq:normalization-rho}, which implies
	\begin{equation}\label{eq:stochastic-normalization-moments}
		\norm{\mathbb E_n[r_{S,i,h}^n]}{L^2}
		\leq C\tau^{3/2},
		\qquad
		\mathbb E_n\left[
		\norm{r_{S,i,h}^n}{L^2}^2
		\right]\leq C\tau^2.
	\end{equation}
	
	We next consider the deterministic normalization.
	Define $r_{D,i,h}^n:=w_{i,h}^n-z_{i,h}^n$.
	Recall that, since $z_{i,h}^n=u_{i,h}^n+\tau v_{i,h}^n$
	and $v_{i,h}^n\in\mathcal K_h(u_{i,h}^n)$,
	we have
	$\bnorm{z_{i,h}^n}{L^2}^2
	=1+\tau^2\bnorm{v_{i,h}^n}{L^2}^2$.
	Consequently,
	\begin{equation}\label{eq:deterministic-normalization-error}
		\begin{aligned}
			\norm{w_{i,h}^n-u_{i,h}^n}{L^2}^2
			&=2\left(1-\frac1{\bnorm{z_{i,h}^n}{L^2}}\right)
			\leq\tau^2\norm{v_{i,h}^n}{L^2}^2,\\
			\norm{r_{D,i,h}^n}{L^2}
			&=\norm{z_{i,h}^n}{L^2}-1
			\leq\frac{\tau^2}{2}\norm{v_{i,h}^n}{L^2}^2.
		\end{aligned}
	\end{equation}
	
	Since
	$w_{i,h}^n-u_{i,h}^n
	=\tau v_{i,h}^n+r_{D,i,h}^n$,
	combining \eqref{eq:stochastic-normalization-remainder}
	with \eqref{eq:deterministic-normalization-error}
	proves \eqref{eq:numerical-Ito-increment}, with
	\begin{align}\label{eq:rho_hn}
		\bff\rho_h^n
		=\bff r_{D,h}^n+\bff r_{S,h}^n
		+\left(
		\bff q_h(\bff w_h^n)
		-\bff q_h(\bff u_h^n)
		\right)\Delta\bff W^n+\frac\tau2
		\left(
		\bff\kappa_h(\bff w_h^n)
		-\bff\kappa_h(\bff u_h^n)
		\right),
	\end{align}
	where
	$\bff r_{D,h}^n=(r_{D,i,h}^n)_{i=1}^m$
	and
	$\bff r_{S,h}^n=(r_{S,i,h}^n)_{i=1}^m$.
	Note that all terms are $\mathcal F_{t_{n+1}}$-measurable.
	
	Now, it remains to prove
	\eqref{eq:normalization-residual-estimate}.
	By \eqref{eq:qh-kappah-Lipschitz} and
	\eqref{eq:deterministic-normalization-error},
	we have
	\[
		\norm{
			\bff q_h(\bff w_h^n)-\bff q_h(\bff u_h^n)
		}{L^2}\\
		+
		\norm{
			\bff\kappa_h(\bff w_h^n)
			-\bff\kappa_h(\bff u_h^n)
		}{L^2}
		\leq C\tau\norm{\bff v_h^n}{L^2}.
	\]
	Let us now estimate $\bff\rho_h^n$ in \eqref{eq:rho_hn}. Since these differences and $\bff r_{D,h}^n$
	are $\mathcal F_{t_n}$-measurable, the fact that
	$\mathbb E_n[\Delta W^{i,n}]=0$ implies,
	by \eqref{eq:stochastic-normalization-moments},
	\begin{equation}\label{eq:normalization-conditional-mean}
		\bnorm{\mathbb E_n[\bff\rho_h^n]}{L^2}
		\leq C\tau^{3/2}
		+C\tau^2\left(
		\norm{\bff v_h^n}{L^2}^2
		+\norm{\bff v_h^n}{L^2}
		\right).
	\end{equation}
	Moreover, the centered residual satisfies
	\[
		\bff\rho_h^n-\mathbb E_n[\bff\rho_h^n]
		=
		\bff r_{S,h}^n-\mathbb E_n[\bff r_{S,h}^n]
		+\left(
		\bff q_h(\bff w_h^n)
		-\bff q_h(\bff u_h^n)
		\right)\Delta\bff W^n.
	\]
	By the conditional variance inequality,
	\eqref{eq:stochastic-normalization-moments},
	and the independence of the component increments,
	we obtain
	\begin{align}\label{eq:normalization-conditional-variance}
			\mathbb E_n\left[
			\bnorm{\bff\rho_h^n-\mathbb E_n[\bff\rho_h^n]}{L^2}^2
			\right]
			&\leq
			C\tau^2+C\tau
			\norm{\bff q_h(\bff w_h^n)
				-\bff q_h(\bff u_h^n)}{L^2}^2
				\nonumber\\
			&\leq
			C\tau^2+C\tau^3\norm{\bff v_h^n}{L^2}^2.
	\end{align}
	
	We now sum these estimates up to $\mu_R$.
	By \eqref{eq:normalization-conditional-mean},
	\eqref{eq:stopped-discrete-bounds}, and
	the Cauchy--Schwarz inequality, we have, pathwise,
	\begin{align*}
		\sum_{n<\mu_R}
		\norm{\mathbb E_n[\bff\rho_h^n]}{L^2}
		&\leq
		CT\tau^{1/2}
		+C\tau\sum_{n<\mu_R}
		\tau\norm{\bff v_h^n}{L^2}^2
		+C\tau\sum_{n<\mu_R}
		\tau\norm{\bff v_h^n}{L^2}\\
		&\leq
		CT\tau^{1/2}
		+C_R\tau
		+C\tau T^{1/2}
		\left(
		\sum_{n<\mu_R}
		\tau\norm{\bff v_h^n}{L^2}^2
		\right)^{1/2}
		\leq C_R\tau^{1/2}.
	\end{align*}
	Consequently, we have
	\begin{equation}\label{eq:normalization-mean-bound}
		\mathbb E\left[
		\left(
		\sum_{n<\mu_R}
		\norm{\mathbb E_n[\bff\rho_h^n]}{L^2}
		\right)^2
		\right]\leq C_R\tau.
	\end{equation}
	
	For the centered residual, using the predictability
	of $\{n<\mu_R\}$ and
	\eqref{eq:normalization-conditional-variance},
	we obtain
	\begin{align*}
		\mathbb E\left[
		\sum_{n<\mu_R}
		\norm{\bff\rho_h^n-\mathbb E_n[\bff\rho_h^n]}{L^2}^2
		\right]
		&=
		\mathbb E\left[
		\sum_{n<\mu_R}
		\mathbb E_n\left[
		\norm{\bff\rho_h^n-\mathbb E_n[\bff\rho_h^n]}{L^2}^2
		\right]
		\right]\\
		&\leq
		CT\tau
		+C\tau^2\mathbb E\left[
		\sum_{n<\mu_R}
		\tau\norm{\bff v_h^n}{L^2}^2
		\right]
		\leq C_R\tau,
	\end{align*}
	where the last inequality follows from
	\eqref{eq:stopped-discrete-bounds}.
	Combining this estimate with
	\eqref{eq:normalization-mean-bound}
	proves \eqref{eq:normalization-residual-estimate}.
	
	Finally, if $\bff g=0$, then
	$\bff q_h=\bff\kappa_h=0$ and
	$\bff\rho_h^n=\bff r_{D,h}^n$
	is $\mathcal F_{t_n}$-measurable, while
	we have $\bff\rho_h^n-\mathbb E_n[\bff\rho_h^n]=0$.
	Moreover, by \eqref{eq:deterministic-normalization-error}
	and \eqref{eq:stopped-discrete-bounds}, we obtain
	\begin{align*}
		\mathbb E\left[
		\left(
		\sum_{n<\mu_R}
		\norm{\mathbb E_n[\bff\rho_h^n]}{L^2}
		\right)^2
		\right]
		=
		\mathbb E\left[
		\left(
		\sum_{n<\mu_R}\norm{\bff r_{D,h}^n}{L^2}
		\right)^2
		\right]
		\leq
		\frac{\tau^2}{4}
		\mathbb E\left[
		\left(
		\sum_{n<\mu_R}
		\tau\norm{\bff v_h^n}{L^2}^2
		\right)^2
		\right]
		\leq C_R\tau^2.
	\end{align*}
	This proves the deterministic case of \eqref{eq:normalization-residual-estimate}, thus completing the proof of the lemma.
\end{proof}

The following proposition establishes higher-order spatial
moment bounds for the numerical solution up to the
stopping index $\mu_R$ defined by \eqref{eq:mu-R}.

\begin{proposition}\label{pro:discrete-H2}
	For every $R>1$, there exists $\tau_R>0$,
	independent of $h$, such that, for
	$0<\tau\leq\tau_R$ and every $r\geq1$,
	\begin{equation}\label{eq:discrete-H2-moments}
		\begin{aligned}
			\mathbb E\Biggl[
			&\max_{0\leq n\leq\mu_R}
			\norm{A_h\bff u_h^n}{L^2}^{2r}
			+\left(\sum_{n<\mu_R}\sum_{i=1}^m
			\left(
			\norm{A_h(z_{i,h}^n-u_{i,h}^n)}{L^2}^2
			+\tau\norm{A_h^{3/2}z_{i,h}^n}{L^2}^2
			\right)\right)^r \Biggr]\\
			&+\mathbb E\Biggl[\left(\sum_{n<\mu_R}
			\tau\norm{\bff v_h^n}{H^1}^2\right)^r
			\Biggr]\leq C_{R,r},
		\end{aligned}
	\end{equation}
	where $C_{R,r}$ is independent of $h$ and $\tau$.
\end{proposition}

\begin{proof}
	Throughout the proof, estimates involving $n$
	are understood on $\{n<\mu_R\}$.
	\smallskip
	
	\noindent\textbf{Step 1: Discrete $H^2$-estimate for each component.}
	
	By \eqref{eq:stopped-discrete-bounds},
	\eqref{eq:predictor-H1-bound}, and
	\eqref{eq:numerical-multiplier-bound}, we have
	\[
	\max_{0\leq i\leq m}
	\norm{\bff u_h^{n,i}}{H^1}
	+\norm{\bff z_h^n}{H^1}
	+\sum_{i=1}^m\lambda_{i,h}^n
	\leq C_R.
	\]
	Recall that, for each $i=1,\ldots,m$,
	\eqref{eq:error-multiplier-form} reads
	\begin{equation}\label{eq:stage-unprojected-H2}
		v_{i,h}^n+A_hz_{i,h}^n
		+\Pi_h\left(B_{i,h}^nz_{i,h}^n
		+\mu_i(z_{i,h}^n)^3\right)
		=\lambda_{i,h}^n u_{i,h}^n.
	\end{equation}
	By the $H^1$-stability of $\Pi_h$ in
	\eqref{eq:Ph-stability}, the product rule,
	H\"older's inequality, and the Sobolev embedding
	$H_0^1\hookrightarrow L^6$, we obtain
	\begin{align}
		&\norm{\Pi_h\left(B_{i,h}^nz_{i,h}^n
			+\mu_i(z_{i,h}^n)^3\right)}{H^1}
		\notag\\
		&\quad\leq C_R\Bigg[
		1+
		\Bigg(
		1+\norm{z_{i,h}^n}{L^6}^2
		+\sum_{j=1}^{i-1}\norm{w_{j,h}^n}{L^6}^2
		+\sum_{j=i+1}^m\norm{u_{j,h}^n}{L^6}^2
		\Bigg)\norm{\nabla z_{i,h}^n}{L^6}
		\notag\\
		&\qquad\qquad+
		\norm{z_{i,h}^n}{L^6}
		\Bigg(
		\sum_{j=1}^{i-1}
		\norm{w_{j,h}^n}{L^6}
		\norm{\nabla w_{j,h}^n}{L^6}
		+\sum_{j=i+1}^m
		\norm{u_{j,h}^n}{L^6}
		\norm{\nabla u_{j,h}^n}{L^6}
		\Bigg)\Bigg]
		\notag\\
		&\quad\leq C_R\left(
		1+\norm{\nabla z_{i,h}^n}{L^6}
		+\sum_{j=1}^{i-1}\norm{\nabla w_{j,h}^n}{L^6}
		+\sum_{j=i+1}^m\norm{\nabla u_{j,h}^n}{L^6}
		\right)
		\notag\\
		&\quad\leq C_R\left(
		1+\norm{A_hz_{i,h}^n}{L^2}
		+\sum_{j=1}^{i-1}\norm{A_hw_{j,h}^n}{L^2}
		+\sum_{j=i+1}^m\norm{A_hu_{j,h}^n}{L^2}
		\right),
		\label{eq:stage-product-H1}
	\end{align}
	where the second inequality follows from
	\eqref{eq:stopped-discrete-bounds} and
	$H_0^1\hookrightarrow L^6$, while the last
	follows from \eqref{eq:discrete-elliptic}.

	Multiplying \eqref{eq:stage-unprojected-H2}
	by $\tau$, testing with $A_h^2z_{i,h}^n$,
	and using $\tau v_{i,h}^n=z_{i,h}^n-u_{i,h}^n$,
	we obtain
	\begin{align*}
		&\frac12\left(
		\norm{A_hz_{i,h}^n}{L^2}^2
		-\norm{A_hu_{i,h}^n}{L^2}^2
		+\norm{A_h(z_{i,h}^n-u_{i,h}^n)}{L^2}^2
		\right)
		+\tau\norm{A_h^{3/2}z_{i,h}^n}{L^2}^2\\
		&\quad=
		\tau\inpro{
			\lambda_{i,h}^n A_h^{1/2}u_{i,h}^n
			-A_h^{1/2}\Pi_h\left(
			B_{i,h}^nz_{i,h}^n+\mu_i(z_{i,h}^n)^3
			\right)
		}{A_h^{3/2}z_{i,h}^n}\\
		&\quad\leq
		\frac{\tau}{2}\norm{A_h^{3/2}z_{i,h}^n}{L^2}^2
		+C_R\tau\left(
		1+\norm{A_hz_{i,h}^n}{L^2}^2
		+\sum_{j=1}^{i-1}\norm{A_hw_{j,h}^n}{L^2}^2
		+\sum_{j=i+1}^m\norm{A_hu_{j,h}^n}{L^2}^2
		\right),
	\end{align*}
	where the last inequality follows from
	\eqref{eq:stage-product-H1}, the multiplier bound \eqref{eq:numerical-multiplier-bound},
	\eqref{eq:max-nu-E-D},
	and Young's inequality.
	Absorbing the first term on the right then yields
	\begin{align}
		&\norm{A_hz_{i,h}^n}{L^2}^2
		+\norm{A_h(z_{i,h}^n-u_{i,h}^n)}{L^2}^2
		+\tau\norm{A_h^{3/2}z_{i,h}^n}{L^2}^2
		\notag\\
		&\quad\leq
		\norm{A_hu_{i,h}^n}{L^2}^2
		+C_R\tau\left(
		1+\norm{A_hz_{i,h}^n}{L^2}^2
		+\sum_{j=1}^{i-1}\norm{A_hw_{j,h}^n}{L^2}^2
		+\sum_{j=i+1}^m\norm{A_hu_{j,h}^n}{L^2}^2
		\right).
		\label{eq:predictor-H2-estimate}
	\end{align}
	
	\smallskip
	
	\noindent\textbf{Step 2: Discrete $H^2$-estimate for the deterministic sweep.}
	
	Choose $\tau_R>0$ sufficiently small so that
	$C_R\tau_R\leq1/2$.
	Since $\bnorm{z_{i,h}^n}{L^2}\geq1$,
	the normalization step gives
	$\bnorm{A_hw_{i,h}^n}{L^2} \leq\bnorm{A_hz_{i,h}^n}{L^2}$.
	Rearranging \eqref{eq:predictor-H2-estimate} gives
	\begin{align*}
		&(1-C_R\tau)\norm{A_hw_{i,h}^n}{L^2}^2
		+\norm{A_h(z_{i,h}^n-u_{i,h}^n)}{L^2}^2
		+\tau\norm{A_h^{3/2}z_{i,h}^n}{L^2}^2\\
		&\quad\leq
		\norm{A_hu_{i,h}^n}{L^2}^2
		+C_R\tau\left(
		1+\sum_{j=1}^{i-1}\norm{A_hw_{j,h}^n}{L^2}^2
		+\sum_{j=i+1}^m\norm{A_hu_{j,h}^n}{L^2}^2
		\right).
	\end{align*}
	Recalling the definitions of $\bff u_h^{n,i-1}$
	and $\bff u_h^{n,i}$ in
	\eqref{eq:deterministic-normalization}, we have
	\begin{align*}
		&\norm{A_h\bff u_h^{n,i}}{L^2}^2
		=\sum_{j=1}^i\norm{A_hw_{j,h}^n}{L^2}^2
		+\sum_{j=i+1}^m\norm{A_hu_{j,h}^n}{L^2}^2,\\
		&\norm{A_h\bff u_h^{n,i-1}}{L^2}^2
		=\sum_{j=1}^{i-1}\norm{A_hw_{j,h}^n}{L^2}^2
		+\sum_{j=i}^m\norm{A_hu_{j,h}^n}{L^2}^2.
	\end{align*}
	Consequently, adding the contributions from
	the components $j\ne i$ and combining their
	coefficients yields
	\begin{align*}
		&(1-C_R\tau)\norm{A_h\bff u_h^{n,i}}{L^2}^2
		+\norm{A_h(z_{i,h}^n-u_{i,h}^n)}{L^2}^2
		+\tau\norm{A_h^{3/2}z_{i,h}^n}{L^2}^2
		\leq
		\norm{A_h\bff u_h^{n,i-1}}{L^2}^2+C_R\tau.
	\end{align*}

	Iterating this inequality over $i=1,\ldots,m$,
	and using
	$\bff u_h^{n,0}=\bff u_h^n$ and
	$\bff u_h^{n,m}=\bff w_h^n$, gives
	\begin{align*}
		&(1-C_R\tau)^m\norm{A_h\bff w_h^n}{L^2}^2
		+
		\sum_{i=1}^m(1-C_R\tau)^{i-1}
		\left(
		\norm{A_h(z_{i,h}^n-u_{i,h}^n)}{L^2}^2
		+\tau\norm{A_h^{3/2}z_{i,h}^n}{L^2}^2
		\right)\\
		&\qquad\leq
		\norm{A_h\bff u_h^n}{L^2}^2
		+C_R\tau\sum_{i=1}^m(1-C_R\tau)^{i-1}.
	\end{align*}
	Since $m$ is fixed, reducing $\tau_R$ if necessary
	and dividing by $(1-C_R\tau)^m$ yields
	\begin{equation}\label{eq:sweep-H2-estimate}
			\norm{A_h\bff w_h^n}{L^2}^2
			+c_R\sum_{i=1}^m
			\left(
			\norm{A_h(z_{i,h}^n-u_{i,h}^n)}{L^2}^2
			+\tau\norm{A_h^{3/2}z_{i,h}^n}{L^2}^2
			\right)
			\leq
			(1+C_R\tau)\norm{A_h\bff u_h^n}{L^2}^2+C_R\tau.
	\end{equation}
	The same iteration of
	\eqref{eq:predictor-H2-estimate} gives
	\[
	\sum_{i=1}^m\left(
	\norm{A_hz_{i,h}^n}{L^2}^2
	+\norm{A_h\bff u_h^{n,i}}{L^2}^2
	\right)
	\leq C_R\left(
	1+\norm{A_h\bff u_h^n}{L^2}^2
	\right).
	\]
	
	\smallskip
	
	\noindent\textbf{Step 3: Stochastic normalization and discrete $H^2$-recursion.}
	
	By \eqref{eq:q-h},
	\eqref{eq:kappah-operator-expansion}, and
	\eqref{eq:kappa-h-decomposition}, we write
	\begin{align*}
		q_{i,h}^n
		&=\mathscr G_{i,h}w_{i,h}^n
		-c_{i,h}(w_{i,h}^n)w_{i,h}^n,\\
		P_{w_{i,h}^n}\kappa_{i,h}(w_{i,h}^n)
		&=\mathscr G_{i,h}^2w_{i,h}^n
		-2c_{i,h}(w_{i,h}^n)\mathscr G_{i,h}w_{i,h}^n
		+
		\left(
		c_{i,h}(w_{i,h}^n)^2
		-\norm{q_{i,h}^n}{L^2}^2
		\right)w_{i,h}^n.
	\end{align*}
	Since the scalar coefficients are uniformly bounded,
	\eqref{eq:noise-multiplier-stability} implies
	\begin{equation}\label{eq:discrete-H2-noise-coefficients}
		\sum_{i=1}^m\left(
		\norm{A_hq_{i,h}^n}{L^2}^2
		+\norm{A_hP_{w_{i,h}^n}
			\kappa_{i,h}(w_{i,h}^n)}{L^2}^2
		\right)
		\leq C\left(
		1+\norm{A_h\bff w_h^n}{L^2}^2
		\right).
	\end{equation}
	
	By the normalization step \eqref{eq:normalization-step}
	and the tangency of $\xi_{i,h}^n$, we have
	\[
	\norm{A_hu_{i,h}^{n+1}}{L^2}^2
	\leq
	\norm{A_h(w_{i,h}^n+\xi_{i,h}^n)}{L^2}^2.
	\]
	Substituting \eqref{eq:tangent-increment},
	expanding the square, and using
	\eqref{eq:discrete-H2-noise-coefficients}, we obtain
	\begin{equation}\label{eq:H2-martingale-increment}
		\begin{aligned}
			&\norm{A_h\bff u_h^{n+1}}{L^2}^2
			\leq
			\norm{A_h\bff w_h^n}{L^2}^2
			+C\tau\left(
			1+\norm{A_h\bff w_h^n}{L^2}^2
			\right)
			+M_h^{n+1},\\
			&M_h^{n+1}:=
			\sum_{i=1}^m
			\Bigg[
			\left(
			2\inpro{A_hw_{i,h}^n}{A_hq_{i,h}^n}
			+\tau\inpro{A_hq_{i,h}^n}
			{A_hP_{w_{i,h}^n}\kappa_{i,h}(w_{i,h}^n)}
			\right)\Delta W^{i,n}\\
			&\qquad\qquad+
			\norm{A_hq_{i,h}^n}{L^2}^2
			\bigl((\Delta W^{i,n})^2-\tau\bigr)
			\Bigg].
		\end{aligned}
	\end{equation}

	Now, set
	$Y_h^n:=1+\norm{A_h\bff u_h^n}{L^2}^2$.
	By \eqref{eq:sweep-H2-estimate}
	and \eqref{eq:discrete-H2-noise-coefficients},
	the coefficients of the Brownian increments in
	\eqref{eq:H2-martingale-increment} are bounded
	by $C_RY_h^n$ on $\{n<\mu_R\}$.
	Moreover, they are $\mathcal F_{t_n}$-measurable.
	Independence of the Brownian increments and
	the Gaussian moment identities \eqref{eq:Wiener-increments} give
	\begin{equation}\label{eq:discrete-H2-martingale-moments}
		\begin{aligned}
			&\mathbb E_n[M_h^{n+1}]=0,\\
			&\mathbb E_n[|M_h^{n+1}|^2]
			\leq C_R\tau(Y_h^n)^2,\\
			&\mathbb E_n[|M_h^{n+1}|^r]
			\leq C_{R,r}\tau^{r/2}(Y_h^n)^r,
			\qquad r\geq2.
		\end{aligned}
	\end{equation}
	Combining \eqref{eq:sweep-H2-estimate}
	and \eqref{eq:H2-martingale-increment}
	gives, on $\{n<\mu_R\}$,
	\begin{equation}\label{eq:discrete-H2-recursion}
			Y_h^{n+1}
			+c_R\sum_{i=1}^m
			\left(
			\norm{A_h(z_{i,h}^n-u_{i,h}^n)}{L^2}^2
			+\tau\norm{A_h^{3/2}z_{i,h}^n}{L^2}^2
			\right)\leq
			(1+C_R\tau)Y_h^n+M_h^{n+1}.
	\end{equation}
	
	\smallskip
	
	\noindent\textbf{Step 4: Stopped moment estimates.}
	
	Multiplying \eqref{eq:discrete-H2-recursion}
	by $\mathbf1_{\{n<\mu_R\}}$ and summing
	over $n=0,\ldots,k-1$, we obtain
	\begin{equation}\label{eq:Ah-stopped-u}
		\begin{aligned}
			&Y_h^{k\wedge\mu_R}
			+c_R\sum_{n<k\wedge\mu_R}\sum_{i=1}^m
			\left(
			\norm{A_h(z_{i,h}^n-u_{i,h}^n)}{L^2}^2
			+\tau\norm{A_h^{3/2}z_{i,h}^n}{L^2}^2
			\right)\\
			&\qquad\leq
			Y_h^0+C_R\tau\sum_{n<k\wedge\mu_R}Y_h^n
			+\sum_{n=0}^{k-1}
			\mathbf1_{\{n<\mu_R\}}M_h^{n+1},
			\qquad \text{for }\, 0\leq k\leq N,
		\end{aligned}
	\end{equation}
	where we used
	\[
	\sum_{n=0}^{k-1}
	\mathbf1_{\{n<\mu_R\}}
	(Y_h^{n+1}-Y_h^n)
	=Y_h^{k\wedge\mu_R}-Y_h^0.
	\]
	
	For $r\geq2$, the discrete
	Burkholder--Davis--Gundy inequality,
	Jensen's inequality, and
	\eqref{eq:discrete-H2-martingale-moments}
	give
	\begin{align}\label{eq:est-1Mh}
		\mathbb E\left[
		\max_{0\leq k\leq\ell}
		\left|
		\sum_{n=0}^{k-1}
		\mathbf1_{\{n<\mu_R\}}M_h^{n+1}
		\right|^r
		\right]
		&\leq
		C_r\ell^{r/2-1}
		\sum_{n=0}^{\ell-1}
		\mathbb E\left[
		\mathbf1_{\{n<\mu_R\}}
		\mathbb E_n[|M_h^{n+1}|^r]
		\right]
		\nonumber\\
		&\leq
		C_{R,r}(\ell\tau)^{r/2-1}\tau
		\sum_{n=0}^{\ell-1}
		\mathbb E\left[
		\mathbf1_{\{n<\mu_R\}}(Y_h^n)^r
		\right]
		\nonumber\\
		&\leq
		C_{R,r,T}\tau
		\sum_{n=0}^{\ell-1}
		\mathbb E\left[
		\max_{0\leq j\leq n\wedge\mu_R}(Y_h^j)^r
		\right],
	\end{align}
	where the tower property applies because
	$\{n<\mu_R\}\in\mathcal F_{t_n}$.
	Similarly, Jensen's inequality yields
	\begin{equation}\label{eq:est-tau-Yn}
		\mathbb E\left[
		\left(
		\tau\sum_{n<\ell\wedge\mu_R}Y_h^n
		\right)^r
		\right]
		\leq
		C_{r,T}\tau\sum_{n=0}^{\ell-1}
		\mathbb E\left[
		\max_{0\leq j\leq n\wedge\mu_R}(Y_h^j)^r
		\right].
	\end{equation}
	Taking the maximum over $0\leq k\leq\ell$
	in \eqref{eq:Ah-stopped-u}, dropping the
	nonnegative dissipation terms, and applying
	the above estimates, we obtain
	\[
		\mathbb E\left[
		\max_{0\leq k\leq\ell\wedge\mu_R}(Y_h^k)^r
		\right]\leq
		C_{R,r}
		+C_{R,r,T}\tau\sum_{n=0}^{\ell-1}
		\mathbb E\left[
		\max_{0\leq j\leq n\wedge\mu_R}(Y_h^j)^r
		\right],
	\]
	where $Y_h^0\leq C$ by
	\eqref{eq:discrete-data-bound}.
	The discrete Gronwall inequality with
	$\ell=N$ thus gives
	\begin{equation}\label{eq:discrete-H2-max-moment}
		\mathbb E\left[
		\max_{0\leq n\leq\mu_R}(Y_h^n)^r
		\right]\leq C_{R,r}.
	\end{equation}
	
	Next, taking $k=N$ in
	\eqref{eq:Ah-stopped-u} and dropping the
	nonnegative terminal term, we obtain
	\begin{align*}
		&\mathbb E\Biggl[
		\Biggl(
		\sum_{n<\mu_R}\sum_{i=1}^m
		\left(
		\norm{A_h(z_{i,h}^n-u_{i,h}^n)}{L^2}^2
		+\tau\norm{A_h^{3/2}z_{i,h}^n}{L^2}^2
		\right)
		\Biggr)^r
		\Biggr]\\
		&\quad\leq
		C_{R,r}
		+C_{R,r}\mathbb E\left[
		\left(\tau\sum_{n<\mu_R}Y_h^n\right)^r
		\right]
		+C_{R,r}\mathbb E\left[
		\left|
		\sum_{n=0}^{N-1}
		\mathbf1_{\{n<\mu_R\}}M_h^{n+1}
		\right|^r
		\right] \leq C_{R,r},
	\end{align*}
	where the last inequality follows from \eqref{eq:est-1Mh}, \eqref{eq:est-tau-Yn}, and
	\eqref{eq:discrete-H2-max-moment}.

	Finally, by \eqref{eq:stage-unprojected-H2},
	\eqref{eq:stage-product-H1},
	\eqref{eq:numerical-multiplier-bound},
	and \eqref{eq:stopped-discrete-bounds}, we obtain
	\begin{align*}
		\norm{v_{i,h}^n}{H^1}
		&\leq
		\norm{A_hz_{i,h}^n}{H^1}
		+\norm{\Pi_h\left(
			B_{i,h}^nz_{i,h}^n
			+\mu_i(z_{i,h}^n)^3
			\right)}{H^1}
		+\lambda_{i,h}^n\norm{u_{i,h}^n}{H^1}\\
		&\leq C_R\left(
		1+\bnorm{A_h^{3/2}z_{i,h}^n}{L^2}
		+\sum_{j=1}^{i-1}\norm{A_hw_{j,h}^n}{L^2}
		+\sum_{j=i+1}^m\norm{A_hu_{j,h}^n}{L^2}
		\right)\\
		&\leq C_R\left(
		1+\bnorm{A_h^{3/2}z_{i,h}^n}{L^2}
		+\norm{A_h\bff w_h^n}{L^2}
		+\norm{A_h\bff u_h^n}{L^2}
		\right)\\
		&\leq C_R\left(
		1+\bnorm{A_h^{3/2}z_{i,h}^n}{L^2}
		+\norm{A_h\bff u_h^n}{L^2}
		\right),
	\end{align*}
	where the last inequality follows from \eqref{eq:sweep-H2-estimate}.
	Consequently,
	\begin{align*}
		&\mathbb E\left[
		\left(
		\sum_{n<\mu_R}\tau\norm{\bff v_h^n}{H^1}^2
		\right)^r
		\right]\\
		&\quad\leq
		C_{R,r}\mathbb E\left[
		\left(
		T+
		\sum_{n<\mu_R}\sum_{i=1}^m
		\tau\bnorm{A_h^{3/2}z_{i,h}^n}{L^2}^2
		+T\max_{0\leq n\leq\mu_R}
		\norm{A_h\bff u_h^n}{L^2}^2
		\right)^r
		\right]\\
		&\quad\leq
		C_{R,r,T}
		+C_{R,r}\mathbb E\left[
		\left(
		\sum_{n<\mu_R}\sum_{i=1}^m
		\tau\bnorm{A_h^{3/2}z_{i,h}^n}{L^2}^2
		\right)^r
		\right]+
		C_{R,r,T}\mathbb E\left[
		\max_{0\leq n\leq\mu_R}(Y_h^n)^r
		\right]
		\leq C_{R,r}.
	\end{align*}
	The last inequality follows from
	\eqref{eq:discrete-H2-max-moment}
	and the estimate for the accumulated dissipation obtained
	from \eqref{eq:Ah-stopped-u} with $k=N$.
	Together with these estimates, this proves
	\eqref{eq:discrete-H2-moments} for $r\geq2$.
	The case $1\leq r<2$ follows by Jensen's inequality.
\end{proof}

The following lemma quantifies the consistency error introduced by the sequential deterministic sweep and establishes the temporal increments of the numerical solution.

\begin{lemma}\label{lem:sequential-drift-consistency}
	For every $n=0,\ldots,N-1$, there exists an
	$\mathcal F_{t_n}$-measurable
	$\bff r_h^n\in\mathcal V_h^m$ such that
	\begin{equation}\label{eq:tangent-drift-consistency}
		\bff v_h^n
		=-A_h\bff u_h^n+\mathscr F_h(\bff u_h^n)
		-\frac12\bff\kappa_h(\bff u_h^n)-\bff r_h^n.
	\end{equation}
	Moreover, for every $R>1$ and $0<\tau\leq\tau_R$,
	\begin{align}
		\mathbb E\left[
		\sum_{n<\mu_R}\tau\norm{\bff r_h^n}{-1,h}^2
		\right]
		&\leq C_R\tau^2,
		\label{eq:sequential-drift-residual}\\
		\mathbb E\left[
		\sum_{n<\mu_R}\tau
		\norm{\bff u_h^{n+1}-\bff u_h^n}{H^1}^2
		\right]
		&\leq C_R\tau.
		\label{eq:numerical-H1-increments}
	\end{align}
	If $\bff g=0$, the right-hand side of
	\eqref{eq:numerical-H1-increments}
	improves to $C_R\tau^2$.
\end{lemma}

\begin{proof}
	We first prove \eqref{eq:tangent-drift-consistency}
	and \eqref{eq:sequential-drift-residual}.
	Recall the operator $\mathcal L_{i,h}^n$
	from \eqref{eq:Lh-sym} and the orthogonal
	projector $P_{u_{i,h}^n}$ onto
	$\mathcal K_h(u_{i,h}^n)$.
	Applying $P_{u_{i,h}^n}$ to
	\eqref{eq:stage-unprojected-H2},
	using $z_{i,h}^n=u_{i,h}^n+\tau v_{i,h}^n$,
	and recalling the definition of $B_{i,h}^n$,
	we obtain
	\begin{align*}
		v_{i,h}^n
		={}&-P_{u_{i,h}^n}\left[
		A_hu_{i,h}^n
		+\Pi_h\Biggl(
		V_i u_{i,h}^n+\mu_i(u_{i,h}^n)^3
		+u_{i,h}^n
		\sum_{\substack{j=1\\j\ne i}}^m
		\beta_{ij}(u_{j,h}^n)^2
		\Biggr)
		\right]
		-\tau P_{u_{i,h}^n}
		\mathcal L_{i,h}^nv_{i,h}^n\\
		&-P_{u_{i,h}^n}\Pi_h\Bigg[
		u_{i,h}^n\sum_{j=1}^{i-1}\beta_{ij}
		\left((w_{j,h}^n)^2-(u_{j,h}^n)^2\right)
		+\mu_i\left((z_{i,h}^n)^3-(u_{i,h}^n)^3\right)
		\Bigg].
	\end{align*}
	By \eqref{eq:lambda-h} and
	\eqref{eq:Fh-definition}, the first term
	on the right-hand side equals
	$-A_hu_{i,h}^n+\mathscr F_{i,h}(\bff u_h^n)
	-\frac12\kappa_{i,h}(u_{i,h}^n)$.
	Indeed, its normal component is
	$\lambda_{i,h}(\bff u_h^n)u_{i,h}^n$,
	since $\bnorm{u_{i,h}^n}{L^2}=1$.
	Thus, \eqref{eq:tangent-drift-consistency} holds
	with
	\begin{equation}\label{eq:sequential-residual-formula}
			r_{i,h}^n
			=\tau P_{u_{i,h}^n}
			\mathcal L_{i,h}^nv_{i,h}^n
			+P_{u_{i,h}^n}\Pi_h\Bigg[
			u_{i,h}^n\sum_{j=1}^{i-1}\beta_{ij}
			\left((w_{j,h}^n)^2-(u_{j,h}^n)^2\right)
			+\mu_i\left((z_{i,h}^n)^3-(u_{i,h}^n)^3\right)
			\Bigg].
	\end{equation}
	Since all the deterministic stage variables are
	$\mathcal F_{t_n}$-measurable, so is $\bff r_h^n$.
	
	We now estimate \eqref{eq:sequential-residual-formula}
	on $\{n<\mu_R\}$.
	By \eqref{eq:discrete-negative-norm},
	\eqref{eq:cauchy-schwarz-negative},
	and \eqref{eq:stopped-discrete-bounds}, we have
	\begin{align*}
		\norm{P_{u_{i,h}^n}\phi_h}{-1,h}
		&\leq
		\norm{\phi_h}{-1,h}
		+\bigl|\inpro{\phi_h}{u_{i,h}^n}\bigr|
		\norm{u_{i,h}^n}{-1,h}\\
		&\leq
		\left(
		1+\norm{\nabla u_{i,h}^n}{L^2}
		\norm{u_{i,h}^n}{-1,h}
		\right)\norm{\phi_h}{-1,h}\\
		&\leq C_R\norm{\phi_h}{-1,h}.
	\end{align*}
	Moreover, the $H^1$-bounds in
	\eqref{eq:stopped-discrete-bounds} and $H_0^1\hookrightarrow L^6$ give
	$\bnorm{B_{i,h}^n}{L^3}\leq C_R$.
	Hence, by \eqref{eq:Lh-sym}, we obtain
	\begin{align*}
		\norm{\mathcal L_{i,h}^nv_{i,h}^n}{-1,h}
		&\leq
		\norm{\nabla v_{i,h}^n}{L^2}
		+C\norm{B_{i,h}^nv_{i,h}^n}{L^{6/5}}\\
		&\leq
		\norm{\nabla v_{i,h}^n}{L^2}
		+C\norm{B_{i,h}^n}{L^3}
		\norm{v_{i,h}^n}{L^2}\\
		&\leq C_R\norm{v_{i,h}^n}{H^1}.
	\end{align*}
	
	For the competition terms in
	\eqref{eq:sequential-residual-formula},
	H\"older's inequality and the embedding
	$L^{6/5}\hookrightarrow H^{-1}$ give
	\begin{align*}
		\norm{\Pi_h\left[
			u_{i,h}^n\left((w_{j,h}^n)^2-(u_{j,h}^n)^2\right)
			\right]}{-1,h}
		&\leq
		C\norm{u_{i,h}^n}{L^6}
		\norm{w_{j,h}^n+u_{j,h}^n}{L^6}
		\norm{w_{j,h}^n-u_{j,h}^n}{L^2}\\
		&\leq
		C_R\tau\norm{v_{j,h}^n}{L^2},
	\end{align*}
	where the last inequality follows from
	\eqref{eq:deterministic-normalization-error}.
	Similarly, since
	$z_{i,h}^n-u_{i,h}^n=\tau v_{i,h}^n$, we have
	\begin{align*}
		\norm{\Pi_h\left[
			(z_{i,h}^n)^3-(u_{i,h}^n)^3
			\right]}{-1,h}
		&\leq
		C\norm{z_{i,h}^n-u_{i,h}^n}{L^2}
		\left(
		\norm{z_{i,h}^n}{L^6}^2
		+\norm{u_{i,h}^n}{L^6}^2
		\right)
		\\
		&\leq
		C_R\tau\norm{v_{i,h}^n}{L^2}.
	\end{align*}
	Combining these bounds with
	\eqref{eq:sequential-residual-formula}
	yields $\norm{\bff r_h^n}{-1,h} \leq C_R\tau\norm{\bff v_h^n}{H^1}$.
	Consequently, Proposition~\ref{pro:discrete-H2}
	implies
	\begin{align*}
		\mathbb E\left[
		\sum_{n<\mu_R}\tau
		\norm{\bff r_h^n}{-1,h}^2
		\right]
		\leq
		C_R\tau^2\mathbb E\left[
		\sum_{n<\mu_R}\tau
		\norm{\bff v_h^n}{H^1}^2
		\right]
		\leq C_R\tau^2,
	\end{align*}
	thus proving \eqref{eq:sequential-drift-residual}.
	
	Next, we prove \eqref{eq:numerical-H1-increments}.
	By \eqref{eq:deterministic-normalization}
	and \eqref{eq:discrete-constraint}, we can write
	\begin{align*}
		w_{i,h}^n-u_{i,h}^n
		={}&
		\frac{\tau v_{i,h}^n}{\bnorm{z_{i,h}^n}{L^2}}
		+\left(
		\frac1{\bnorm{z_{i,h}^n}{L^2}}-1
		\right)u_{i,h}^n,
	\end{align*}
	where
	\[
	0\leq1-\frac1{\bnorm{z_{i,h}^n}{L^2}}
	\leq\tau\norm{v_{i,h}^n}{L^2}.
	\]
	Thus, by \eqref{eq:stopped-discrete-bounds},
	\begin{align*}
		\norm{w_{i,h}^n-u_{i,h}^n}{H^1}
		&\leq
		\tau\norm{v_{i,h}^n}{H^1}
		+\tau\norm{v_{i,h}^n}{L^2}
		\norm{u_{i,h}^n}{H^1}
		\leq C_R\tau\norm{v_{i,h}^n}{H^1}.
	\end{align*}
	Summing over the components then gives
	\begin{equation}\label{eq:deterministic-H1-increment}
		\norm{\bff w_h^n-\bff u_h^n}{H^1}^2
		\leq C_R\tau^2\norm{\bff v_h^n}{H^1}^2.
	\end{equation}
	
	For the stochastic normalization,
	\eqref{eq:normalization-step} and identities
	\eqref{eq:discrete-constraint} give
	\begin{align*}
		\norm{u_{i,h}^{n+1}-w_{i,h}^n}{H^1}
		&\leq
		\norm{\xi_{i,h}^n}{H^1}
		+\frac12\norm{\xi_{i,h}^n}{L^2}^2
		\norm{w_{i,h}^n}{H^1}\\
		&\leq
		C_R\left(
		|\Delta W^{i,n}|+\tau
		+(|\Delta W^{i,n}|+\tau)^2
		\right)\\
		&\leq
		C_R\left(
		|\Delta W^{i,n}|+|\Delta W^{i,n}|^2+\tau
		\right),
	\end{align*}
	where we also used
	\eqref{eq:tangent-increment},
	\eqref{eq:noise-factor-H1}, and
	\eqref{eq:stopped-discrete-bounds} in the second inequality.
	By noting the Gaussian moments
	$\mathbb E_n[|\Delta W^{i,n}|^2]=\tau$
	and $\mathbb E_n[|\Delta W^{i,n}|^4]=3\tau^2$,
	we obtain, on $\{n<\mu_R\}$,
	\begin{equation}\label{eq:stochastic-H1-increment}
		\mathbb E_n\left[
		\norm{\bff u_h^{n+1}-\bff w_h^n}{H^1}^2
		\right]\leq C_R\tau.
	\end{equation}
	
	Finally, by the triangle inequality,
	\eqref{eq:deterministic-H1-increment},
	and \eqref{eq:stochastic-H1-increment},
	we have
	\begin{align*}
		\mathbb E\left[
		\sum_{n<\mu_R}\tau
		\norm{\bff u_h^{n+1}-\bff u_h^n}{H^1}^2
		\right]
		&\leq
		C_R\tau^2\mathbb E\left[
		\sum_{n<\mu_R}\tau
		\norm{\bff v_h^n}{H^1}^2
		\right]
		+C_R\tau^2\sum_{n=0}^{N-1}\mathbb P(n<\mu_R)\\
		&\leq
		C_R\tau^2+C_RT\tau
		\leq C_R\tau,
	\end{align*}
	where the second inequality follows from
	Proposition~\ref{pro:discrete-H2} and the
	predictability of $\{n<\mu_R\}$.
	This proves \eqref{eq:numerical-H1-increments}.
	
	If $\bff g=0$, then $\xi_{i,h}^n=0$
	and $\bff u_h^{n+1}=\bff w_h^n$.
	Therefore, \eqref{eq:deterministic-H1-increment}
	and Proposition~\ref{pro:discrete-H2} give
	\begin{align*}
		\mathbb E\left[
		\sum_{n<\mu_R}\tau
		\norm{\bff u_h^{n+1}-\bff u_h^n}{H^1}^2
		\right]
		\leq
		C_R\tau^2\mathbb E\left[
		\sum_{n<\mu_R}\tau
		\norm{\bff v_h^n}{H^1}^2
		\right]
		\leq C_R\tau^2.
	\end{align*}
	This completes the proof of the lemma.
\end{proof}


\subsection{Temporal error estimates}
\label{subsec:temporal-error}

We now localize the higher-order norms of the exact
and semi-discrete solutions. For $S>0$, define
\begin{equation}\label{eq:continuous-high-stop}
	\sigma_S^h:=
	\inf\left\{
	t\in[0,T]:
	\norm{A\bff u(t)}{L^2}^2
	+\norm{A_h\bff w_h(t)}{L^2}^2>S
	\right\}\wedge T,
\end{equation}
where $\inf\varnothing=+\infty$.
With $\mu_R$ defined by \eqref{eq:mu-R}, set
\begin{equation}\label{eq:combined-exit-index}
	\nu_{R,S}:=\mu_R
	\wedge\inf\left\{
	n\in\{0,\ldots,N\}:t_n\geq\sigma_S^h
	\right\}
	\wedge\inf\left\{
	n\in\{0,\ldots,N\}:
	\norm{A_h\bff u_h^n}{L^2}^2>S
	\right\},
\end{equation}
with the same convention for empty infima.
The continuity and adaptedness of $A\bff u$
and $A_h\bff w_h$ imply that $\sigma_S^h$
is a stopping time. Moreover, $\nu_{R,S}$
is a grid stopping time, since
$\{\sigma_S^h\leq t_n\}$ and
$\bigl\{\norm{A_h\bff u_h^n}{L^2}^2>S \bigr\}$
belong to $\mathcal F_{t_n}$.

By construction, on $\{n<\nu_{R,S}\}$,
\[
	t_n<\sigma_S^h,\qquad
	\norm{A\bff u(t_n)}{L^2}^2
	+\norm{A_h\bff w_h(t_n)}{L^2}^2\leq S,
	\qquad
	\norm{A_h\bff u_h^n}{L^2}^2\leq S.
\]
In particular, the coefficient estimates in
Lemmas~\ref{lem:discrete-coefficient-Lipschitz}
and \ref{lem:nonlinear-coefficient-consistency}
apply on $\{n<\nu_{R,S}\}$.
Furthermore, $\nu_{R,S}\leq\mu_R$,
so the stopped numerical estimates established
in the preceding lemmas remain applicable.

Define
\begin{equation}\label{eq:ehn-eta-h}
\bff e_h^n:=
\bff w_h(t_n\wedge\sigma_S^h)-\bff u_h^n,
\qquad
\bff\eta_h(t):=\bff u(t)-\bff w_h(t).
\end{equation}
Since $\bff w_h(0)=\bff u_h^0$, we have
$\bff e_h^0=0$. Moreover, on
$\{n<\nu_{R,S}\}$, we can write
\begin{equation}\label{eq:utn-minus-uhn}
\bff u(t_n)-\bff u_h^n
=\bff\eta_h(t_n)+\bff e_h^n.
\end{equation}

\begin{lemma}\label{lem:temporal-error-increment}
	Let $R>1$, $S>0$, and $0<\tau\leq\tau_R$.
	For every $n<\nu_{R,S}$, the temporal error satisfies
	\begin{equation}\label{eq:temporal-error-identity}
		\bff e_h^{n+1}-\bff e_h^n+\tau A_h\bff e_h^{n+1}
		=\tau\bigl(\Pi_h\mathscr F(\bff u(t_n))-\mathscr F_h(\bff u_h^n)\bigr)
		+\bff M_h^{n+1}+\bff d_h^n-\bff\rho_h^n,
	\end{equation}
	where $\bff\rho_h^n$ is the normalization residual
	from Lemma~\ref{lem:normalization-residual}, satisfying
	\eqref{eq:normalization-residual-estimate}.
	The temporal consistency defect $\bff d_h^n$ is given by
	\begin{equation}\label{eq:temporal-defect-formula}
		\begin{aligned}
			\bff d_h^n
			={}&
			\int_{t_n}^{t_{n+1}}\mathbf1_{\{s\leq\sigma_S^h\}}
			A_h\left(\bff w_h(t_{n+1}\wedge\sigma_S^h)-\bff w_h(s)\right)\,\ds\\
			&+\int_{t_n}^{t_{n+1}}\mathbf1_{\{s\leq\sigma_S^h\}}
			\Pi_h\left(\mathscr F(\bff u(s))-\mathscr F(\bff u(t_n))\right)\,\ds\\
			&+(t_{n+1}-t_{n+1}\wedge\sigma_S^h)
			\left(A_h\bff w_h(t_{n+1}\wedge\sigma_S^h)-\Pi_h\mathscr F(\bff u(t_n))\right)\\
			&-\tau A_h(\bff u_h^{n+1}-\bff u_h^n)+\tau\bff r_h^n,
		\end{aligned}
	\end{equation}
	with $\bff r_h^n$ defined by
	\eqref{eq:sequential-residual-formula}.
	The stochastic increment is
	\begin{equation}\label{eq:stopped-noise-difference}
		\bff M_h^{n+1}:=
		\int_{t_n}^{t_{n+1}}
		\left(
		\mathbf1_{\{s\leq\sigma_S^h\}}\Pi_h\bff q(\bff u(s))
		-\bff q_h(\bff u_h^n)
		\right)\,\mathrm d\bff W(s),
	\end{equation}
	which satisfies $\mathbb E_n[\bff M_h^{n+1}]=0$.
	
	Moreover, for every $\ell=1,\ldots,N$,
	\begin{align}
		\mathbb E\left[
		\sum_{n<\ell\wedge\nu_{R,S}} \frac{1}{\tau}
		\norm{\bff d_h^n}{-1,h}^2
		\right]
		&\leq C_{R,S}\tau,
		\label{eq:temporal-consistency-defect}\\
		\mathbb E\left[
		\sum_{n<\ell\wedge\nu_{R,S}}
		\norm{\bff M_h^{n+1}}{L^2}^2
		\right]
		&\leq C_{R,S}(h^4+\tau)
		+C\tau\sum_{n=0}^{\ell-1}
		\mathbb E\left[
		\mathbf1_{\{n<\nu_{R,S}\}}\norm{\bff e_h^n}{L^2}^2
		\right].
		\label{eq:temporal-noise-defect}
	\end{align}
	The constants are independent of $h$, $\tau$, and $\ell$.
	
	If $\bff g=0$ and $\sigma_S^h=T$ almost surely,
	then $\bff M_h^{n+1}=0$, and the right-hand side
	of \eqref{eq:temporal-consistency-defect}
	improves to $C_{R,S}\tau^2$.
\end{lemma}

\begin{proof}
	The proof proceeds in three steps.
	
	\smallskip
	
	\noindent\textbf{Step 1: Error identity.}
	
	For $n<\nu_{R,S}$, integrating
	\eqref{eq:dwh-symbolic} over
	$[t_n,t_{n+1}\wedge\sigma_S^h]$ gives
	\begin{align*}
		&\bff w_h(t_{n+1}\wedge\sigma_S^h)-\bff w_h(t_n)\\
		&\quad=
		\int_{t_n}^{t_{n+1}}\mathbf1_{\{s\leq\sigma_S^h\}}
		\bigl(-A_h\bff w_h(s)+\Pi_h\mathscr F(\bff u(s))\bigr)\,\ds
		+\int_{t_n}^{t_{n+1}}\mathbf1_{\{s\leq\sigma_S^h\}}
		\Pi_h\bff q(\bff u(s))\,\mathrm d\bff W(s).
	\end{align*}
	On the other hand, combining
	\eqref{eq:numerical-Ito-increment} with
	\eqref{eq:tangent-drift-consistency} yields
	\[
	\bff u_h^{n+1}-\bff u_h^n
	=\tau\bigl(-A_h\bff u_h^n+\mathscr F_h(\bff u_h^n)-\bff r_h^n\bigr)
	+\bff q_h(\bff u_h^n)\Delta\bff W^n+\bff\rho_h^n.
	\]
	Subtracting these equations and using
	\eqref{eq:temporal-defect-formula}
	and \eqref{eq:stopped-noise-difference}
	proves \eqref{eq:temporal-error-identity}.
	The integrand in \eqref{eq:stopped-noise-difference}
	is predictable, and hence
	$\mathbb E_n[\bff M_h^{n+1}]=0$.
	
	\smallskip
	
	\noindent\textbf{Step 2: Temporal consistency defect.}
	
	We estimate the terms in \eqref{eq:temporal-defect-formula}
	on $\{n<\nu_{R,S}\}$.
	For the first integral, Cauchy--Schwarz inequality and $\norm{A_h\bff\phi_h}{-1,h} =\norm{\nabla\bff\phi_h}{L^2}$ give
	\begin{align*}
		\frac{1}{\tau} \norm{
			\int_{t_n}^{t_{n+1}}\mathbf1_{\{s\leq\sigma_S^h\}}
			A_h\left(\bff w_h(t_{n+1}\wedge\sigma_S^h)-\bff w_h(s)\right) \ds
		}{-1,h}^2
		\leq
		\int_{t_n}^{t_{n+1}}
		\norm{\bff w_h(t_{n+1}\wedge\sigma_S^h)
			-\bff w_h(s\wedge\sigma_S^h)}{H^1}^2 \ds.
	\end{align*}
	Similarly, the $H^{-1}$-stability of $\Pi_h$
	and \eqref{eq:F-local-Lipschitz} imply
	\begin{align*}
		\frac{1}{\tau} \norm{
			\int_{t_n}^{t_{n+1}}\mathbf1_{\{s\leq\sigma_S^h\}}
			\Pi_h\left(\mathscr F(\bff u(s))-\mathscr F(\bff u(t_n))\right)\,\ds
		}{-1,h}^2
		\leq
		C_S\int_{t_n}^{t_{n+1}}
		\norm{\bff u(s\wedge\sigma_S^h)
			-\bff u(t_n\wedge\sigma_S^h)}{L^2}^2\,\ds.
	\end{align*}
	Thus, summing over $n<\ell\wedge\nu_{R,S}$,
	taking expectations, and applying
	\eqref{eq:semidiscrete-time-regularity}
	with $\theta=\sigma_S^h$ and $r=1$,
	we obtain an upper bound $C_S\tau$
	for each of these two contributions.
	
	For the third term in
	\eqref{eq:temporal-defect-formula},
	the definition of $\sigma_S^h$ in \eqref{eq:continuous-high-stop}
	and the bound for $\mathscr F$ on bounded
	$\D(A)^m$-sets give the estimate
	\[
	\norm{
		A_h\bff w_h(t_{n+1}\wedge\sigma_S^h)
		-\Pi_h\mathscr F(\bff u(t_n))
	}{-1,h}
	\leq C_S.
	\]
	Moreover, on $\{n<\nu_{R,S}\}$,
	the factor $t_{n+1}-t_{n+1}\wedge\sigma_S^h$
	is nonzero only if
	$t_n<\sigma_S^h<t_{n+1}$.
	Since this can occur for at most one
	time step, we have, pathwise,
	\begin{align}
		&\sum_{n<\ell\wedge\nu_{R,S}} \frac{1}{\tau}
		(t_{n+1}-t_{n+1}\wedge\sigma_S^h)^2
		\norm{
			A_h\bff w_h(t_{n+1}\wedge\sigma_S^h)
			-\Pi_h\mathscr F(\bff u(t_n))
		}{-1,h}^2
		\notag\\
		&\quad\leq C_S
		\sum_{n<\ell\wedge\nu_{R,S}} \frac{1}{\tau}
		(t_{n+1}-t_{n+1}\wedge\sigma_S^h)^2
		\leq C_S\tau.
		\label{eq:terminal-stopping-remainder}
	\end{align}
	
	Finally, for the last two terms in
	\eqref{eq:temporal-defect-formula}, estimates \eqref{eq:sequential-drift-residual} and \eqref{eq:numerical-H1-increments}
	give
	\begin{align*}
		&\mathbb E\left[
		\sum_{n<\ell\wedge\nu_{R,S}} \frac{1}{\tau}
		\norm{-\tau A_h(\bff u_h^{n+1}-\bff u_h^n)+\tau\bff r_h^n}{-1,h}^2
		\right]\\
		&\quad\leq
		2\mathbb E\left[
		\sum_{n<\mu_R}\tau
		\norm{\bff u_h^{n+1}-\bff u_h^n}{H^1}^2
		\right]
		+2\mathbb E\left[
		\sum_{n<\mu_R}\tau
		\norm{\bff r_h^n}{-1,h}^2
		\right]\\
		&\quad\leq C_R(\tau+\tau^2)
		\leq C_R\tau.
	\end{align*}
	Combining these four estimates and applying the triangle inequality proves
	\eqref{eq:temporal-consistency-defect}.
	
	\smallskip
	
	\noindent\textbf{Step 3: Stochastic defect.}
	
	By \eqref{eq:diffusion-coefficient-consistency},
	on $\{n<\nu_{R,S}\}$ and for
	$t_n\leq s\leq t_{n+1}\wedge\sigma_S^h$,
	we obtain
	\begin{align*}
		\norm{\Pi_h\bff q(\bff u(s))-\bff q_h(\bff u_h^n)}{L^2}^2
		&\leq C\norm{\bff u(s)-\bff u_h^n}{L^2}^2\\
		&\leq C\left(
		\norm{\bff u(s\wedge\sigma_S^h)-\bff u(t_n\wedge\sigma_S^h)}{L^2}^2
		+\norm{\bff\eta_h(t_n)}{L^2}^2
		+\norm{\bff e_h^n}{L^2}^2
		\right).
	\end{align*}
	For the part of the stochastic integral
	after $\sigma_S^h$, the bound
	$\norm{\bff q_h(\bff u_h^n)}{L^2}\leq C$
	and the definition \eqref{eq:combined-exit-index}
	give, pathwise,
	\[
	\sum_{n<\ell\wedge\nu_{R,S}}
	\int_{t_n}^{t_{n+1}}
	\mathbf1_{\{s>\sigma_S^h\}}
	\norm{\bff q_h(\bff u_h^n)}{L^2}^2\,\ds
	\leq C\tau.
	\]
	
	Applying It\^o's isometry to
	\eqref{eq:stopped-noise-difference},
	and using the predictability of
	$\{n<\nu_{R,S}\}$, we obtain
	\begin{align*}
		\mathbb E\left[
		\sum_{n<\ell\wedge\nu_{R,S}}
		\norm{\bff M_h^{n+1}}{L^2}^2
		\right]
		&=
		\mathbb E\left[
		\sum_{n<\ell\wedge\nu_{R,S}}
		\int_{t_n}^{t_{n+1}}
		\mathbf1_{\{s\leq\sigma_S^h\}}
		\norm{\Pi_h\bff q(\bff u(s))-\bff q_h(\bff u_h^n)}{L^2}^2\,\ds
		\right]\\
		&\qquad+
		\mathbb E\left[
		\sum_{n<\ell\wedge\nu_{R,S}}
		\int_{t_n}^{t_{n+1}}
		\mathbf1_{\{s>\sigma_S^h\}}
		\norm{\bff q_h(\bff u_h^n)}{L^2}^2\,\ds
		\right]\\
		&\leq
		C\mathbb E\left[
		\sum_{n=0}^{N-1}\int_{t_n}^{t_{n+1}}
		\norm{\bff u(s\wedge\sigma_S^h)-\bff u(t_n\wedge\sigma_S^h)}{L^2}^2\,\ds
		\right]\\
		&\qquad+
		CT\mathbb E\left[
		\sup_{t\in[0,T]}\norm{\bff\eta_h(t)}{L^2}^2
		\right]
		+C\tau\sum_{n=0}^{\ell-1}
		\mathbb E\left[
		\mathbf1_{\{n<\nu_{R,S}\}}\norm{\bff e_h^n}{L^2}^2
		\right]+C\tau\\
		&\leq
		C(h^4+\tau)
		+C\tau\sum_{n=0}^{\ell-1}
		\mathbb E\left[
		\mathbf1_{\{n<\nu_{R,S}\}}\norm{\bff e_h^n}{L^2}^2
		\right],
	\end{align*}
	where the last inequality follows from
	\eqref{eq:semidiscrete-time-regularity}
	and \eqref{eq:parabolic-projection-L2}.
	This proves \eqref{eq:temporal-noise-defect}.
	
	Finally, suppose that $\bff g=0$ and
	$\sigma_S^h=T$ almost surely.
	Then, $\bff q=\bff q_h=0$, so $\bff M_h^{n+1}=0$, and the term in
	\eqref{eq:terminal-stopping-remainder} vanishes. By the deterministic improvements in \eqref{eq:semidiscrete-time-regularity}
	and \eqref{eq:numerical-H1-increments}, together with \eqref{eq:sequential-drift-residual}, we obtain
	\[
	\mathbb E\left[
	\sum_{n<\ell\wedge\nu_{R,S}} \frac{1}{\tau}
	\norm{\bff d_h^n}{-1,h}^2
	\right]\leq C_{R,S}\tau^2.
	\]
	This completes the proof.
\end{proof}

\begin{proposition}\label{pro:temporal-error}
	For every $R>1$, $S>0$, and $0<\tau\leq\tau_R$,
	\begin{equation}\label{eq:temporal-error}
		\mathbb E\left[
		\max_{0\leq n\leq\nu_{R,S}}\norm{\bff e_h^n}{L^2}^2
		+\sum_{n<\nu_{R,S}}\tau\norm{\nabla\bff e_h^{n+1}}{L^2}^2
		\right]\leq C_{R,S}(h^4+\tau),
	\end{equation}
	where $C_{R,S}$ is independent of $h$ and $\tau$.
	The same estimate holds with $\nabla \bff e_h^n$
	in place of $\nabla \bff e_h^{n+1}$ in the sum in \eqref{eq:temporal-error}.
\end{proposition}

\begin{proof}
	For $n<\nu_{R,S}$, testing \eqref{eq:temporal-error-identity}
	with $2\bff e_h^{n+1}$ and using the polarization identity, we obtain
	\begin{align}\label{eq:ehn-stopped}
		&\norm{\bff e_h^{n+1}}{L^2}^2-\norm{\bff e_h^n}{L^2}^2
		+\norm{\bff e_h^{n+1}-\bff e_h^n}{L^2}^2
		+2\tau\norm{\nabla\bff e_h^{n+1}}{L^2}^2
		\nonumber\\
		&\quad=
		2\tau\inpro{\Pi_h\mathscr F(\bff u(t_n))-\mathscr F_h(\bff u_h^n)}{\bff e_h^{n+1}}
		+2\inpro{\bff d_h^n}{\bff e_h^{n+1}}
		+2\inpro{\bff M_h^{n+1}-\bff\rho_h^n}{\bff e_h^{n+1}}.
	\end{align}
	We estimate the three terms on the right-hand side.
	
	By \eqref{eq:full-coefficient-consistency},
	the bounds in \eqref{eq:combined-exit-index},
	and by writing $\bff u(t_n)-\bff u_h^n=\bff\eta_h(t_n)+\bff e_h^n$,
	we have
	\begin{equation}\label{eq:stopped-drift-difference}
		\norm{\Pi_h\mathscr F(\bff u(t_n))-\mathscr F_h(\bff u_h^n)}{L^2}
		\leq C_S\left(h^2+\norm{\bff\eta_h(t_n)}{L^2}
		+\norm{\bff e_h^n}{L^2}\right).
	\end{equation}
	Consequently, Poincar\'e's and Young's inequalities give
	\begin{align*}
		2\tau\left|
		\inpro{\Pi_h\mathscr F(\bff u(t_n))-\mathscr F_h(\bff u_h^n)}
		{\bff e_h^{n+1}}\right|
		\leq
		\frac{\tau}{4}\norm{\nabla\bff e_h^{n+1}}{L^2}^2
		+C_S\tau\bigl(h^4+\norm{\bff\eta_h(t_n)}{L^2}^2
		+\norm{\bff e_h^n}{L^2}^2\bigr).
	\end{align*}
	Similarly, by \eqref{eq:cauchy-schwarz-negative},
	\[
	2\left|\inpro{\bff d_h^n}{\bff e_h^{n+1}}\right|
	\leq\frac{\tau}{4}\norm{\nabla\bff e_h^{n+1}}{L^2}^2
	+C\tau^{-1}\norm{\bff d_h^n}{-1,h}^2.
	\]
	
	For the stochastic and normalization residuals, we write
	\begin{align*}
		2\inpro{\bff M_h^{n+1}-\bff\rho_h^n}{\bff e_h^{n+1}}
		&=
		2\inpro{\bff M_h^{n+1}-\bff\rho_h^n+\mathbb E_n[\bff\rho_h^n]}{\bff e_h^n}\\
		&\qquad+
		2\inpro{\bff M_h^{n+1}-\bff\rho_h^n+\mathbb E_n[\bff\rho_h^n]}
		{\bff e_h^{n+1}-\bff e_h^n}
		-2\inpro{\mathbb E_n[\bff\rho_h^n]}{\bff e_h^{n+1}}.
	\end{align*}
	Young's inequality yields
	\begin{align*}
		2\left|\inpro{\bff M_h^{n+1}-\bff\rho_h^n+\mathbb E_n[\bff\rho_h^n]}
		{\bff e_h^{n+1}-\bff e_h^n}\right|
		\leq
		\frac12\norm{\bff e_h^{n+1}-\bff e_h^n}{L^2}^2
		+C\left(\norm{\bff M_h^{n+1}}{L^2}^2
		+\norm{\bff\rho_h^n-\mathbb E_n[\bff\rho_h^n]}{L^2}^2\right).
	\end{align*}
	
	Combining these estimates and continuing from \eqref{eq:ehn-stopped}, multiplying by
	$\mathbf1_{\{n<\nu_{R,S}\}}$, and summing over
	$n=0,\ldots,k-1$, we obtain,
	\begin{align}
		&\norm{\bff e_h^{k\wedge\nu_{R,S}}}{L^2}^2
		+\frac12\sum_{n<k\wedge\nu_{R,S}}
		\norm{\bff e_h^{n+1}-\bff e_h^n}{L^2}^2
		+\sum_{n<k\wedge\nu_{R,S}}\tau
		\norm{\nabla\bff e_h^{n+1}}{L^2}^2
		\nonumber\\
		&\quad\leq
		C_S\sum_{n<k\wedge\nu_{R,S}}\tau
		\left(h^4+\norm{\bff\eta_h(t_n)}{L^2}^2+\norm{\bff e_h^n}{L^2}^2\right)
		+C\sum_{n<k\wedge\nu_{R,S}}\tau^{-1}
		\norm{\bff d_h^n}{-1,h}^2
		\nonumber\\
		&\qquad+
		C\sum_{n<k\wedge\nu_{R,S}}
		\left(\norm{\bff M_h^{n+1}}{L^2}^2
		+\norm{\bff\rho_h^n-\mathbb E_n[\bff\rho_h^n]}{L^2}^2\right)
		\nonumber\\
		&\qquad+
		2\sum_{n<k\wedge\nu_{R,S}}
		\inpro{\bff M_h^{n+1}-\bff\rho_h^n+\mathbb E_n[\bff\rho_h^n]}{\bff e_h^n}
		+2\sum_{n<k\wedge\nu_{R,S}}
		\norm{\mathbb E_n[\bff\rho_h^n]}{L^2}\norm{\bff e_h^{n+1}}{L^2}.
		\label{eq:summed-temporal-error}
	\end{align}
	
	We now estimate the terms on the right-hand side
	for every deterministic $j=1,\ldots,N$.
	By \eqref{eq:parabolic-projection-L2}, we have
	\[
	\mathbb E\left[
	\sum_{n<j\wedge\nu_{R,S}}\tau\norm{\bff\eta_h(t_n)}{L^2}^2
	\right]
	\leq T\mathbb E\left[
	\sup_{t\in[0,T]}\norm{\bff\eta_h(t)}{L^2}^2
	\right]\leq Ch^4.
	\]
	Moreover, Lemmas~\ref{lem:normalization-residual}
	and \ref{lem:temporal-error-increment} give
	\begin{align*}
		&\mathbb E\left[
		\sum_{n<j\wedge\nu_{R,S}}
		\left(
		\tau^{-1}\norm{\bff d_h^n}{-1,h}^2
		+\norm{\bff M_h^{n+1}}{L^2}^2
		+\norm{\bff\rho_h^n-\mathbb E_n[\bff\rho_h^n]}{L^2}^2
		\right)
		\right]\\
		&\quad\leq C_{R,S}(h^4+\tau)
		+C\tau\sum_{n=0}^{j-1}
		\mathbb E\left[
		\mathbf1_{\{n<\nu_{R,S}\}}\norm{\bff e_h^n}{L^2}^2
		\right].
	\end{align*}
	
	Next, since $\bff e_h^n$ and
	$\mathbf1_{\{n<\nu_{R,S}\}}$ are
	$\mathcal F_{t_n}$-measurable, and
	$\mathbb E_n\left[
	\bff M_h^{n+1}-\bff\rho_h^n+\mathbb E_n[\bff\rho_h^n]
	\right]=0$,
	the fourth term on the right-hand side of
	\eqref{eq:summed-temporal-error} is a sum of martingale differences.
	The discrete Burkholder--Davis--Gundy and Young inequalities then yield,
	for every $\varepsilon>0$,
	\begin{align*}
		&\mathbb E\left[
		\max_{0\leq k\leq j}
		\left|
		\sum_{n<k\wedge\nu_{R,S}}
		\inpro{\bff M_h^{n+1}-\bff\rho_h^n+\mathbb E_n[\bff\rho_h^n]}{\bff e_h^n}
		\right|
		\right]\\
		&\quad\leq
		C\mathbb E\left[
		\max_{0\leq k\leq j\wedge\nu_{R,S}}\norm{\bff e_h^k}{L^2}
		\left(
		\sum_{n<j\wedge\nu_{R,S}}
		\left(\norm{\bff M_h^{n+1}}{L^2}^2
		+\norm{\bff\rho_h^n-\mathbb E_n[\bff\rho_h^n]}{L^2}^2\right)
		\right)^{1/2}
		\right]\\
		&\quad\leq
		\varepsilon\mathbb E\left[
		\max_{0\leq k\leq j\wedge\nu_{R,S}}\norm{\bff e_h^k}{L^2}^2
		\right]
		+C_\varepsilon\mathbb E\left[
		\sum_{n<j\wedge\nu_{R,S}}
		\left(\norm{\bff M_h^{n+1}}{L^2}^2
		+\norm{\bff\rho_h^n-\mathbb E_n[\bff\rho_h^n]}{L^2}^2\right)
		\right]\\
		&\quad\leq
		\varepsilon\mathbb E\left[
		\max_{0\leq k\leq j\wedge\nu_{R,S}}\norm{\bff e_h^k}{L^2}^2
		\right]
		+C_{R,S,\varepsilon}(h^4+\tau)
		+C_\varepsilon\tau\sum_{n=0}^{j-1}
		\mathbb E\left[
		\mathbf1_{\{n<\nu_{R,S}\}}\norm{\bff e_h^n}{L^2}^2
		\right].
	\end{align*}
	
	For the last term in~\eqref{eq:summed-temporal-error},
	Young's inequality and
	\eqref{eq:normalization-residual-estimate} give
	\begin{align*}
		\mathbb E\left[
		\sum_{n<j\wedge\nu_{R,S}}
		\norm{\mathbb E_n[\bff\rho_h^n]}{L^2}
		\norm{\bff e_h^{n+1}}{L^2}
		\right]
		&\leq
		\mathbb E\left[
		\max_{0\leq k\leq j\wedge\nu_{R,S}}\norm{\bff e_h^k}{L^2}
		\sum_{n<\mu_R}\norm{\mathbb E_n[\bff\rho_h^n]}{L^2}
		\right]\\
		&\leq
		\varepsilon\mathbb E\left[
		\max_{0\leq k\leq j\wedge\nu_{R,S}}\norm{\bff e_h^k}{L^2}^2
		\right]
		+C_\varepsilon\mathbb E\left[
		\left(\sum_{n<\mu_R}\norm{\mathbb E_n[\bff\rho_h^n]}{L^2}\right)^2
		\right]\\
		&\leq
		\varepsilon\mathbb E\left[
		\max_{0\leq k\leq j\wedge\nu_{R,S}}\norm{\bff e_h^k}{L^2}^2
		\right]+C_{R,\varepsilon}\tau.
	\end{align*}
	
	Taking the maximum over $k=0,\ldots,j$ in
	\eqref{eq:summed-temporal-error} for the terminal
	error, and setting $k=j$ for the nonnegative
	gradient sum, we apply the estimates above.
	Choosing $\varepsilon>0$ sufficiently small
	and absorbing the maximal-error terms, we obtain
	\begin{align*}
		&\mathbb E\left[
		\max_{0\leq k\leq j\wedge\nu_{R,S}}\norm{\bff e_h^k}{L^2}^2
		+\sum_{n<j\wedge\nu_{R,S}}\tau\norm{\nabla\bff e_h^{n+1}}{L^2}^2
		\right]
		\leq C_{R,S}(h^4+\tau)
		+C_{R,S}\tau\sum_{n=0}^{j-1}
		\mathbb E\left[
		\max_{0\leq k\leq n\wedge\nu_{R,S}}\norm{\bff e_h^k}{L^2}^2
		\right].
	\end{align*}
	Applying the discrete Gronwall inequality
	and taking $j=N$ proves \eqref{eq:temporal-error}.
	
	Finally, since $\bff e_h^0=0$, we have, pathwise,
	\[
	\sum_{n<\nu_{R,S}}\tau\norm{\nabla\bff e_h^n}{L^2}^2
	\leq\sum_{n<\nu_{R,S}}\tau\norm{\nabla\bff e_h^{n+1}}{L^2}^2.
	\]
	Thus, \eqref{eq:temporal-error} also holds
	with $\nabla \bff e_h^n$ in the gradient sum.
\end{proof}

\subsection{Error estimates}
\label{subsec:large-probability-error}

We first combine the spatial and temporal estimates
up to the stopping index $\nu_{R,S}$.

\begin{proposition}\label{pro:optimal-stopped-error}
	For every $R>1$, $S>0$, and $0<\tau\leq\tau_R$,
	\begin{align}
		\mathbb E\left[
		\max_{0\leq n\leq\nu_{R,S}}
		\norm{\bff u(t_n\wedge\sigma_S^h)-\bff u_h^n}{L^2}^2
		\right]
		&\leq C_{R,S}(h^4+\tau),
		\label{eq:optimal-stopped-L2}\\
		\mathbb E\left[
		\sum_{n<\nu_{R,S}}\tau
		\norm{\nabla(\bff u(t_n)-\bff u_h^n)}{L^2}^2
		\right]
		&\leq C_{R,S}(h^2+\tau),
		\label{eq:optimal-stopped-H1}
	\end{align}
	where $C_{R,S}$ is independent of $h$ and $\tau$.
\end{proposition}

\begin{proof}
	By the definitions of $\bff\eta_h$ and $\bff e_h^n$ in \eqref{eq:ehn-eta-h},
	we have
	\[
	\bff u(t_n\wedge\sigma_S^h)-\bff u_h^n
	=\bff\eta_h(t_n\wedge\sigma_S^h)+\bff e_h^n.
	\]
	Consequently, \eqref{eq:parabolic-projection-L2}
	and \eqref{eq:temporal-error} give
	\begin{align*}
		\mathbb E\left[
		\max_{0\leq n\leq\nu_{R,S}}
		\norm{\bff u(t_n\wedge\sigma_S^h)-\bff u_h^n}{L^2}^2
		\right]
		&\leq
		2\mathbb E\left[
		\sup_{t\in[0,T]}\norm{\bff\eta_h(t)}{L^2}^2
		\right]
		+2\mathbb E\left[
		\max_{0\leq n\leq\nu_{R,S}}\norm{\bff e_h^n}{L^2}^2
		\right]
		\\
		&\leq C_{R,S}(h^4+\tau),
	\end{align*}
	which proves \eqref{eq:optimal-stopped-L2}.
	
	For the $H^1$-estimate, we first transfer
	\eqref{eq:parabolic-projection-H1}
	to the time grid.
	For every $s\in[t_n,t_{n+1}]$, we have
	\begin{align*}
		\norm{\nabla\bff\eta_h(t_n)}{L^2}^2
		&\leq
		3\norm{\nabla\bff\eta_h(s)}{L^2}^2
		+3\norm{\bff u(s)-\bff u(t_n)}{H^1}^2
		+
		3\norm{\bff w_h(s)-\bff w_h(t_n)}{H^1}^2.
	\end{align*}
	Integrating over $[t_n,t_{n+1}]$,
	summing over $n=0,\ldots,N-1$,
	and taking expectations, we obtain
	\begin{align}
		&\mathbb E\left[
		\sum_{n=0}^{N-1}\tau
		\norm{\nabla\bff\eta_h(t_n)}{L^2}^2
		\right]
		\notag\\
		&\quad\leq
		3\mathbb E\left[
		\int_0^T\norm{\nabla\bff\eta_h(s)}{L^2}^2\,\ds
		\right]
		+3\mathbb E\left[
		\sum_{n=0}^{N-1}\int_{t_n}^{t_{n+1}}
		\norm{\bff u(s)-\bff u(t_n)}{H^1}^2\,\ds
		\right]
		\notag\\
		&\qquad+
		3\mathbb E\left[
		\sum_{n=0}^{N-1}\int_{t_n}^{t_{n+1}}
		\norm{\bff w_h(s)-\bff w_h(t_n)}{H^1}^2\,\ds
		\right]
		\leq C(h^2+\tau),
		\label{eq:spatial-grid-H1}
	\end{align}
	where the last inequality follows from
	\eqref{eq:parabolic-projection-H1}
	and \eqref{eq:semidiscrete-time-regularity}
	with $r=1$ and $\theta=T$.
	
	On $\{n<\nu_{R,S}\}$, we have
	$t_n<\sigma_S^h$, and hence
	$\bff u(t_n)-\bff u_h^n
	=\bff\eta_h(t_n)+\bff e_h^n$.
	Therefore, by \eqref{eq:spatial-grid-H1}
	and the left-endpoint version of
	\eqref{eq:temporal-error}, we obtain
	\begin{align*}
		\mathbb E\left[
		\sum_{n<\nu_{R,S}}\tau
		\norm{\nabla(\bff u(t_n)-\bff u_h^n)}{L^2}^2
		\right]
		&\leq
		2\mathbb E\left[
		\sum_{n=0}^{N-1}\tau
		\norm{\nabla\bff\eta_h(t_n)}{L^2}^2
		\right]
		+2\mathbb E\left[
		\sum_{n<\nu_{R,S}}\tau
		\norm{\nabla\bff e_h^n}{L^2}^2
		\right]\\
		&\leq
		C(h^2+\tau)+C_{R,S}(h^4+\tau)
		\leq C_{R,S}(h^2+\tau).
	\end{align*}
	This proves \eqref{eq:optimal-stopped-H1}, thus completing the proof of the proposition.
\end{proof}

We next show that the stopping indices do not occur
before the final time with arbitrarily high probability.
Recall the energy--dissipation stopping index $\mu_R$ from \eqref{eq:mu-R}, the continuous higher-norm stopping time $\sigma_S^h$ from \eqref{eq:continuous-high-stop}, and the combined exit index $\nu_{R,S}$ from
\eqref{eq:combined-exit-index}.
For $R>1$ and $S>0$, define the event
\begin{equation}\label{eq:large-event-definition}
	\Omega_{R,S}^{h,\tau}
	:=\left\{
	\omega\in\Omega:
		\mu_R(\omega)=N,\quad \sigma_S^h(\omega)=T,
		\quad \max_{0\leq n\leq N}
		\norm{A_h\bff u_h^n(\omega)}{L^2}^2\leq S
	\right\}.
\end{equation}
On this event, the discrete energy and accumulated dissipation remain bounded by $R$, the higher-order norms of the exact and semi-discrete solutions remain bounded by $S$, and the numerical $H^2$-norm does not exceed $S$ at any grid point.
Consequently, $\nu_{R,S}=N$ and $\bff u(t_n\wedge\sigma_S^h)=\bff u(t_n)$
for every $n=0,\ldots,N$.

\begin{lemma}\label{lem:large-probability-event}
	For every $\varepsilon\in(0,1)$, there exist
	$R_\varepsilon,S_\varepsilon>1$ and
	$\tau_\varepsilon>0$, independent of $h$,
	such that
	\begin{equation}\label{eq:large-probability-localization}
		\mathbb P\left(
		\Omega_{R_\varepsilon,S_\varepsilon}^{h,\tau}
		\right)\geq1-\varepsilon
	\end{equation}
	for all sufficiently small $h$
	and $0<\tau\leq\tau_\varepsilon$.
\end{lemma}

\begin{proof}
	We estimate the probability of the three
	events in the complement of
	\eqref{eq:large-event-definition}.
	
	First, \eqref{eq:energy-stop-probability} gives,
	for every $r\geq2$,
	\[
	\mathbb P(\mu_R<N)\leq C_rR^{-r}.
	\]
	Next, by Markov's inequality,
	\eqref{eq:exact-H2-moments},
	and \eqref{eq:parabolic-projection-H2},
	we obtain
	\begin{align*}
		\mathbb P(\sigma_S^h<T)
		&\leq
		\mathbb P\left(
		\sup_{t\in[0,T]}
		\left(
		\norm{A\bff u(t)}{L^2}^2
		+\norm{A_h\bff w_h(t)}{L^2}^2
		\right)>S
		\right)\\
		&\leq
		S^{-r}\mathbb E\left[
		\sup_{t\in[0,T]}
		\left(
		\norm{A\bff u(t)}{L^2}^2
		+\norm{A_h\bff w_h(t)}{L^2}^2
		\right)^r
		\right]
		\leq C_rS^{-r}.
	\end{align*}
	Finally, Proposition~\ref{pro:discrete-H2}
	and Markov's inequality yield, for
	$0<\tau\leq\tau_R$,
	\begin{align*}
		\mathbb P\left(
		\max_{0\leq n\leq\mu_R}
		\norm{A_h\bff u_h^n}{L^2}^2>S
		\right)
		\leq
		S^{-r}\mathbb E\left[
		\max_{0\leq n\leq\mu_R}
		\norm{A_h\bff u_h^n}{L^2}^{2r}
		\right]
		\leq C_{R,r}S^{-r}.
	\end{align*}
	In particular, this estimate includes
	the numerical solution at the stopping index
	$n=\mu_R$.
	
	On $\{\mu_R=N\}$, the maximum in the last
	probability runs over the entire time grid.
	Hence, combining the three estimates,
	we obtain
	\begin{align}
		\mathbb P\left(
		(\Omega_{R,S}^{h,\tau})^{\mathrm c}
		\right)
		&\leq
		\mathbb P(\mu_R<N)
		+\mathbb P(\sigma_S^h<T)
		+\mathbb P\left(
		\max_{0\leq n\leq\mu_R}
		\norm{A_h\bff u_h^n}{L^2}^2>S
		\right)
		\notag\\
		&\leq C_rR^{-r}+C_{R,r}S^{-r},
		\label{eq:large-event-tail}
	\end{align}
	where $C_{R,r}$ also absorbs the constant
	in the continuous stopping-time estimate.
	
	Choose $R=R_\varepsilon>1$ so that
	$C_rR_\varepsilon^{-r}\leq\varepsilon/2$.
	With this choice fixed, take
	$S=S_\varepsilon>1$ sufficiently large that
	$C_{R_\varepsilon,r}S_\varepsilon^{-r}
	\leq\varepsilon/2$.
	Finally, choose
	$0<\tau_\varepsilon\leq\tau_{R_\varepsilon}$.
	By \eqref{eq:large-event-tail}, we obtain
	\[
	\mathbb P\left(
	\Omega_{R_\varepsilon,S_\varepsilon}^{h,\tau}
	\right)
	\geq1-\varepsilon
	\]
	for all $0<\tau\leq\tau_\varepsilon$
	and sufficiently small $h$ satisfying
	the uniform initial-data bounds in
	Section~\ref{sec:scheme}.
	This proves \eqref{eq:large-probability-localization}.
\end{proof}

We are now in a position to state the main theorem.

\begin{theorem}[Error estimates on events of large probability]
\label{theorem:large-probability-optimal-error}
Suppose assumptions \eqref{ass:domain}--\eqref{ass:noise} hold. For
every $\varepsilon\in(0,1)$, there exist events
$\Omega_\varepsilon^{h,\tau}\in\mathcal F_T$ and a constant
$C_\varepsilon$, independent of $h$ and $\tau$, such that
$\mathbb P(\Omega_\varepsilon^{h,\tau})\geq1-\varepsilon$ for all
sufficiently small $h$ and $\tau$, and
\begin{align}
 \mathbb E\left[\mathbf1_{\Omega_\varepsilon^{h,\tau}}
 \max_{0\leq n\leq N}\norm{\bff u(t_n)-\bff u_h^n}{L^2}^2\right]
 &\leq C_\varepsilon(h^4+\tau),
 \label{eq:large-probability-optimal-L2}\\
 \mathbb E\left[\mathbf1_{\Omega_\varepsilon^{h,\tau}}\,
 \tau\sum_{n=0}^{N-1}
       \norm{\nabla(\bff u(t_n)-\bff u_h^n)}{L^2}^2\right]
 &\leq C_\varepsilon(h^2+\tau).
 \label{eq:large-probability-optimal-H1}
\end{align}
\end{theorem}

\begin{proof}
Choose $R_\varepsilon,S_\varepsilon$ as in
Lemma~\ref{lem:large-probability-event} and set
$\Omega_\varepsilon^{h,\tau}
 =\Omega_{R_\varepsilon,S_\varepsilon}^{h,\tau}$.
On this event $\sigma_{S_\varepsilon}^h=T$ and
$\nu_{R_\varepsilon,S_\varepsilon}=N$. Thus, pathwise,
\begin{align*}
 \mathbf1_{\Omega_\varepsilon^{h,\tau}}
       \max_{0\leq n\leq N}\norm{\bff u(t_n)-\bff u_h^n}{L^2}^2
 &\leq\max_{0\leq n\leq\nu_{R_\varepsilon,S_\varepsilon}}
       \norm{\bff u(t_n\wedge\sigma_{S_\varepsilon}^h)
                                      -\bff u_h^n}{L^2}^2,\\
 \mathbf1_{\Omega_\varepsilon^{h,\tau}}
       \tau\sum_{n=0}^{N-1}
                    \norm{\nabla(\bff u(t_n)-\bff u_h^n)}{L^2}^2
 &\leq\sum_{n<\nu_{R_\varepsilon,S_\varepsilon}}\tau
                    \norm{\nabla(\bff u(t_n)-\bff u_h^n)}{L^2}^2.
\end{align*}
Take expectations and apply \eqref{eq:optimal-stopped-L2} and
\eqref{eq:optimal-stopped-H1}, respectively. This proves both
assertions.
\end{proof}


\begin{corollary}[Convergence rates in probability]
\label{cor:optimal-convergence-in-probability}
For every $\delta\in(0,1)$, there exists $K_\delta>0$, independent of $h$
and $\tau$, such that, for all sufficiently small $h$ and $\tau$,
\begin{align}
 \mathbb P\left[
 \max_{0\leq n\leq N}\norm{\bff u(t_n)-\bff u_h^n}{L^2}
       >K_\delta(h^2+\tau^{1/2})\right]
       &\leq\delta,
 \label{eq:optimal-L2-rate-probability}\\
 \mathbb P\left[
 \Biggl(\tau\sum_{n=0}^{N-1}
       \norm{\nabla(\bff u(t_n)-\bff u_h^n)}{L^2}^2\Biggr)^{1/2}
       >K_\delta(h+\tau^{1/2})\right]
       &\leq\delta.
 \label{eq:optimal-H1-rate-probability}
\end{align}
\end{corollary}
\begin{proof}
Apply Theorem~\ref{theorem:large-probability-optimal-error} with $\varepsilon=\delta/2$. Markov's inequality then gives, for every $K>0$,
\begin{align*}
 &\mathbb P\left[
 \max_{0\leq n\leq N}\norm{\bff u(t_n)-\bff u_h^n}{L^2}
                     >K(h^2+\sqrt\tau)\right]
\\
 &\quad\leq\mathbb P\bigl[(\Omega_{\delta/2}^{h,\tau})^{\complement} \bigr]
       +
       \frac{\mathbb E\left[\mathbf1_{\Omega_{\delta/2}^{h,\tau}}
           \, \max_{0\leq n\leq N}\norm{\bff u(t_n)-\bff u_h^n}{L^2}^2\right]}
                    {K^2(h^2+\sqrt\tau)^2}\\
 &\quad\leq\frac\delta2+\frac{C_{\delta/2}(h^4+\tau)}
                                      {K^2(h^2+\sqrt\tau)^2}
 \leq\frac\delta2+\frac{C_{\delta/2}}{K^2}.
\end{align*}
For the integrated gradient error, the same calculation with
\eqref{eq:large-probability-optimal-H1} gives the same final bound,
since $(h+\sqrt\tau)^2\geq h^2+\tau$. Then, choose $K_\delta$ so that
$C_{\delta/2}/K_\delta^2\leq\delta/2$. This proves both assertions.
\end{proof}

In the absence of stochastic forcing, the preceding
estimates yield the following unconditional error bounds.

\begin{theorem}[Deterministic error estimates]
	\label{theorem:deterministic-error}
	If $\bff g=0$, then, for all sufficiently small
	$h$ and $\tau$, chosen independently,
	\begin{align}
		\max_{0\leq n\leq N}
		\norm{\bff u(t_n)-\bff u_h^n}{L^2}
		&\leq C(h^2+\tau),
		\label{eq:deterministic-optimal-error-L2}\\
		\left(\tau\sum_{n=0}^{N-1}
		\norm{\nabla(\bff u(t_n)-\bff u_h^n)}{L^2}^2\right)^{1/2}
		&\leq C(h+\tau).
		\label{eq:deterministic-optimal-error-H1}
	\end{align}
	The constant $C$ is independent of $h$ and $\tau$.
\end{theorem}

\begin{proof}
	Since $\bff g=0$, the deterministic energy identity (see Remark~\ref{rem:deterministic-energy}) gives
	\[
	\max_{0\leq n\leq N}\mathcal E(\bff u_h^n)
	+\sum_{n=0}^{N-1}\mathcal D_h^n
	\leq 2\mathcal E(\bff u_h^0).
	\]
	Choosing $R>1+2\sup_h\mathcal E(\bff u_h^0)$,
	we have $\mu_R=N$ by \eqref{eq:mu-R}.
	Moreover, the deterministic bounds in
	\eqref{eq:exact-H2-moments},
	\eqref{eq:parabolic-projection-H2},
	and \eqref{eq:discrete-H2-moments}
	allow us to choose $S>1$, independently of
	$h$ and $\tau\leq\tau_R$, such that
	\[
	\sigma_S^h=T,\qquad
	\max_{0\leq n\leq N}
	\norm{A_h\bff u_h^n}{L^2}^2\leq S.
	\]
	Here, the moment estimates give deterministic bounds because the initial data and all solutions are deterministic.
	Consequently, $\nu_{R,S}=N$.
	
	Since $\bff g=0$, the deterministic improvements in
	\eqref{eq:normalization-residual-estimate} and \eqref{eq:temporal-consistency-defect} give
	\[
	\left(\sum_{n=0}^{N-1}
	\norm{\bff\rho_h^n}{L^2}\right)^2
	+\sum_{n=0}^{N-1}\tau^{-1}
	\norm{\bff d_h^n}{-1,h}^2
	\leq C_{R,S}\tau^2,
	\]
	where $\bff\rho_h^n$ is the normalization residual
	from Lemma~\ref{lem:normalization-residual} and the temporal consistency defect $\bff d_h^n$ is given by \eqref{eq:temporal-defect-formula}.
	Thus, by \eqref{eq:summed-temporal-error},
	\eqref{eq:stopped-drift-difference}, and \eqref{eq:parabolic-projection-L2},
	we obtain, for $k=1,\ldots,N$,
	\begin{align*}
		\bnorm{\bff e_h^k}{L^2}^2
		+\sum_{n=0}^{k-1}\tau
		\norm{\nabla\bff e_h^{n+1}}{L^2}^2
		&\leq
		C_{R,S}(h^4+\tau^2)
		+C_{R,S}\tau\sum_{n=0}^{k-1}
		\norm{\bff e_h^n}{L^2}^2
		+2\sum_{n=0}^{k-1}
		\norm{\bff\rho_h^n}{L^2}
		\norm{\bff e_h^{n+1}}{L^2}
		\\
		&\leq
		C_{R,S}(h^4+\tau^2)
		+C_{R,S}\tau\sum_{n=0}^{k-1}
		\norm{\bff e_h^n}{L^2}^2
		+
		\varepsilon\max_{0\leq j\leq k}
		\bnorm{\bff e_h^j}{L^2}^2
		+C_{R,S,\varepsilon}\tau^2,
	\end{align*}
	 for every $\varepsilon>0$, where in the last step we applied Young's inequality.
	Taking the maximum over the terminal errors,
	choosing $\varepsilon$ sufficiently small,
	and applying the discrete Gronwall inequality,
	we conclude that
	\begin{equation}\label{eq:deterministic-temporal-error}
		\max_{0\leq n\leq N}\norm{\bff e_h^n}{L^2}^2
		+\tau\sum_{n=0}^{N-1}
		\norm{\nabla\bff e_h^n}{L^2}^2
		\leq C_{R,S}(h^4+\tau^2),
	\end{equation}
	where we also used $\bff e_h^0=0$
	to replace the right-endpoint gradient sum
	by the left-endpoint sum.
	
	Furthermore, the deterministic improvement in
	\eqref{eq:semidiscrete-time-regularity}
	and the spatial estimate \eqref{eq:parabolic-projection-H1}
	improve \eqref{eq:spatial-grid-H1} to
	\[
	\tau\sum_{n=0}^{N-1}
	\norm{\nabla\bff\eta_h(t_n)}{L^2}^2
	\leq C(h^2+\tau^2).
	\]
	Combining this with
	\eqref{eq:deterministic-temporal-error}
	and \eqref{eq:parabolic-projection-L2},
	while recalling
	$\bff u(t_n)-\bff u_h^n
	=\bff\eta_h(t_n)+\bff e_h^n$,
	we obtain the required estimates.
\end{proof}


\section{Numerical experiments}
\label{sec:numerics}

\subsection{Verification of convergence rates}
\label{subsec:numerical-convergence}

We consider a three-component system on $\mathcal O=(0,1)^2$ with
$T=0.1$, $(\mu_1,\mu_2,\mu_3)=(0,2,4)$, and
$(\beta_{12},\beta_{13},\beta_{23})=(3,1,2)$.
The potentials and noise profiles are given by
\begin{align*}
	(V_1,V_2,V_3)&= \bigl(1+x^2,\,2+y^2,\,1+(x-y)^2\bigr),\\
	(g_1,g_2,g_3)&= \sigma\bigl(\sin(2\pi x),\,\cos(2\pi y),\,\sin(2\pi(x+y))\bigr),
\end{align*}
where $\sigma=0$ in the deterministic case and $\sigma=5$ in the
stochastic case. The initial data are given by
$u_{i,0}=\widetilde u_{i,0}/\norm{\widetilde u_{i,0}}{L^2}$
for $i=1,2,3$, where
\[
\widetilde{\bff u}_0(x,y)
=\sin(\pi x)\sin(\pi y)
\begin{pmatrix}
	1+0.3\cos(\pi x)\\
	1+0.3\cos(\pi y)\\
	1+0.3\sin(2\pi x)
\end{pmatrix}.
\]
We construct uniform triangulations by dividing each square of an
$N\times N$ Cartesian grid along the same diagonal, so that
$h=\sqrt{2}/N$, and set $\tau=T/N_t$.
The initial approximations are the componentwise normalized Ritz
projections of $\bff u_0$, and the nonlinear stages are solved by
Newton's method on the affine constraint space.

To assess spatial convergence, we fix $N_t=32$, take $N=4,8,16,32$,
and use a reference mesh with $N_{\mathrm{ref}}=128$.
For temporal convergence, we fix $N=16$, take $N_t=2^k$,
$k=5,\ldots,11$, and use $N_{t,\mathrm{ref}}=2^{14}$.
Denoting the corresponding reference solution by
$\bff u_{\mathrm{ref}}$, we compute the errors
\begin{align*}
	e_{L^2}&\coloneq
	\left(\frac1R\sum_{r=1}^R\max_{0\leq n\leq N_t}
	\norm{\bff u_{\mathrm{ref}}^{(r)}(t_n)-\bff u_h^{n,(r)}}{L^2}^2\right)^{1/2},\\
	e_{H^1}&\coloneq
	\left(\frac1R\sum_{r=1}^R\sum_{n=0}^{N_t-1}
	\tau\norm{\nabla(\bff u_{\mathrm{ref}}^{(r)}(t_n)-\bff u_h^{n,(r)})}{L^2}^2\right)^{1/2}.
\end{align*}
In the stochastic case, the expectations of the squared errors are
approximated by Monte Carlo averages over $R=32$ independent
realizations, with the numerical and reference solutions driven by
the same Wiener paths. Coarse Wiener increments are obtained by
summing the corresponding fine-grid increments.
In the deterministic case, we set $R=1$.

\begin{figure}[ht]
	\centering
	\begin{tikzpicture}
		\definecolor{convblue}{RGB}{31,119,180}
		\definecolor{convorange}{RGB}{255,127,14}
		\begin{groupplot}[
			group style={group size=2 by 1,horizontal sep=2cm},
			width=0.46\textwidth,height=0.36\textwidth,
			xmode=log,ymode=log,
			xlabel={$N$},
			xtick={4,8,16,32},
			xticklabels={4,8,16,32},
			xticklabel style={font=\scriptsize},
			tick label style={font=\small},label style={font=\small},
			grid=major,major grid style={gray!20},
			enlarge x limits=0.08,enlarge y limits=0.13,
			legend style={column sep=5pt,at={(0.5,1.02)},anchor=south,legend columns=2,
				font=\scriptsize,draw=none,fill=none,legend cell align=left},
			every axis plot/.append style={line width=0.9pt,mark size=2pt},
			]
			\nextgroupplot[ylabel={$e_{L^2}$}]
			\addplot[convblue,mark=*] coordinates {
				(4,0.161860229716) (8,0.0414294473481) (16,0.0105273669469) (32,0.00256233586532)
			};
			\addlegendentry{Deterministic}
			\addplot[convorange,mark=square*] coordinates {
				(4,0.442755404047) (8,0.107268243572) (16,0.0260509607348) (32,0.00629687521877)
			};
			\addlegendentry{Stochastic}
			\addplot[black,densely dotted,no marks,line width=0.35pt] coordinates {(4,0.0728371033724) (32,0.00113807974019)};
			\addlegendentry{Order $2$}
			\nextgroupplot[ylabel={$e_{H^1}$}]
			\addplot[convblue,mark=*] coordinates {
				(4,1.02969373319) (8,0.502856711991) (16,0.248601170709) (32,0.121133794684)
			};
			\addlegendentry{Deterministic}
			\addplot[convorange,mark=square*] coordinates {
				(4,1.53997651223) (8,0.831091985512) (16,0.407678269186) (32,0.197400310933)
			};
			\addlegendentry{Stochastic}
			\addplot[black,densely dotted,no marks,line width=0.35pt] coordinates {(4,0.463362179936) (32,0.057920272492)};
			\addlegendentry{Order $1$}
		\end{groupplot}
	\end{tikzpicture}
	\par\medskip
	\begin{tikzpicture}
		\definecolor{convblue}{RGB}{31,119,180}
		\definecolor{convorange}{RGB}{255,127,14}
		\begin{groupplot}[
			group style={group size=2 by 1,horizontal sep=2cm},
			width=0.46\textwidth,height=0.36\textwidth,
			xmode=log,ymode=log,
			xlabel={$1/\tau$},
			xtick={320,1280,5120,20480},
			xticklabels={320,1280,5120,20480},
			xticklabel style={font=\scriptsize},
			tick label style={font=\small},label style={font=\small},
			grid=major,major grid style={gray!20},
			enlarge x limits=0.08,enlarge y limits=0.13,
			legend style={column sep=5pt,at={(0.5,1.02)},anchor=south,legend columns=2,
				font=\scriptsize,draw=none,fill=none,legend cell align=left},
			every axis plot/.append style={line width=0.9pt,mark size=2pt},
			]
			\nextgroupplot[ylabel={$e_{L^2}$}]
			\addplot[convblue,mark=*] coordinates {
				(320,0.015799699555) (640,0.00823349901741) (1280,0.00419604147656) (2560,0.0021066814296) (5120,0.00104304389227) (10240,0.000506285967937) (20480,0.000236641342931)
			};
			\addlegendentry{Deterministic}
			\addplot[convorange,mark=square*] coordinates {
				(320,0.182742256268) (640,0.112453622438) (1280,0.070206800665) (2560,0.0518022886716) (5120,0.0345147630218) (10240,0.0209439773838) (20480,0.0146108094635)
			};
			\addlegendentry{Stochastic}
			\addplot[black,densely dotted,no marks,line width=0.35pt] coordinates {(320,0.00710986479973) (20480,0.000111091637496)};
			\addlegendentry{Order $1$}
			\addplot[gray!85!black,dashed,no marks,line width=0.35pt] coordinates {(320,0.0639597896938) (20480,0.00799497371172)};
			\addlegendentry{Order $1/2$}
			\nextgroupplot[ylabel={$e_{H^1}$}]
			\addplot[convblue,mark=*] coordinates {
				(320,0.0307680552684) (640,0.0159504748163) (1280,0.00810884527276) (2560,0.0040661641864) (5120,0.00201198649886) (10240,0.000976309634491) (20480,0.000456265531211)
			};
			\addlegendentry{Deterministic}
			\addplot[convorange,mark=square*] coordinates {
				(320,0.38459341005) (640,0.223828628211) (1280,0.129543415861) (2560,0.0808966029254) (5120,0.0513730795247) (10240,0.0322738067186) (20480,0.0212173954375)
			};
			\addlegendentry{Stochastic}
			\addplot[black,densely dotted,no marks,line width=0.35pt] coordinates {(320,0.0138456248708) (20480,0.000216337888606)};
			\addlegendentry{Order $1$}
			\addplot[gray!85!black,dashed,no marks,line width=0.35pt] coordinates {(320,0.134607693518) (20480,0.0168259616897)};
			\addlegendentry{Order $1/2$}
		\end{groupplot}
	\end{tikzpicture}
	\caption{Spatial (top) and temporal (bottom) convergence in the
		deterministic and stochastic cases. The reference lines indicate
		the theoretical convergence orders.}
	\label{fig:numerical-convergence}
\end{figure}
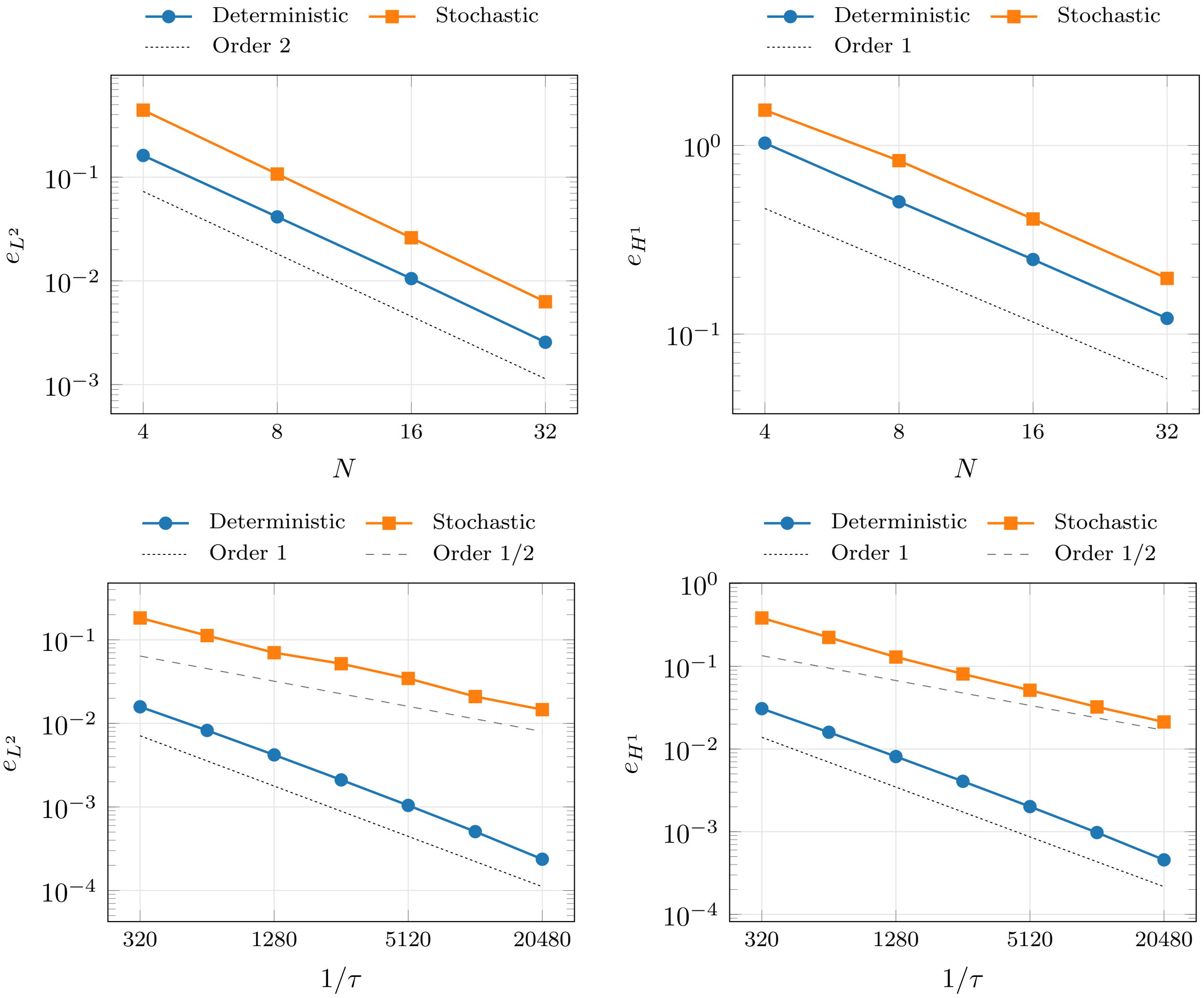

The results in Figure~\ref{fig:numerical-convergence} are consistent
with the theoretical convergence orders given in Theorems~\ref{theorem:large-probability-optimal-error} and \ref{theorem:deterministic-error}.
In all experiments, the componentwise $L^2$ constraints are
preserved to machine precision.

\subsection{Structure preservation for multicomponent Bose--Einstein condensates}
\label{subsec:numerical-bec}

Motivated by the study of multicomponent Bose--Einstein condensates
in~\cite{Bao04,ChaLinLinLin04}, we consider $\mathcal O=(-4,4)^2$,
$V_1(x,y)=V_2(x,y)=x^2+y^2$, $\mu_1=\mu_2=50$, and
$\beta_{12}=\beta_{21}=\beta$. The initial data are given by
$u_{i,0}=\widetilde u_{i,0}/\norm{\widetilde u_{i,0}}{L^2}$, $i=1,2$, where
\[
\widetilde{\bff u}_0(x,y)=\cos(\pi x/8)\cos(\pi y/8)
\begin{pmatrix}
	\exp(-((x-0.2)^2+y^2)/2)\\
	\exp(-((x+0.2)^2+y^2)/2)
\end{pmatrix}.
\]
We use the same triangulation and initialization procedure as in the
preceding experiment, with $h=8\sqrt{2}/N$.

\begin{figure}[ht]
	\centering
	\includegraphics[width=0.88\textwidth]{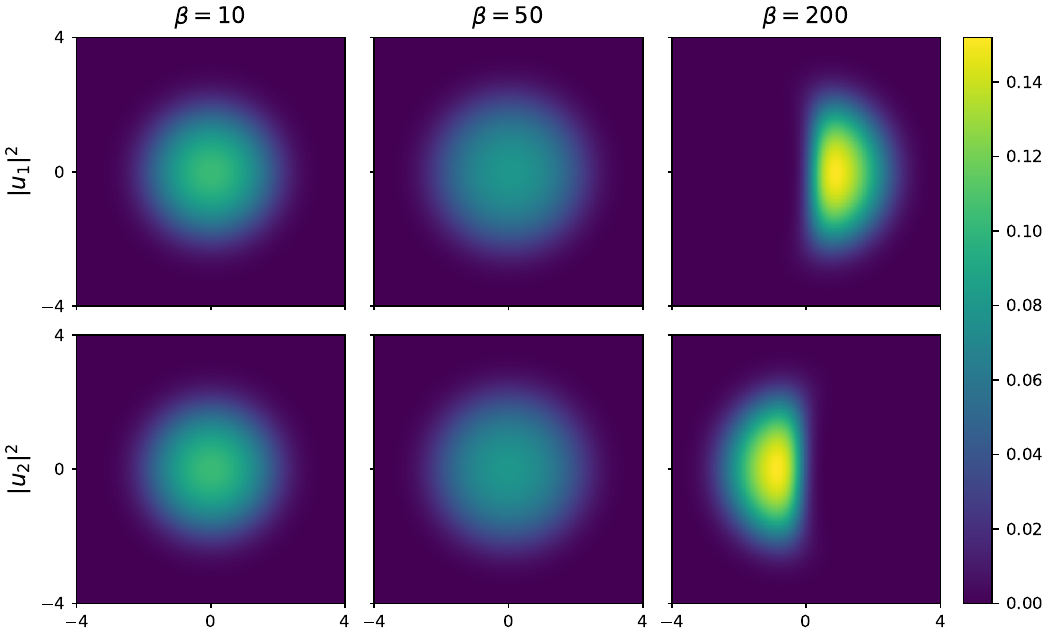}
	\caption{Component densities $\bigl|u_{i,h}^{N_t}\bigr|^2$ at $T=8$ for different competition coefficients, computed with $N=64$ and $\tau=0.05$.}
	\label{fig:bec-density}
\end{figure}

We first consider the deterministic problem with $T=8$, $N=64$,
$\tau=0.05$, and $\beta\in\{10,50,200\}$. To quantify segregation,
we compute the normalized density overlap
\[
S(\bff u)\coloneq
\frac{\norm{u_1u_2}{L^2}^2}{\norm{u_1}{L^4}^2\norm{u_2}{L^4}^2}.
\]
Figure~\ref{fig:bec-density} shows the final component densities,
with $S(\bff u_h^{N_t})=1.000$, $0.9998$, and $0.0305$, respectively.
The components thus become strongly segregated for $\beta=200$.
Refining the mesh to $N=128$ yields nearly identical overlaps.

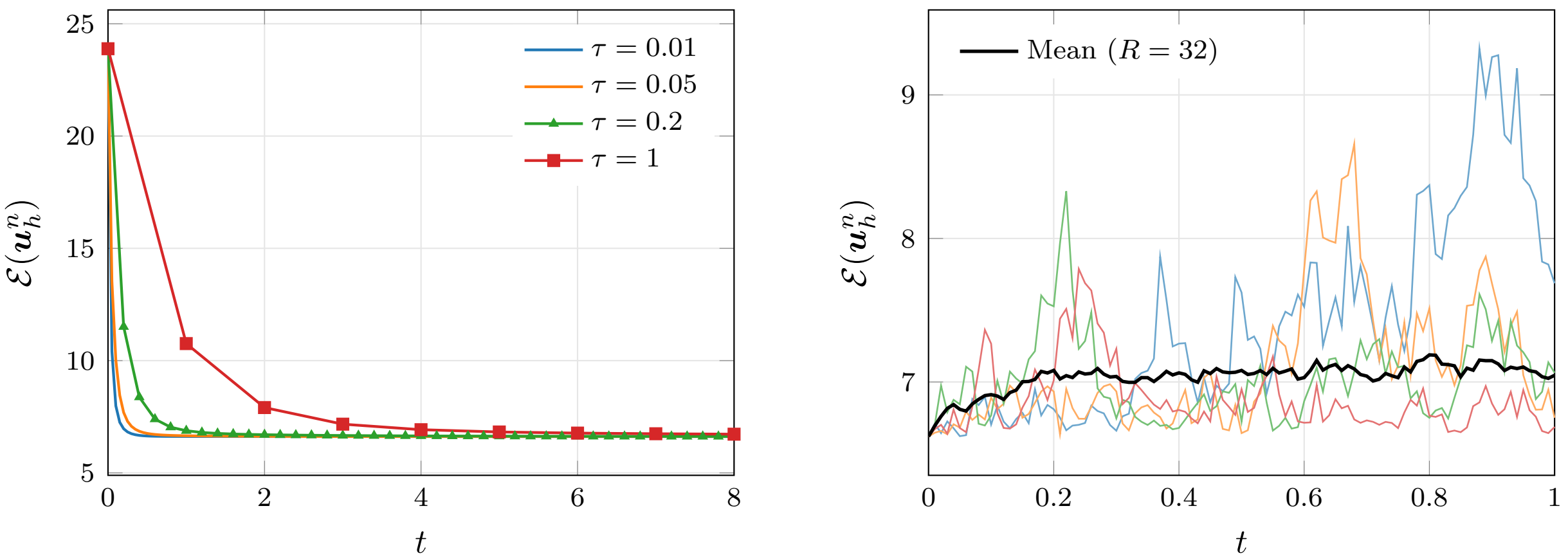
\begin{figure}[ht]
	\centering
	\begin{tikzpicture}
		\definecolor{convblue}{RGB}{31,119,180}
		\definecolor{convorange}{RGB}{255,127,14}
		\definecolor{convgreen}{RGB}{44,160,44}
		\definecolor{convred}{RGB}{214,39,40}
		\begin{groupplot}[
			group style={group size=2 by 1,horizontal sep=2cm},
			width=0.39\textwidth,height=0.29\textwidth,
			scale only axis,
			xlabel={$t$},ylabel={$\mathcal E(\bff u_h^n)$},
			tick label style={font=\scriptsize},label style={font=\small},
			grid=major,major grid style={gray!20},
			legend style={font=\scriptsize,draw=none,fill=white,legend cell align=left},
			every axis plot/.append style={line width=0.8pt},
			]
			\nextgroupplot[xmin=0,xmax=8,legend pos=north east]
			\addplot[convblue,no marks] table[x=t,y=E,col sep=comma]{bec_det_dt0.01.csv};
			\addlegendentry{$\tau=0.01$}
			\addplot[convorange,no marks] table[x=t,y=E,col sep=comma]{bec_det_dt0.05.csv};
			\addlegendentry{$\tau=0.05$}
			\addplot[convgreen,mark=triangle*,mark size=1pt] table[x=t,y=E,col sep=comma]{bec_det_dt0.2.csv};
			\addlegendentry{$\tau=0.2$}
			\addplot[convred,mark=square*,mark size=1.5pt] table[x=t,y=E,col sep=comma]{bec_det_dt1.csv};
			\addlegendentry{$\tau=1$}
			\nextgroupplot[xmin=0,xmax=1,legend pos=north west]
			\addplot[convblue!65,no marks,forget plot,line width=0.5pt] table[x=t,y=path1,col sep=comma]{bec_stochastic_energy.csv};
			\addplot[convorange!65,no marks,forget plot,line width=0.5pt] table[x=t,y=path2,col sep=comma]{bec_stochastic_energy.csv};
			\addplot[convgreen!65,no marks,forget plot,line width=0.5pt] table[x=t,y=path3,col sep=comma]{bec_stochastic_energy.csv};
			\addplot[convred!65,no marks,forget plot,line width=0.5pt] table[x=t,y=path4,col sep=comma]{bec_stochastic_energy.csv};
			\addplot[black,no marks,line width=1pt] table[x=t,y=mean,col sep=comma]{bec_stochastic_energy.csv};
			\addlegendentry{Mean ($R=32$)}
		\end{groupplot}
	\end{tikzpicture}
	\caption{Energy evolution for different time-step sizes in the
		deterministic case (left) and under stochastic forcing with
		$\tau=0.01$, starting from the deterministically relaxed
		configuration (right).}
	\label{fig:bec-energy}
\end{figure}

For $\beta=200$, we repeat the computation with
$\tau\in\{0.01,0.05,0.2,1\}$. The energy decreases for all time-step
sizes; see Figure~\ref{fig:bec-energy} (left). Even for $\tau=1$,
the deterministic energy identity is satisfied to numerical precision.
The nonlinear stages require at most five Newton corrections.

Next, we consider the stochastic problem with $\beta=200$, taking
as initial data the deterministically relaxed configuration obtained
at $t=8$ with $\tau=0.05$. Starting from this configuration, we simulate
the stochastic flow over a new time interval $[0,1]$ with $\tau=0.01$
and noise profiles $(g_1(x,y),g_2(x,y))=(x,y)$.
Figure~\ref{fig:bec-energy} (right) shows four sample energy trajectories
and the Monte Carlo mean over $R=32$ independent realizations.
In contrast to the deterministic case, the energy fluctuates under
stochastic forcing.

\subsection{Spectral partitioning and segregation dynamics}
\label{subsec:numerical-partition}

Motivated by the spectral partition problem and its diffuse-interface
relaxation~\cite{BouBucOud09,CafLin09,CafLin07,DuLin09,DuZha11},
we take $V_i=\mu_i=g_i=0$ and $\beta_{ij}=\beta$ for $i\ne j$.
In particular, each deterministic stage requires only a linear solve
and normalization. We consider a unit square ($m=4$), a convex
pentagon with vertices $(0,0)$, $(1,0)$, $(1.18,0.51)$, $(0.68,1.05)$,
$(-0.13,0.72)$, and an L-shaped domain $(0,1)^2 \setminus [1/2,1]^2$
(both with $m=5$). The latter lies outside the convex-domain assumption
of our error analysis.
The initial components are the $L^2$-normalizations of
\[
\widetilde u_{i,0}(\bff x)=b(\bff x)\exp\bigl(-|\bff x-c_i|^2/0.11^2\bigr),
\]
where $b$ is the product of the signed distances to the lines
containing the boundary edges on the convex domains. On the L-shaped
domain, we set
$b(x,y)=\sin(\pi x)\sin(\pi y)\bigl(f(1/2-x)+f(1/2-y)\bigr)$, where
$f(s)=\exp(-0.035/s)$ for $s>0$ and $f(s)=0$ otherwise.
We use componentwise normalized Ritz initial approximations,
$\tau=0.002$, and $T=0.4$.

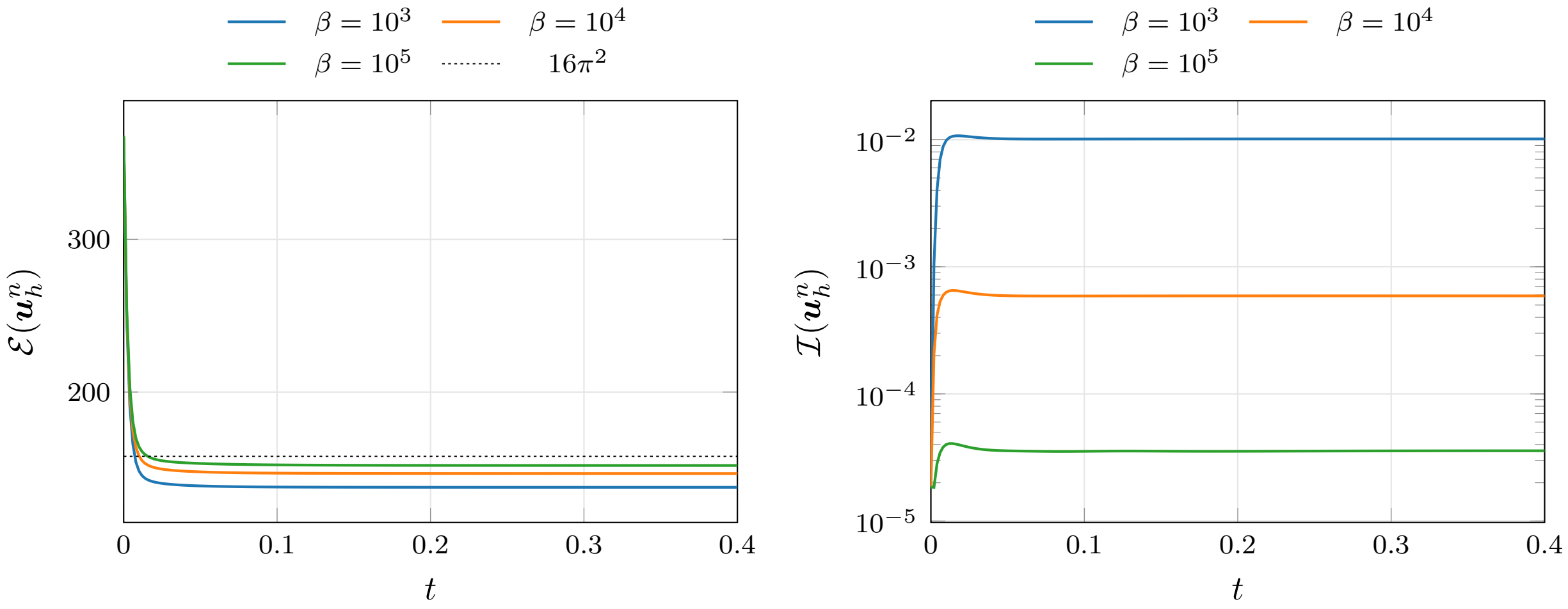
\begin{figure}[ht]
	\centering
	\begin{tikzpicture}
  \definecolor{partblue}{RGB}{31,119,180}
  \definecolor{partorange}{RGB}{255,127,14}
  \definecolor{partgreen}{RGB}{44,160,44}
  \begin{groupplot}[
    group style={group size=2 by 1,horizontal sep=2cm},
    width=0.48\textwidth,height=0.36\textwidth,
    xlabel={$t$},xmin=0,xmax=0.4,
    tick label style={font=\scriptsize},label style={font=\small},
    grid=major,major grid style={gray!20},
    legend style={at={(0.5,1.02)},anchor=south,legend columns=2,
      column sep=6pt,font=\scriptsize,draw=none,fill=none},
    every axis plot/.append style={line width=0.8pt,no marks},
    ]
    \nextgroupplot[ylabel={$\mathcal E(\bff u_h^n)$}]
    \addplot[partblue] table[x=time,y=E1000,col sep=comma]{partition_square_history.csv};
    \addlegendentry{$\beta=10^3$}
    \addplot[partorange] table[x=time,y=E10000,col sep=comma]{partition_square_history.csv};
    \addlegendentry{$\beta=10^4$}
    \addplot[partgreen] table[x=time,y=E100000,col sep=comma]{partition_square_history.csv};
    \addlegendentry{$\beta=10^5$}
    \addplot[black,densely dotted,line width=0.35pt,domain=0:0.4,samples=2]{16*pi^2};
    \addlegendentry{$16\pi^2$}
    \nextgroupplot[ylabel={$\mathcal I(\bff u_h^n)$},ymode=log]
    \addplot[partblue] table[x=time,y=I1000,col sep=comma]{partition_square_history.csv};
    \addlegendentry{$\beta=10^3$}
    \addplot[partorange] table[x=time,y=I10000,col sep=comma]{partition_square_history.csv};
    \addlegendentry{$\beta=10^4$}
    \addplot[partgreen] table[x=time,y=I100000,col sep=comma]{partition_square_history.csv};
    \addlegendentry{$\beta=10^5$}
  \end{groupplot}
\end{tikzpicture}
	\caption{Evolution of energy (left) and overlap (right) on the unit
		square for different $\beta$. The dotted line is
		the comparison energy of the four-square partition.}
	\label{fig:partition-energy}
\end{figure}

On the square, we take $N=64$ and $\beta\in\{10^3,10^4,10^5\}$.
To quantify segregation, we compute the overlap
$\mathcal I(\bff u)\coloneq\sum_{i<j}\norm{u_i u_j}{L^2}^2$.
Figure~\ref{fig:partition-energy} shows the energy and overlap during
the evolution. Increasing $\beta$ reduces the final overlap from
$1.01\times10^{-2}$ to $3.57\times10^{-5}$, while the final energies
approach the comparison value $16\pi^2$, corresponding to one half of
the sum of the first Dirichlet eigenvalues on four equal squares.

\begin{figure}[ht]
	\centering
	\includegraphics[width=0.97\textwidth]{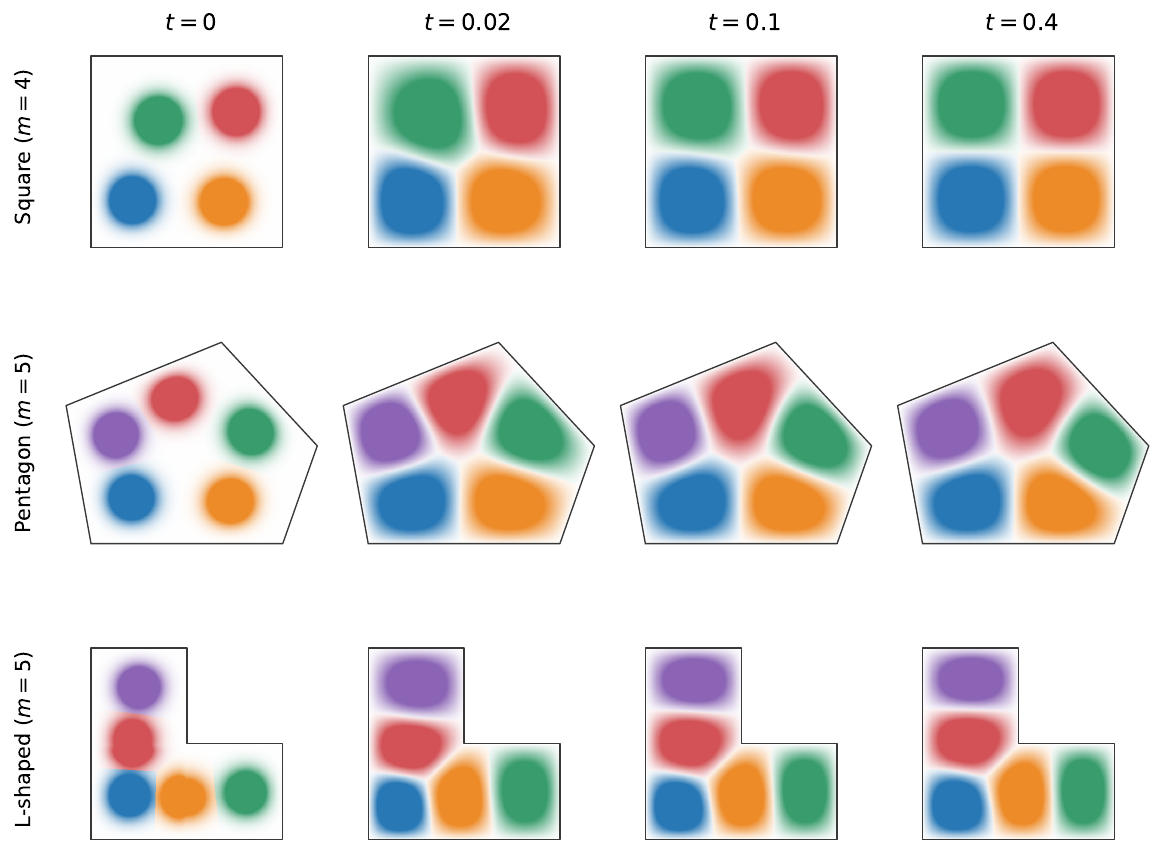}
	\caption{Evolution of the components for $\beta=10^5$ on the square,
		pentagon, and L-shaped domain. The hue identifies the dominant
		component, $\arg\max_i|u_{i,h}^n|^2$, and the color intensity is
		$\min\bigl\{1,(|\mathcal O|\sum_i|u_{i,h}^n|^2/m)^{1/2} \bigr\}$.}
	\label{fig:partition-evolution}
\end{figure}

Figure~\ref{fig:partition-evolution} illustrates the transient dynamics
on all three domains for $\beta=10^5$, with mesh sizes
$h=\sqrt{2}/128$, $1/64$, and $\sqrt{2}/128$ for the square, pentagon,
and L-shaped domain, respectively.
The initial components expand and the interfaces rearrange
towards distinct partition configurations, which remain nearly unchanged
upon mesh refinement. These configurations are obtained for a large but finite
penalty parameter $\beta$, and we do not assert global optimality.

\subsection{Intermittent diffusion for competing partition configurations}
\label{subsec:asymmetric-exploration}

Inspired by stochastic diffusion methods for global optimization~%
\cite{AluParZir85,ChoYanZho13,YuaGuLaiWen19}, we employ the proposed
scheme to explore the non-convex energy landscape and compute
lower-energy partition configurations by alternating stochastic
exploration with deterministic relaxation. We take $m=3$, $V_i=\mu_i=0$,
and $\beta_{ij}=\beta=2000$ for $i\ne j$ on a quadrilateral and a pentagon
with vertices
\begin{align*}
	\mathcal O_Q:\quad &(0,0),\ (1.025,0.01),\ (1.04,1.015),\ (-0.012,0.99),\\
	\mathcal O_P:\quad &(0,0),\ (1.025,0.012),\ (1.045125,0.887),\ (0.919875,1.0105),\ (0.023,1),
\end{align*}
respectively. We take $h\simeq0.06$ and use initial profiles as in the
preceding experiment.
Deterministic relaxation from different initial configurations
on each domain identifies three
stationary configurations $M_1,M_2,M_3$ in order of increasing energy.

On each domain, we perform $R=12$ independent realizations starting
from the approximation of $M_3$ obtained by deterministic relaxation
up to $t=20$. Each realization consists of six cycles of stochastic
exploration followed by deterministic relaxation. In each cycle,
we reset $t=0$ and take
\[
(g_1,g_2,g_3)=12\bigl((X+Y)/2,\,(X-Y)/2,\,X/2+Y/4\bigr),
\]
where $X,Y$ are the coordinates rescaled to $[-1,1]$ using the
bounding box of the domain. 
The spatially varying noise coefficients are chosen to promote
redistribution of the components along different spatial directions,
thereby facilitating rearrangements of the partitions. We solve the stochastic problem up to $t=1.2$ with $\tau=0.0025$, then set $g_i=0$ and continue with
$\tau=0.04$ until the stationarity residual
\[
\left(\sum_{i=1}^3
\norm{P_{u_{i,h}}\left(A_hu_{i,h}+\beta\Pi_h\left(
	\sum_{j\ne i}u_{j,h}^2u_{i,h}\right)\right)}{L^2}^2\right)^{1/2}
\]
is at most $0.01$, or until $t=61.2$. Each cycle starts from the final configuration of the preceding cycle, while the lowest-energy configuration obtained at the end of any cycle is stored separately.

\begin{figure}[ht]
	\centering
	\includegraphics[width=0.99\textwidth]{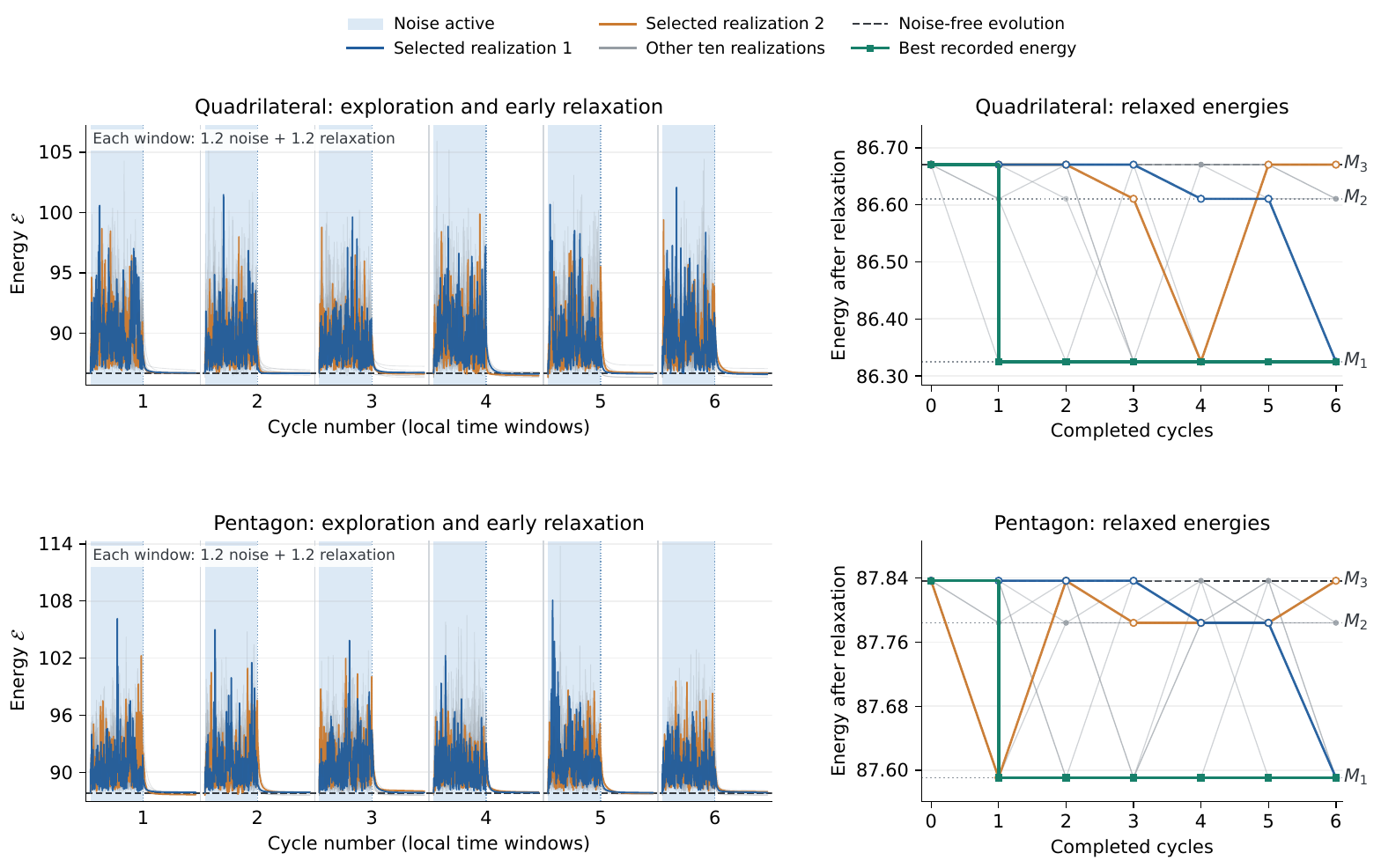}
	\caption{Intermittent diffusion on $\mathcal O_Q$ (top) and
		$\mathcal O_P$ (bottom). Left: energy evolution during the stochastic
		phase (shaded) and the first $30$ steps of deterministic relaxation
		in each cycle, with two realizations highlighted.
		Right: energies after each complete relaxation and the running
		minimum across all realizations (green).
		Dashed lines represent the noise-free evolution.}
	\label{fig:intermittent-energy}
\end{figure}

Figure~\ref{fig:intermittent-energy} shows that the noise-free evolution
remains near $M_3$, whereas intermittent stochastic perturbations
enable transitions between all three identified basins.
After one cycle, $1$ realization approach $M_1$ on
$\mathcal O_Q$, while $5$ reach configuration $M_1$ and $\mathcal O_P$, respectively. Within six cycles, these numbers increase to $7$ and $10$. All relaxation endpoints
satisfy the stationarity residual tolerance and lie close to one of
the three reference minima.

\begin{figure}[ht]
	\centering
	\includegraphics[width=0.99\textwidth]{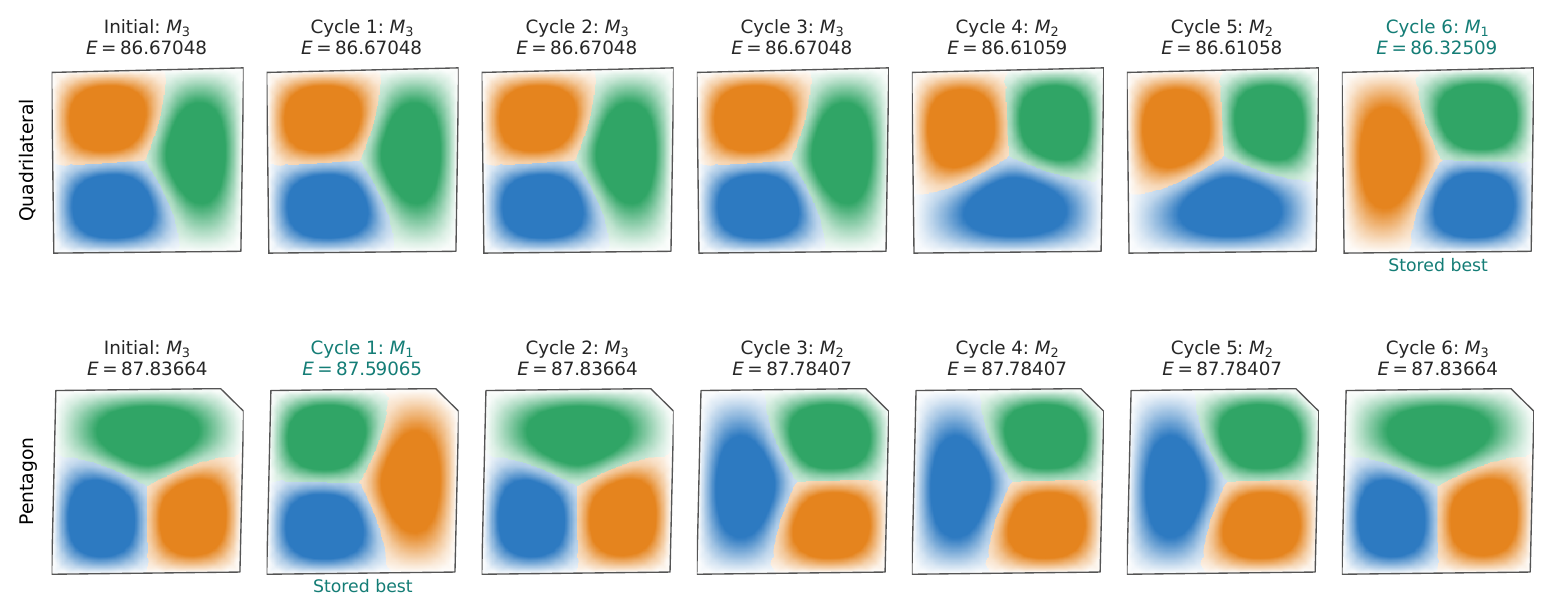}
	\caption{Successive relaxed configurations for selected realization~1
		on $\mathcal O_Q$ and selected realization~2 on $\mathcal O_P$ in
		Figure~\ref{fig:intermittent-energy}. The best stored configuration
		of each realization is indicated.}
	\label{fig:intermittent-partitions}
\end{figure}

Figure~\ref{fig:intermittent-partitions} illustrates the successive
rearrangements of the partitions. In particular, the realization on
$\mathcal O_P$ returns to $M_3$ after visiting $M_1$ and $M_2$. These results demonstrate the potential of the proposed scheme,
combined with intermittent diffusion, for non-convex constrained
energy minimization, with the numerical evidence suggesting that
$M_1$ is a global minimizer on each domain.


\appendix

\section{Existence and regularity of the pathwise solution}
\label{sec:regularity}

In this appendix, we establish global existence and
the regularity stated in \eqref{eq:regularity-required}.
Throughout, the number of components $m$, the
self-interaction coefficients $\mu_i\geq0$, and the
symmetric competition coefficients
$\beta_{ij}=\beta_{ji}\geq0$ are fixed.

Let $(\bff u,\zeta)$ denote the maximal local
$\D(A)^m$-valued solution of
\eqref{eq:error-Ito-equation}, constructed below.
For $K>\norm{A\bff u_0}{L^2}$, define
\begin{equation}\label{eq:theta-K}
	\theta_K:=
	\inf\left\{
	t\in[0,\zeta):
	\norm{A\bff u(t)}{L^2}\geq K
	\right\}\wedge T,
\end{equation}
where $\inf\varnothing=+\infty$.

\subsection{Local existence and moment bounds}

We first establish local existence, preservation of
the componentwise constraints, and the regularity
needed to justify the subsequent It\^o formulas.

\begin{lemma}[Local regularity and constraint preservation]
	\label{lem:exact-local-regularity}
	Under Assumptions~\eqref{ass:domain}--\eqref{ass:noise},
	equation~\eqref{eq:error-Ito-equation} admits a unique
	maximal local pathwise solution $\bff u$ with
	lifetime $\zeta>0$. Almost surely, for every
	$K>\norm{A\bff u_0}{L^2}$,
	\begin{equation}\label{eq:exact-local-higher-regularity}
		\bff u\in C\bigl([0,\theta_K];\D(A)^m\bigr)
		\cap L^2\bigl(0,\theta_K;\D(A^{3/2})^m\bigr).
	\end{equation}
	Moreover, for all $t\in [0,\theta_K]$,
	\begin{equation}\label{eq:exact-norm-invariance}
		\norm{u_i(t)}{L^2}=1,
		\qquad i=1,\ldots,m.
	\end{equation}
	The It\^o formulas for $\mathcal E(\bff u)$,
	$\int_{\mathcal O}|\bff u|^6\,\dx$, and
	$\norm{A\bff u}{L^2}^2$ are valid up to $\theta_K$.
\end{lemma}

\begin{proof}
	We first extend the coefficients to $\D(A)^m$,
	without imposing the unit-norm constraints.
	The formula for $\lambda_i$ in \eqref{eq:lambda}
	is polynomial on $\D(A)^m$. For arbitrary
	$v_i\in\D(A)$, retain the notations in \eqref{eq:c}--\eqref{eq:kappa}:
	\[
	c_i(v_i)=\inpro{g_i v_i}{v_i},\qquad
	q_i(v_i)=(g_i-c_i(v_i))v_i,\qquad
	\kappa_i(v_i)=Dq_i(v_i)q_i(v_i).
	\]
	Direct differentiation gives
	\begin{align*}
		Dq_i(v_i)z_i
		&=(g_i-c_i(v_i))z_i
		-2\inpro{g_i v_i}{z_i}v_i,\\
		\kappa_i(v_i)
		&=\left(g_i^2-2c_i(v_i)g_i+3c_i(v_i)^2
		-2\norm{g_i v_i}{L^2}^2\right)v_i.
	\end{align*}
	These identities hold without assuming
	$\norm{v_i}{L^2}=1$. On the unit $L^2$-sphere,
	the second identity reduces to
	\[
	\kappa_i(v_i)
	=\left((g_i-c_i(v_i))^2
	-2\norm{q_i(v_i)}{L^2}^2\right)v_i.
	\]
	
	Since $d\leq3$, the space $H^2$ is an algebra
	and embeds continuously into
	$L^\infty\cap W^{1,6}$.
	Furthermore, multiplication by
	$g_i\in W^{2,\infty}$ preserves $\D(A)$.
	Consequently, for
	$\norm{A\bff v}{L^2}+\norm{A\bff w}{L^2}\leq K$,
	\begin{align*}
		|\lambda_i(\bff v)-\lambda_i(\bff w)|
		&\leq C_K\norm{\bff v-\bff w}{\D(A)^m},\\
		\norm{v_i^3-w_i^3}{H^1}
		+\norm{v_i v_j^2-w_i w_j^2}{H^1}
		&\leq C_K\norm{\bff v-\bff w}{\D(A)^m},\\
		\norm{q_i(v_i)-q_i(w_i)}{\D(A)}
		+\norm{\kappa_i(v_i)-\kappa_i(w_i)}{\D(A)}
		&\leq C_K\norm{v_i-w_i}{\D(A)}.
	\end{align*}
	Indeed, the cubic differences are controlled
	by the product rule and the $H^2$ embeddings, while the estimates for $q_i$ and $\kappa_i$ follow from their polynomial expressions.
	Together with the assumption $V_i\in W^{1,\infty}$ and
	\eqref{eq:F-u}, these estimates yield
	\begin{equation}\label{eq:local-Lipschitz}
		\norm{\mathscr F(\bff v)-\mathscr F(\bff w)}{H^1}
		+\norm{\bff q(\bff v)-\bff q(\bff w)}{\D(A)^m}
		\leq C_K\norm{\bff v-\bff w}{\D(A)^m}.
	\end{equation}
	Moreover, each component of $\mathscr F(\bff v)$ has zero trace. Thus, $\mathscr F$ maps $\D(A)^m$ locally Lipschitz continuously into
	$\D(A^{1/2})^m=(H_0^1)^m$, while $\bff q$ maps $\D(A)^m$ locally Lipschitz continuously into itself.
	
	Fix $K>\norm{A\bff u_0}{L^2}$ and choose
	a Lipschitz function
	$\eta_K:[0,\infty)\to[0,1]$ satisfying
	$\eta_K=1$ on $[0,K]$ and
	$\eta_K=0$ on $[2K,\infty)$.
	Define
	\[
	\mathscr F_K(\bff v)
	:=\eta_K(\norm{A\bff v}{L^2})\mathscr F(\bff v),
	\qquad
	\bff q_K(\bff v)
	:=\eta_K(\norm{A\bff v}{L^2})\bff q(\bff v).
	\]
	By \eqref{eq:local-Lipschitz} and the cutoff
	properties of $\eta_K$, these coefficients are globally Lipschitz from $\D(A)^m$ into $(H_0^1)^m$ and $\D(A)^m$, respectively.
	
	Let $S(t)=e^{-tA}$ act componentwise.
	For an adapted process
	$\bff v\in L^2\bigl(\Omega;C([0,t_0];\D(A)^m)\bigr)$, define
	\begin{align*}
		(\mathcal T_K\bff v)(t)
		=S(t)\bff u_0
		+\int_0^tS(t-s)\mathscr F_K(\bff v(s))\,\ds
		+\int_0^tS(t-s)\bff q_K(\bff v(s))\,\mathrm d\bff W(s).
	\end{align*}
	The analytic semigroup estimate $\norm{AS(t)f}{L^2} \leq Ct^{-1/2}\bnorm{A^{1/2}f}{L^2}$
	and the global Lipschitz bound imply that
	\begin{align*}
		&\sup_{t\in[0,t_0]}
		\norm{\int_0^tS(t-s)
			\left(\mathscr F_K(\bff v(s))-\mathscr F_K(\bff w(s))\right)
			\,\ds}{\D(A)^m}\\
		&\quad\leq
		C_K \sup_{t\in [0,t_0]} \int_0^{t}(t-s)^{-1/2}
		\norm{\bff v(s)-\bff w(s)}{\D(A)^m}\,\ds\\
		&\quad\leq
		C_K t_0^{1/2}
		\sup_{s\in[0,t_0]}
		\norm{\bff v(s)-\bff w(s)}{\D(A)^m}.
	\end{align*}
	Moreover, since $S(t)$ is a contraction semigroup
	on $\D(A)^m$, the stochastic-convolution maximal
	inequality~\cite{DaZab14} gives
	\begin{align*}
		&\mathbb E\left[
		\sup_{t\in[0,t_0]}
		\norm{\int_0^tS(t-s)
			\left(\bff q_K(\bff v(s))-\bff q_K(\bff w(s))\right)
			\,\mathrm d\bff W(s)}{\D(A)^m}^2
		\right]\\
		&\quad\leq
		C\mathbb E\left[
		\int_0^{t_0}
		\norm{\bff q_K(\bff v(s))-\bff q_K(\bff w(s))}{\D(A)^m}^2\,\ds
		\right]\\
		&\quad\leq
		C_Kt_0\mathbb E\left[
		\sup_{s\in[0,t_0]}
		\norm{\bff v(s)-\bff w(s)}{\D(A)^m}^2
		\right].
	\end{align*}
	Combining these inequalities yields
	\[
	\norm{\mathcal T_K\bff v-\mathcal T_K\bff w}
	{L^2(\Omega;C([0,t_0];\D(A)^m))}^2
	\leq C_Kt_0
	\norm{\bff v-\bff w}
	{L^2(\Omega;C([0,t_0];\D(A)^m))}^2.
	\]
	For sufficiently small $t_0$, the map
	$\mathcal T_K$ is a contraction.
	The Banach fixed-point theorem gives a unique
	solution to the cutoff equation on $[0,t_0]$.
	The global Lipschitz continuity of the cutoff
	coefficients allows this solution to be extended
	to $[0,T]$.
	
	For $L\geq K$, the cutoff equations at levels
	$K$ and $L$ coincide with
	\eqref{eq:error-Ito-equation} before the
	$\D(A)^m$-norm reaches $K$.
	Thus, pathwise uniqueness and continuity allow the cutoff solutions to be patched together, yielding a unique maximal local
	solution with lifetime $\zeta$.
	Moreover, if $\zeta<T$, then
	$\norm{A\bff u(t)}{L^2}$ becomes unbounded
	as $t\uparrow\zeta$.
	
	We next establish the additional regularity
	in \eqref{eq:exact-local-higher-regularity}.
	By \eqref{eq:local-Lipschitz} and the definition
	of $\theta_K$, we have
	\[
	\bnorm{A^{1/2}\mathscr F(\bff u(t))}{L^2}
	+\norm{A\bff q(\bff u(t))}{L^2}
	\leq C_K,\qquad 0\leq t\leq\theta_K.
	\]
	Consider the linear variational equation
	\begin{equation}\label{eq:linear-Au-equation}
		\mathrm d\bff X+A\bff X\,\dt
		=\mathbf1_{\{t\leq\theta_K\}}A\mathscr F(\bff u)\,\dt
		+\mathbf1_{\{t\leq\theta_K\}}A\bff q(\bff u)\,\mathrm d\bff W,
		\qquad \bff X(0)=A\bff u_0.
	\end{equation}
	Here, $A\mathscr F(\bff u)$ is interpreted
	in $(H^{-1})^m$ through
	\[
	\langle A\mathscr F(\bff u),\bff\phi\rangle
	=\binpro{A^{1/2}\mathscr F(\bff u)}{A^{1/2}\bff\phi},
	\qquad\bff\phi\in(H_0^1)^m.
	\]
	Since the drift belongs to $(H^{-1})^m$
	and the diffusion to $(L^2)^m$,
	linear variational theory~\cite{PreRoe07}
	gives
	\begin{align*}
		&\mathbb E\left[
		\sup_{t\in[0,T]}\norm{\bff X(t)}{L^2}^2
		+\int_0^T\norm{A^{1/2}\bff X}{L^2}^2\,\dt
		\right]\\
		&\quad\leq
		C\norm{A\bff u_0}{L^2}^2
		+C\mathbb E\left[
		\int_0^{\theta_K}
		\left(
		\norm{A^{1/2}\mathscr F(\bff u)}{L^2}^2
		+\norm{A\bff q(\bff u)}{L^2}^2
		\right)\,\dt
		\right]\leq C_K.
	\end{align*}
	Applying $A^{-1}$ to
	\eqref{eq:linear-Au-equation} shows that,
	on $[0,\theta_K]$, the processes
	$A^{-1}\bff X$ and $\bff u$ solve the same
	linear equation with identical prescribed
	coefficients and initial data.
	Uniqueness therefore implies
	$\bff X=A\bff u$ on $[0,\theta_K]$.
	Consequently,
	\[
	\mathbb E\left[
	\int_0^{\theta_K}
	\norm{A^{3/2}\bff u}{L^2}^2\,\dt
	\right]
	=\mathbb E\left[
	\int_0^{\theta_K}
	\norm{A^{1/2}\bff X}{L^2}^2\,\dt
	\right]\leq C_K,
	\]
	which proves \eqref{eq:exact-local-higher-regularity}.
	
	We now prove \eqref{eq:exact-norm-invariance}.
	The polynomial extensions of $q_i$ and
	$\kappa_i$ satisfy
	\begin{align*}
		\inpro{u_i}{q_i(u_i)}
		&=c_i(u_i)(1-\norm{u_i}{L^2}^2),\\
		\inpro{\kappa_i(u_i)}{u_i}
		+\norm{q_i(u_i)}{L^2}^2
		&=
		\left(4c_i(u_i)^2-2\norm{g_i u_i}{L^2}^2\right)
		(\norm{u_i}{L^2}^2-1).
	\end{align*}
	Moreover, by \eqref{eq:lambda},
	\[
	\inpro{
		Au_i+V_i u_i+\mu_i u_i^3
		+u_i\sum_{\substack{j=1\\j\ne i}}^m\beta_{ij}u_j^2
	}{u_i}
	=\lambda_i(\bff u).
	\]
	Thus, applying the $L^2$ It\^o formula
	to the $i$th component of
	\eqref{eq:error-Ito-equation}, we obtain
	\begin{align*}
		\mathrm d(\norm{u_i}{L^2}^2-1)
		=
		\left(
		2\lambda_i(\bff u)+4c_i(u_i)^2
		-2\norm{g_i u_i}{L^2}^2
		\right)(\norm{u_i}{L^2}^2-1)\,\dt
		-2c_i(u_i)(\norm{u_i}{L^2}^2-1)\,\mathrm dW^i.
	\end{align*}
	The coefficients are bounded on
	$[0,\theta_K]$, and the initial value is
	zero by Assumption~\eqref{ass:initial}.
	Uniqueness for this scalar linear SDE
	therefore gives
	$\norm{u_i(t)}{L^2}=1$ for every
	$t\in[0,\theta_K]$ and $i=1,\ldots,m$.
	
	It remains to justify the It\^o formulas.
	By \eqref{eq:exact-local-higher-regularity} and \eqref{eq:local-Lipschitz}, we have
	\[
	-A\bff u+\mathscr F(\bff u)
	\in L^2(0,\theta_K;(H_0^1)^m),
	\qquad
	\bff q(\bff u)\in L^2(0,\theta_K;\D(A)^m)
	\quad\text{a.s.}
	\]
	Thus, $\bff u(\cdot\wedge\theta_K)$ is an
	$(H_0^1)^m$-valued semimartingale.
	Since $d\leq3$, the functionals $\mathcal E$ and $\bff v\mapsto\int_{\mathcal O}|\bff v|^6\,\dx$ are twice continuously Fr\'echet differentiable
	on $(H_0^1)^m$, with derivatives bounded on bounded sets. Their Hilbert-space It\^o formulas are therefore valid up to $\theta_K$.
	Finally, the variational It\^o formula for $\norm{A\bff u}{L^2}^2$ follows from
	\eqref{eq:linear-Au-equation} and the identity $\bff X=A\bff u$ on $[0,\theta_K]$.
	This completes the proof.
\end{proof}

We now derive energy estimates up to
$\theta_K$ with constants independent of $K$.

\begin{proposition}\label{pro:exact-energy-moments}
	For every $r\geq2$,
	\begin{equation}\label{eq:exact-energy-moments}
			\mathbb E\Biggl[
			\sup_{t\in[0,\theta_K]}
			\bigl(1+\mathcal E(\bff u(t))\bigr)^r
			+\left(\int_0^{\theta_K}
			\sum_{i=1}^m\norm{P_{u_i}\mathcal E'_i(\bff u)}{L^2}^2\,\dt\right)^r
			+\left(\int_0^{\theta_K}
			\norm{A\bff u}{L^2}^2\,\dt\right)^r
			\Biggr]\leq C_r,
	\end{equation}
	where
	\[
	\mathcal E'_i(\bff u)
	=Au_i+V_i u_i+\mu_i u_i^3
	+u_i\sum_{\substack{j=1\\j\ne i}}^m\beta_{ij}u_j^2.
	\]
	The constant $C_r$ is independent of $K$.
\end{proposition}

\begin{proof}
	Set $Y:=1+\mathcal E(\bff u)$. By
	\eqref{eq:exact-norm-invariance} and the
	nonnegativity of the energy terms, we have
	\begin{equation}\label{eq:exact-energy-basic-bounds}
		\norm{\bff u}{H^1}^2\leq CY,
		\qquad
		0\leq\sum_{i=1}^m\lambda_i(\bff u)
		\leq4\mathcal E(\bff u).
	\end{equation}
	Moreover, since $\norm{u_i}{L^2}=1$, we have
	\[
	P_{u_i}\mathcal E'_i(\bff u)
	=\mathcal E'_i(\bff u)-\lambda_i(\bff u)u_i,
	\qquad
	\inpro{\mathcal E'_i(\bff u)}
	{P_{u_i}\mathcal E'_i(\bff u)}
	=\norm{P_{u_i}\mathcal E'_i(\bff u)}{L^2}^2.
	\]
	Thus, applying the It\^o formula to
	$\mathcal E(\bff u(t\wedge\theta_K))$
	gives
	\begin{equation}\label{eq:exact-energy-identity}
		\begin{aligned}
			&\mathcal E(\bff u(t\wedge\theta_K))
			+\int_0^{t\wedge\theta_K}
			\sum_{i=1}^m\norm{P_{u_i}\mathcal E'_i(\bff u)}{L^2}^2\,\ds\\
			&\quad=
			\mathcal E(\bff u_0)
			+\frac12\int_0^{t\wedge\theta_K}
			\sum_{i=1}^m\left(
			\inpro{\mathcal E'_i(\bff u)}{\kappa_i(u_i)}
			+\mathcal E''_{ii}(\bff u)[q_i(u_i),q_i(u_i)]
			\right)\,\ds\\
			&\qquad+
			\sum_{i=1}^m\int_0^{t\wedge\theta_K}
			\inpro{\mathcal E'_i(\bff u)}{q_i(u_i)}\,\mathrm dW^i.
		\end{aligned}
	\end{equation}
	Here, $\mathcal E''_{ii}$ denotes the second
	derivative with respect to component $i$.
	We first estimate the It\^o correction and the stochastic integral on the right-hand side of \eqref{eq:exact-energy-identity}.
	
	By \eqref{eq:exact-norm-invariance},
	\[
	|c_i(u_i)|\leq\norm{g_i}{L^\infty},
	\qquad
	\norm{q_i(u_i)}{L^2}\leq2\norm{g_i}{L^\infty}.
	\]
	Furthermore, recalling $q_i$ and $\kappa_i$ in \eqref{eq:q}--\eqref{eq:kappa},
	we note that the coefficients multiplying $u_i$
	are uniformly bounded in $W^{1,\infty}$.
	The product rule and
	\eqref{eq:exact-energy-basic-bounds}
	therefore imply
	\[
	\norm{\bff q(\bff u)}{H^1}^2
	+\norm{\bff\kappa(\bff u)}{H^1}^2
	\leq CY.
	\]
	To estimate the pairings with
	$\mathcal E'_i(\bff u)$, let $a_i$
	be either of these two coefficients of $u_i$ in the definition of $q_i$ or $\kappa_i$.
	Integration by parts gives
	\begin{align*}
		|\inpro{Au_i}{a_i u_i}|
		&\leq C\left(
		\norm{\nabla u_i}{L^2}^2
		+\norm{u_i}{L^2}\norm{\nabla u_i}{L^2}
		\right),
		\\
		\left|
		\inpro{
			V_i u_i+\mu_i u_i^3
			+u_i\sum_{\substack{j=1\\j\ne i}}^m\beta_{ij}u_j^2
		}{a_i u_i}
		\right|
		&\leq C\left(
		\inpro{V_i u_i}{u_i}
		+\mu_i\norm{u_i}{L^4}^4
		+\sum_{\substack{j=1\\j\ne i}}^m
		\beta_{ij}\norm{u_i u_j}{L^2}^2
		\right).
	\end{align*}
	Consequently, by
	\eqref{eq:exact-energy-basic-bounds}, we obtain
	\[
	\sum_{i=1}^m\left(
	|\inpro{\mathcal E'_i(\bff u)}{q_i(u_i)}|
	+|\inpro{\mathcal E'_i(\bff u)}{\kappa_i(u_i)}|
	\right)\leq CY.
	\]
	
	For the second-order It\^o correction,
	the independence of the Brownian motions gives
	\begin{align*}
		\sum_{i=1}^m
		\mathcal E''_{ii}(\bff u)[q_i(u_i),q_i(u_i)]
		&=
		\sum_{i=1}^m\left(
		\norm{\nabla q_i(u_i)}{L^2}^2
		+\inpro{V_iq_i(u_i)}{q_i(u_i)}
		+3\mu_i\int_{\mathcal O}u_i^2q_i(u_i)^2\,\dx
		\right)\\
		&\qquad+
		\sum_{1\leq i<j\leq m}\beta_{ij}
		\int_{\mathcal O}
		\left(u_j^2q_i(u_i)^2+u_i^2q_j(u_j)^2\right)\,\dx.
	\end{align*}
	Since $|q_i(u_i)|\leq C|u_i|$ and
	$\mu_i,\beta_{ij}\geq0$, the quartic terms
	are bounded by the corresponding energy terms.
	Together with the $H^1$-bound for
	$\bff q(\bff u)$, this yields
	\begin{equation}\label{eq:exact-energy-coefficients}
		\begin{aligned}
			&\sum_{i=1}^m
			|\inpro{\mathcal E'_i(\bff u)}{\kappa_i(u_i)}|
			+\sum_{i=1}^m
			\mathcal E''_{ii}(\bff u)[q_i(u_i),q_i(u_i)]
			\leq CY,\\
			&\sum_{i=1}^m
			|\inpro{\mathcal E'_i(\bff u)}{q_i(u_i)}|^2
			\leq CY^2.
		\end{aligned}
	\end{equation}
	
	We now use these estimates to control the
	maximal energy moment.
	Applying the scalar It\^o formula to $Y^r$
	in \eqref{eq:exact-energy-identity}, we obtain,
	for every $r\geq2$,
	\begin{align*}
		&Y(t\wedge\theta_K)^r
		+r\int_0^{t\wedge\theta_K}Y^{r-1}
		\sum_{i=1}^m\norm{P_{u_i}\mathcal E'_i}{L^2}^2\,\ds\\
		&\quad=
		Y(0)^r
		+\frac r2\int_0^{t\wedge\theta_K}Y^{r-1}
		\sum_{i=1}^m\left(
		\inpro{\mathcal E'_i}{\kappa_i}
		+\mathcal E''_{ii}[q_i,q_i]\right)\,\ds\\
		&\qquad+
		\frac{r(r-1)}2\int_0^{t\wedge\theta_K}
		Y^{r-2}\sum_{i=1}^m
		|\inpro{\mathcal E'_i}{q_i}|^2\,\ds
		+r\sum_{i=1}^m\int_0^{t\wedge\theta_K}
		Y^{r-1}\inpro{\mathcal E'_i}{q_i}\,\mathrm dW^i\\
		&\quad\leq
		Y(0)^r+C_r\int_0^{t\wedge\theta_K}Y^r\,\ds
		+r\sum_{i=1}^m\int_0^{t\wedge\theta_K}
		Y^{r-1}\inpro{\mathcal E'_i}{q_i}\,\mathrm dW^i,
	\end{align*}
	where the last inequality follows from
	\eqref{eq:exact-energy-coefficients}.
	
	For the remaining stochastic integral,
	the Burkholder--Davis--Gundy inequality,
	\eqref{eq:exact-energy-coefficients},
	and Young's inequality give
	\begin{align*}
		&r\mathbb E\left[
		\sup_{a\in[0,t]}
		\left|
		\sum_{i=1}^m\int_0^{a\wedge\theta_K}
		Y^{r-1}\inpro{\mathcal E'_i}{q_i}\,\mathrm dW^i
		\right|
		\right]\\
		&\quad\leq C_r\mathbb E\left[
		\left(
		\int_0^{t\wedge\theta_K}
		Y^{2r-2}\sum_{i=1}^m
		|\inpro{\mathcal E'_i}{q_i}|^2\,\ds
		\right)^{1/2}
		\right]\\
		&\quad\leq C_r\mathbb E\left[
		\sup_{a\in[0,t\wedge\theta_K]}Y(a)^{r/2}
		\left(\int_0^{t\wedge\theta_K}Y^r\,\ds\right)^{1/2}
		\right]\\
		&\quad\leq
		\frac12\mathbb E\left[
		\sup_{a\in[0,t\wedge\theta_K]}Y(a)^r
		\right]
		+C_r\int_0^t\mathbb E\left[
		\sup_{a\in[0,s\wedge\theta_K]}Y(a)^r
		\right]\,\ds.
	\end{align*}
	Taking the supremum and expectation
	in the It\^o estimate, dropping the non-negative projected-gradient dissipation, and absorbing the maximal term, we obtain
	\[
	\mathbb E\left[
	\sup_{a\in[0,t\wedge\theta_K]}Y(a)^r
	\right]
	\leq C_r+C_r\int_0^t\mathbb E\left[
	\sup_{a\in[0,s\wedge\theta_K]}Y(a)^r
	\right]\,\ds.
	\]
	Therefore, Gronwall's inequality yields
	\begin{equation}\label{eq:exact-max-energy-moment}
		\mathbb E\left[
		\sup_{t\in[0,\theta_K]}Y(t)^r
		\right]\leq C_r.
	\end{equation}
	
	We next use \eqref{eq:exact-energy-identity}
	to estimate the accumulated projected-gradient
	dissipation. Taking $t=T$, discarding the
	nonnegative terminal energy, and applying
	\eqref{eq:exact-energy-coefficients}
	and the Burkholder--Davis--Gundy inequality,
	we obtain
	\begin{align}
		&\mathbb E\left[
		\left(
		\int_0^{\theta_K}
		\sum_{i=1}^m\norm{P_{u_i}\mathcal E'_i}{L^2}^2\,\dt
		\right)^r
		\right]
		\notag\\
		&\quad\leq
		C_r+C_r\mathbb E\left[
		\left(\int_0^{\theta_K}Y\,\dt\right)^r
		\right]
		+C_r\mathbb E\left[
		\left(
		\int_0^{\theta_K}
		\sum_{i=1}^m|\inpro{\mathcal E'_i}{q_i}|^2\,\dt
		\right)^{r/2}
		\right]
		\notag\\
		&\quad\leq
		C_r+C_r\mathbb E\left[
		\left(\int_0^{\theta_K}Y\,\dt\right)^r
		+\left(\int_0^{\theta_K}Y^2\,\dt\right)^{r/2}
		\right]
		\notag\\
		&\quad\leq C_r\left(
		1+\mathbb E\left[
		\sup_{t\in[0,\theta_K]}Y(t)^r
		\right]\right)
		\leq C_r,
		\label{eq:exact-projected-dissipation-moment}
	\end{align}
	where the last inequality follows from
	\eqref{eq:exact-max-energy-moment}.
	
	It remains to control the integral of
	$\norm{A\bff u}{L^2}^2$ in \eqref{eq:exact-energy-moments}.
	By the identity
	\[
	Au_i=P_{u_i}\mathcal E'_i
	+\lambda_i(\bff u)u_i
	-V_i u_i-\mu_i u_i^3
	-u_i\sum_{\substack{j=1\\j\ne i}}^m\beta_{ij}u_j^2,
	\]
	we can estimate $A\bff u$ using the projected-gradient dissipation and the energy.
	Indeed, the Sobolev embedding $H_0^1\hookrightarrow L^6$ and
	\eqref{eq:exact-energy-basic-bounds} give
	\begin{align*}
		\sum_{i=1}^m
		\norm{\mu_i u_i^3
			+u_i\sum_{\substack{j=1\\j\ne i}}^m\beta_{ij}u_j^2}{L^2}^2
		\leq
		C\int_{\mathcal O}|\bff u|^6\,\dx
		\leq C\norm{\bff u}{H^1}^6
		\leq CY^3.
	\end{align*}
	Together with the unit component norms
	and the multiplier bound in
	\eqref{eq:exact-energy-basic-bounds},
	this implies
	\[
	\norm{A\bff u}{L^2}^2
	\leq C\sum_{i=1}^m
	\norm{P_{u_i}\mathcal E'_i}{L^2}^2+CY^3.
	\]
	Integrating this over $[0,\theta_K]$,
	taking the $r$-th moment, and applying
	\eqref{eq:exact-projected-dissipation-moment}
	and \eqref{eq:exact-max-energy-moment}
	with exponent $3r$, we obtain
	\begin{align*}
		\mathbb E\left[
		\left(
		\int_0^{\theta_K}\norm{A\bff u}{L^2}^2\,\dt
		\right)^r
		\right]\leq
		C_r\mathbb E\left[
		\left(
		\int_0^{\theta_K}
		\sum_{i=1}^m\norm{P_{u_i}\mathcal E'_i}{L^2}^2\,\dt
		\right)^r
		\right]
		+C_rT^r\mathbb E\left[
		\sup_{t\in[0,\theta_K]}Y(t)^{3r}
		\right]
		\leq C_r.
	\end{align*}
	This estimate, together with
	\eqref{eq:exact-max-energy-moment}
	and \eqref{eq:exact-projected-dissipation-moment},
	proves \eqref{eq:exact-energy-moments}, as required.
\end{proof}


\subsection{Higher spatial regularity}
\label{subsec:exact-higher-regularity}

We first establish a weighted-gradient estimate
which controls the spatial derivatives of the
coupled cubic terms.

\begin{proposition}\label{pro:exact-polynomial-moments}
	For every $r\geq2$, uniformly in $K$,
	\begin{equation}\label{eq:exact-polynomial-moments}
			\mathbb E\left[
			\sup_{t\in[0,\theta_K]}
			\left(\int_{\mathcal O}|\bff u(t)|^6\,\dx\right)^r
			+\left(\int_0^{\theta_K}\int_{\mathcal O}
			|\bff u|^4|\nabla\bff u|^2\,\dx\,\dt\right)^r
			\right]\leq C_r.
	\end{equation}
\end{proposition}

\begin{proof}
	Set $Y:=1+\mathcal E(\bff u)$. By the embedding
	$H_0^1\hookrightarrow L^6$ and \eqref{eq:exact-energy-basic-bounds},
	we have $\norm{\bff u}{L^6}^6\leq CY^3$. Thus,
	\eqref{eq:exact-max-energy-moment} with exponent $3r$ bounds
	the first term in \eqref{eq:exact-polynomial-moments}.
	
	For the weighted-gradient term, by using H\"older's inequality, the embedding
	$H^2\hookrightarrow W^{1,6}$, and elliptic regularity, we obtain
	\begin{align*}
		\int_0^{\theta_K}\int_{\mathcal O}
		|\bff u|^4|\nabla\bff u|^2\,\dx\,\dt
		&\leq \int_0^{\theta_K}
		\norm{\bff u}{L^6}^4\norm{\nabla\bff u}{L^6}^2\,\dt
		\leq C\sup_{t\in[0,\theta_K]}Y(t)^2
		\int_0^{\theta_K}\norm{A\bff u}{L^2}^2\,\dt.
	\end{align*}
	Taking the $r$th moment and applying Cauchy--Schwarz in expectation,
	we use Proposition~\ref{pro:exact-energy-moments} with exponent $4r$ for the maximal
	energy and $2r$ for the integrated bound on $A\bff u$. This gives
	\eqref{eq:exact-polynomial-moments} uniformly in $K$.
\end{proof}

The energy and weighted-gradient estimates established
above allow us to control the nonlinear drift in $H_0^1$.
We use these bounds to establish uniform $H^2$-moments
and exclude finite-time explosion.

\begin{proposition}\label{pro:exact-H2}
	Under Assumptions~\eqref{ass:domain}--\eqref{ass:noise},
	the maximal local solution extends uniquely to $[0,T]$
	and has a version satisfying
	\begin{equation}\label{eq:exact-pathwise-regularity}
		\bff u\in C\bigl([0,T];\D(A)^m\bigr)
		\cap L^2\bigl(0,T;\D(A^{3/2})^m\bigr)
		\qquad\text{a.s.}
	\end{equation}
	Moreover, for every $r\geq2$,
	\begin{equation}\label{eq:exact-H2-moments}
		\mathbb E\left[
		\sup_{t\in[0,T]}\norm{A\bff u(t)}{L^2}^{2r}
		+\left(\int_0^T\norm{A^{3/2}\bff u}{L^2}^2\,\dt\right)^r
		\right]\leq C_r.
	\end{equation}
	Estimates~\eqref{eq:exact-energy-moments} and
	\eqref{eq:exact-polynomial-moments} also hold
	with $\theta_K$ replaced by $T$.
\end{proposition}

\begin{proof}
	By Lemma~\ref{lem:exact-local-regularity}, the variational It\^o formula for $A\bff u$ is valid up to $\theta_K$. Thus, we obtain
	\begin{align*}
		&\norm{A\bff u(t\wedge\theta_K)}{L^2}^2
		+2\int_0^{t\wedge\theta_K}
		\norm{A^{3/2}\bff u}{L^2}^2\,\ds\\
		&\quad=
		\norm{A\bff u_0}{L^2}^2
		+2\int_0^{t\wedge\theta_K}
		\inpro{A^{1/2}\mathscr F(\bff u)}{A^{3/2}\bff u}\,\ds
		+\int_0^{t\wedge\theta_K}
		\norm{A\bff q(\bff u)}{L^2}^2\,\ds\\
		&\qquad+
		2\sum_{i=1}^m\int_0^{t\wedge\theta_K}
		\inpro{Au_i}{Aq_i(u_i)}\,\mathrm dW^i.
	\end{align*}
	Applying Young's inequality to the drift pairing
	and absorbing the resulting term gives
	\begin{align}\label{eq:Au-A32}
		&\norm{A\bff u(t\wedge\theta_K)}{L^2}^2
		+\int_0^{t\wedge\theta_K}
		\norm{A^{3/2}\bff u}{L^2}^2\,\ds
		\nonumber\\
		&\quad\leq
		\norm{A\bff u_0}{L^2}^2
		+\int_0^{t\wedge\theta_K}
		\left(
		\norm{A^{1/2}\mathscr F(\bff u)}{L^2}^2
		+\norm{A\bff q(\bff u)}{L^2}^2
		\right)\,\ds
		\nonumber\\
		&\qquad+
		2\sum_{i=1}^m\int_0^{t\wedge\theta_K}
		\inpro{Au_i}{Aq_i(u_i)}\,\mathrm dW^i.
	\end{align}
	We first estimate the drift and diffusion
	coefficients appearing on the right-hand side.
	
	For the coupled cubic terms in $\mathscr F$,
	the product rule gives
	\begin{align*}
		\nabla\left(
		\mu_i u_i^3
		+u_i\sum_{\substack{j=1\\j\ne i}}^m\beta_{ij}u_j^2
		\right)
		=
		3\mu_i u_i^2\nabla u_i
		+\left(\sum_{\substack{j=1\\j\ne i}}^m\beta_{ij}u_j^2\right)\nabla u_i
		+2u_i\sum_{\substack{j=1\\j\ne i}}^m\beta_{ij}u_j\nabla u_j.
	\end{align*}
	Since $m$, $\mu_i$, and $\beta_{ij}$ are fixed,
	each term is bounded by
	$C|\bff u|^2|\nabla\bff u|$. Consequently,
	\begin{equation}\label{eq:competition-gradient-bound}
		\sum_{i=1}^m\left|
		\nabla\left(
		\mu_i u_i^3
		+u_i\sum_{\substack{j=1\\j\ne i}}^m\beta_{ij}u_j^2
		\right)\right|^2
		\leq C|\bff u|^4|\nabla\bff u|^2.
	\end{equation}
	Moreover, by the assumption $V_i\in W^{1,\infty}$
	and the expression for $\kappa_i$ on the
	unit sphere, we have
	\[
	\sum_{i=1}^m\norm{V_i u_i}{H^1}^2
	+\norm{\bff\kappa(\bff u)}{H^1}^2
	\leq C\norm{\bff u}{H^1}^2
	\leq C(1+\mathcal E(\bff u)),
	\]
	where the last inequality follows from
	\eqref{eq:exact-energy-basic-bounds}.
	Since $\lambda_i(\bff u)$ is spatially constant, the same estimate gives
	\begin{align*}
		\sum_{i=1}^m
		\norm{\nabla(\lambda_i(\bff u)u_i)}{L^2}^2
		\leq
		\left(\sum_{i=1}^m\lambda_i(\bff u)\right)^2
		\sum_{i=1}^m\norm{\nabla u_i}{L^2}^2
		\leq C(1+\mathcal E(\bff u))^3.
	\end{align*}
	Combining these bounds with \eqref{eq:F-u},
	we thus obtain
	\begin{align*}
		\norm{A^{1/2}\mathscr F(\bff u)}{L^2}^2
		&\leq
		C\sum_{i=1}^m\norm{V_i u_i}{H^1}^2
		+C\norm{\bff\kappa(\bff u)}{H^1}^2
		+
		C\sum_{i=1}^m
		\norm{\nabla(\lambda_i(\bff u)u_i)}{L^2}^2
		+C\int_{\mathcal O}
		|\bff u|^4|\nabla\bff u|^2\,\dx\\
		&\leq
		C(1+\mathcal E(\bff u))^3
		+C\int_{\mathcal O}
		|\bff u|^4|\nabla\bff u|^2\,\dx.
	\end{align*}
	
	For the diffusion coefficient, recalling
	$q_i(u_i)=(g_i-c_i(u_i))u_i$,
	we have
	\[
	Aq_i(u_i)
	=(g_i-c_i(u_i))Au_i
	-2\nabla g_i\cdot\nabla u_i-(\Delta g_i)u_i.
	\]
	Since $g_i\in W^{2,\infty}$
	and $|c_i(u_i)|\leq\norm{g_i}{L^\infty}$,
	elliptic regularity and \eqref{eq:exact-norm-invariance} yield
	\begin{align*}
		\norm{A\bff q(\bff u)}{L^2}^2
		\leq
		C\sum_{i=1}^m\left(
		\norm{Au_i}{L^2}^2
		+\norm{\nabla u_i}{L^2}^2
		+\norm{u_i}{L^2}^2
		\right)
		\leq C\left(1+\norm{A\bff u}{L^2}^2\right).
	\end{align*}
	
	We now use the preceding estimates to control
	the time integral of the drift and diffusion.
	By Propositions~\ref{pro:exact-energy-moments}
	and \ref{pro:exact-polynomial-moments}, we obtain,
	for every $r\geq2$,
	\begin{align}
		&\mathbb E\left[
		\left(\int_0^{\theta_K}
		\left(
		\norm{A^{1/2}\mathscr F(\bff u)}{L^2}^2
		+\norm{A\bff q(\bff u)}{L^2}^2
		\right)\,\dt\right)^r
		\right]
		\notag\\
		&\quad\leq
		C_rT^r\mathbb E\left[
		\sup_{t\in[0,\theta_K]}
		(1+\mathcal E(\bff u(t)))^{3r}
		\right]
		\notag\\
		&\qquad+
		C_r\mathbb E\left[
		\left(\int_0^{\theta_K}\int_{\mathcal O}
		|\bff u|^4|\nabla\bff u|^2\,\dx\,\dt\right)^r
		+\left(\int_0^{\theta_K}
		\norm{A\bff u}{L^2}^2\,\dt\right)^r
		\right]+C_r
		\leq C_r,
		\label{eq:exact-forcing-regularity}
	\end{align}
	where all constants are independent of $K$.
	
	It remains to estimate the stochastic integral
	in \eqref{eq:Au-A32}.
	By the independence of the Brownian motions,
	the Burkholder--Davis--Gundy and Cauchy--Schwarz inequalities, we have, for every $\varepsilon>0$,
	\begin{align*}
		&\mathbb E\left[
		\sup_{a\in[0,T]}
		\left|\sum_{i=1}^m\int_0^{a\wedge\theta_K}
		\inpro{Au_i}{Aq_i(u_i)}\,\mathrm dW^i\right|^r
		\right]\\
		&\quad\leq
		C_r\mathbb E\left[
		\left(\int_0^{\theta_K}
		\sum_{i=1}^m
		|\inpro{Au_i}{Aq_i(u_i)}|^2\,\dt\right)^{r/2}
		\right]\\
		&\quad\leq
		C_r\mathbb E\left[
		\sup_{t\in[0,\theta_K]}\norm{A\bff u(t)}{L^2}^r
		\left(\int_0^{\theta_K}
		\norm{A\bff q(\bff u)}{L^2}^2\,\dt\right)^{r/2}
		\right]\\
		&\quad\leq
		\varepsilon\mathbb E\left[
		\sup_{t\in[0,\theta_K]}
		\norm{A\bff u(t)}{L^2}^{2r}
		\right]
		+C_{r,\varepsilon}\mathbb E\left[
		\left(\int_0^{\theta_K}
		\norm{A\bff q(\bff u)}{L^2}^2\,\dt\right)^r
		\right]\\
		&\quad\leq
		\varepsilon\mathbb E\left[
		\sup_{t\in[0,\theta_K]}
		\norm{A\bff u(t)}{L^2}^{2r}
		\right]+C_{r,\varepsilon},
	\end{align*}
	where the last inequality follows from
	\eqref{eq:exact-forcing-regularity}.
	
	Returning to inequality~\eqref{eq:Au-A32},
	taking the supremum over the terminal time for $\norm{A\bff u}{L^2}^2$, and setting $t=T$ for the integral of $\norm{A^{3/2}\bff u}{L^2}^2$,
	we obtain
	\begin{align*}
		&\mathbb E\left[
		\sup_{t\in[0,\theta_K]}
		\norm{A\bff u(t)}{L^2}^{2r}
		+\left(\int_0^{\theta_K}
		\norm{A^{3/2}\bff u}{L^2}^2\,\dt\right)^r
		\right]\\
		&\quad\leq
		C_r+C_r\mathbb E\left[
		\sup_{a\in[0,T]}
		\left|\sum_{i=1}^m\int_0^{a\wedge\theta_K}
		\inpro{Au_i}{Aq_i(u_i)}\,\mathrm dW^i\right|^r
		\right]\\
		&\quad\leq
		C_r+C_r\varepsilon\mathbb E\left[
		\sup_{t\in[0,\theta_K]}
		\norm{A\bff u(t)}{L^2}^{2r}
		\right].
	\end{align*}
	Choosing $\varepsilon>0$ sufficiently small
	and absorbing the maximal term proves
	\begin{equation}\label{eq:exact-stopped-H2-moments}
		\mathbb E\left[
		\sup_{t\in[0,\theta_K]}\norm{A\bff u(t)}{L^2}^{2r}
		+\left(\int_0^{\theta_K}
		\norm{A^{3/2}\bff u}{L^2}^2\,\dt\right)^r
		\right]\leq C_r.
	\end{equation}
	
	Finally, we remove the stopping times.
	By the continuity of $A\bff u$,
	the blow-up alternative in
	Lemma~\ref{lem:exact-local-regularity},
	and Markov's inequality, we have
	\begin{align*}
		\mathbb P(\theta_K<T)
		\leq
		\mathbb P\left(
		\sup_{t\in[0,\theta_K]}
		\norm{A\bff u(t)}{L^2}\geq K
		\right)
		\leq
		K^{-2r}\mathbb E\left[
		\sup_{t\in[0,\theta_K]}
		\norm{A\bff u(t)}{L^2}^{2r}
		\right]
		\leq C_rK^{-2r}.
	\end{align*}
	Since $\theta_K$ is nondecreasing in $K$,
	these estimates imply that, almost surely, $\theta_K=T$ for all sufficiently large integer $K$. By the cut-off construction in Lemma~\ref{lem:exact-local-regularity}, the solution therefore extends uniquely
	to $[0,T]$ and satisfies \eqref{eq:exact-pathwise-regularity}.
	
	Letting $K\to\infty$ and applying Fatou's lemma to
	\eqref{eq:exact-stopped-H2-moments}
	gives \eqref{eq:exact-H2-moments}.
	The same argument applied to \eqref{eq:exact-energy-moments}
	and \eqref{eq:exact-polynomial-moments} yields their global counterparts.
\end{proof}


\subsection{Temporal increment estimates}
\label{subsec:exact-temporal-regularity}

We now establish the temporal regularity estimates required in \eqref{eq:regularity-required}, by first recording a bound for the drift and diffusion coefficients
in \eqref{eq:error-Ito-equation} implied by the results established so far.

By \eqref{eq:exact-norm-invariance}, the definition \eqref{eq:lambda}, and
$H^2\hookrightarrow L^\infty$, we have
\begin{align*}
	\lambda_i(\bff u)
	&\leq\norm{\nabla u_i}{L^2}^2
	+\norm{V_i}{L^\infty}
	+\mu_i\norm{u_i}{L^\infty}^2
	+\sum_{\substack{j=1\\j\ne i}}^m
	\beta_{ij}\norm{u_j}{L^\infty}^2
	\leq C(1+\norm{\bff u}{H^2}^2).
\end{align*}
Consequently, the product rule,
$H^2\hookrightarrow L^\infty\cap W^{1,6}$,
and the expressions for $q_i$ and $\kappa_i$
give
\begin{align*}
	\norm{\mathscr F(\bff u)}{H^1} + \norm{\bff q(\bff u)}{H^2}
	&\leq C\left(
	1+\sum_{i=1}^m\lambda_i(\bff u)
	+\norm{\bff u}{L^\infty}^2
	\right)\norm{\bff u}{H^2} + C\norm{\bff u}{H^2}
	\leq C\bigl(1+\norm{\bff u}{H^2}^3\bigr).
\end{align*}
Applying \eqref{eq:exact-H2-moments}
with sufficiently high moment exponents,
we obtain, for every $r\geq2$,
\begin{equation}\label{eq:exact-sup-forcing}
	\mathbb E\left[
	\sup_{t\in[0,T]}
	\left(
	\norm{\mathscr F(\bff u(t))}{H^1}^r
	+\norm{\bff q(\bff u(t))}{H^2}^r
	\right)
	\right]\leq C_r.
\end{equation}

\begin{proposition}\label{pro:exact-time-regularity}
	Let $\theta$ be any stopping time with values in $[0,T]$. Then, for every $r\geq1$
	and $0\leq s\leq t\leq T$,
	\begin{equation}\label{eq:exact-stopped-increments}
		\mathbb E\left[
		\norm{\bff u(t\wedge\theta)
			-\bff u(s\wedge\theta)}{H^1}^{2r}
		\right]\leq C_r|t-s|^r.
	\end{equation}
	Moreover, for the uniform partition
	$t_n=n\tau$, where $\tau=T/N$,
	\begin{equation}\label{eq:exact-integrated-time-regularity}
			\mathbb E\Biggl[
			\Biggl(
			\sum_{n=0}^{N-1}\int_{t_n}^{t_{n+1}}
			\Bigl(
			\norm{\bff u(t\wedge\theta)
				-\bff u(t_n\wedge\theta)}{H^1}^2
				+
			\norm{\bff u(t_{n+1}\wedge\theta)
				-\bff u(t\wedge\theta)}{H^1}^2
			\Bigr)\,\dt
			\Biggr)^r
			\Biggr]\leq C_r\tau^r.
	\end{equation}
	If $\bff g=0$, then the right-hand side of
	\eqref{eq:exact-integrated-time-regularity}
	improves to $C_r\tau^{2r}$.
	
	Finally, for every $\delta\in(0,1/2)$
	and $r\geq2$,
	\begin{equation}\label{eq:exact-holder-moments}
		\mathbb E\left[
		\norm{\bff u}{
			C^{1/2-\delta}([0,T];(H_0^1)^m)}^r
		\right]\leq C_{r,\delta}.
	\end{equation}
	All constants are independent of $\theta$,
	$N$, and $\tau$. 
\end{proposition}

\begin{proof}
	By \eqref{eq:exact-pathwise-regularity},
	we have $A\bff u\in L^2(0,T;(H_0^1)^m)$
	almost surely.
	Thus, \eqref{eq:exact-H2-moments} and \eqref{eq:exact-sup-forcing} imply,
	for every $r\geq 2$,
	\begin{align}
		&\mathbb E\left[
		\left(\int_0^T
		\norm{-A\bff u+\mathscr F(\bff u)}{H^1}^2\,\dt
		\right)^r
		+\sup_{t\in[0,T]}
		\norm{\bff q(\bff u(t))}{H^1}^{2r}
		\right]
		\notag\\
		&\quad\leq
		C_r\mathbb E\left[
		\left(\int_0^T
		\norm{A^{3/2}\bff u}{L^2}^2\,\dt
		\right)^r
		+\sup_{t\in[0,T]}
		\left(
		\norm{\mathscr F(\bff u(t))}{H^1}^{2r}
		+\norm{\bff q(\bff u(t))}{H^2}^{2r}
		\right)
		\right]
		\leq C_r.
		\label{eq:exact-drift-noise-H1-moments}
	\end{align}
	For $1\leq r<2$, the same estimate
	follows by Jensen's inequality.
	
	By \eqref{eq:error-Ito-equation},
	the solution satisfies the integral equation
	in $(H_0^1)^m$. For any stopping time
	$\theta\leq T$ and $0\leq s\leq t\leq T$, we can write
	\begin{align*}
		&\bff u(t\wedge\theta)-\bff u(s\wedge\theta)
		=
		\int_s^t\mathbf1_{\{a\leq\theta\}}
		\bigl(-A\bff u(a)+\mathscr F(\bff u(a))\bigr)\,\mathrm da
		+\int_s^t\mathbf1_{\{a\leq\theta\}}
		\bff q(\bff u(a))\,\mathrm d\bff W(a).
	\end{align*}
	Applying Cauchy--Schwarz inequality to the deterministic
	integral and the Burkholder--Davis--Gundy inequality to the stochastic integral,
	we obtain
	\begin{align*}
		&\mathbb E\left[
		\norm{\bff u(t\wedge\theta)
			-\bff u(s\wedge\theta)}{H^1}^{2r}
		\right]
		\\
		&\quad\leq
		C_r(t-s)^r\mathbb E\left[
		\left(\int_s^t
		\norm{-A\bff u+\mathscr F(\bff u)}{H^1}^2
		\,\mathrm da\right)^r
		\right]
		+
		C_r\mathbb E\left[
		\left(\int_s^t
		\norm{\bff q(\bff u(a))}{H^1}^2\,\mathrm da
		\right)^r
		\right]\\
		&\quad\leq
		C_r(t-s)^r\mathbb E\left[
		\left(\int_0^T
		\norm{-A\bff u+\mathscr F(\bff u)}{H^1}^2\,\dt
		\right)^r
		+\sup_{a\in[0,T]}
		\norm{\bff q(\bff u(a))}{H^1}^{2r}
		\right]\\
		&\quad\leq C_r(t-s)^r,
	\end{align*}
	where the last inequality follows from \eqref{eq:exact-drift-noise-H1-moments}.
	This proves \eqref{eq:exact-stopped-increments}.
	
	Next, applying Minkowski's integral inequality and \eqref{eq:exact-stopped-increments}
	to both endpoint increments gives
	\begin{align*}
		&\Biggl(\mathbb E\Biggl[
		\Biggl(
		\sum_{n=0}^{N-1}\int_{t_n}^{t_{n+1}}
		\Bigl(
		\norm{\bff u(t\wedge\theta)
			-\bff u(t_n\wedge\theta)}{H^1}^2
		+
		\norm{\bff u(t_{n+1}\wedge\theta)
			-\bff u(t\wedge\theta)}{H^1}^2
		\Bigr)\,\dt
		\Biggr)^r
		\Biggr]\Biggr)^{1/r}\\
		&\quad\leq
		C_r\sum_{n=0}^{N-1}\int_{t_n}^{t_{n+1}}
		\left((t-t_n)+(t_{n+1}-t)\right)\,\dt
		=C_rT\tau.
	\end{align*}
	Raising this inequality to the power $r$
	proves \eqref{eq:exact-integrated-time-regularity}.
	
	If $\bff g=0$, then $\bff q=\bff\kappa=0$,
	and $\partial_t\bff u=-A\bff u+\mathscr F(\bff u)
	\in L^2(0,T;(H_0^1)^m)$ a.s.
	For either endpoint $b\in\{t_n,t_{n+1}\}$, the Cauchy--Schwarz inequality gives
	\[
	\norm{\bff u(t\wedge\theta)
		-\bff u(b\wedge\theta)}{H^1}^2
	\leq |t-b|\int_{t_n}^{t_{n+1}}
	\norm{\partial_t\bff u(s)}{H^1}^2 \ds.
	\]
	Integrating over each time interval
	and summing over $n=0,\ldots,N-1$,
	we obtain, pathwise,
	\begin{align*}
		&\sum_{n=0}^{N-1}\int_{t_n}^{t_{n+1}}
		\Bigl(
		\norm{\bff u(t\wedge\theta)
			-\bff u(t_n\wedge\theta)}{H^1}^2
		+\norm{\bff u(t_{n+1}\wedge\theta)
			-\bff u(t\wedge\theta)}{H^1}^2
		\Bigr)\,\dt
		\leq\tau^2\int_0^T
		\norm{\partial_t\bff u}{H^1}^2\,\dt.
	\end{align*}
	Taking the $r$-th moment and applying
	\eqref{eq:exact-drift-noise-H1-moments}
	proves the sharper bound $C_r\tau^{2r}$.
	
	Finally, we prove \eqref{eq:exact-holder-moments}.
	Fix $r\geq2$ and $\delta\in(0,1/2)$.
	Choose an even integer
	$\ell>\max\{r,4,2/\delta\}$ and
	$\sigma\in(0,1/2)$ such that
	$\sigma-1/\ell>1/2-\delta$.
	By \eqref{eq:exact-stopped-increments}
	with $\theta=T$ and exponent $\ell/2$,
	we obtain
	\begin{align*}
		\mathbb E\left[
		\int_0^T\int_0^T
		\frac{\norm{\bff u(t)-\bff u(s)}{H^1}^{\ell}}
		{|t-s|^{1+\sigma\ell}}\,\ds\,\dt
		\right]
		\leq
		C_\ell\int_0^T\int_0^T
		|t-s|^{(1/2-\sigma)\ell-1}\,\ds\,\dt
		\leq C_{\ell,\sigma,T},
	\end{align*}
	since $\sigma<1/2$.
	Moreover, \eqref{eq:exact-max-energy-moment}
	and \eqref{eq:exact-energy-basic-bounds} give
	\[
	\mathbb E\left[
	\int_0^T\norm{\bff u(t)}{H^1}^{\ell}\,\dt
	\right]
	\leq CT\mathbb E\left[
	\sup_{t\in[0,T]}
	(1+\mathcal E(\bff u(t)))^{\ell/2}
	\right]\leq C_\ell.
	\]
	Consequently,
	\[
	\mathbb E\left[
	\norm{\bff u}{
		W^{\sigma,\ell}(0,T;(H_0^1)^m)}^\ell
	\right]\leq C_{\ell,\sigma,T}.
	\]
	By the fractional Sobolev embedding $W^{\sigma,\ell}(0,T;(H_0^1)^m)
	\hookrightarrow C^{1/2-\delta}([0,T];(H_0^1)^m)$
	and Jensen's inequality, we conclude that
	\[
	\mathbb E\left[
	\norm{\bff u}{
		C^{1/2-\delta}([0,T];(H_0^1)^m)}^r
	\right]
	\leq C_{r,\delta}
	\left(
	\mathbb E\left[
	\norm{\bff u}{
		W^{\sigma,\ell}(0,T;(H_0^1)^m)}^\ell
	\right]
	\right)^{r/\ell}
	\leq C_{r,\delta}.
	\]
	This establishes \eqref{eq:exact-holder-moments}, thus completing the proof of the proposition.
\end{proof}

\subsection{Non-negativity for projected linear multiplicative noise}
\label{subsec:exact-nonnegativity}

In this last section, we conclude with the preservation of non-negativity
for the exact solution.

\begin{proposition}[Preservation of nonnegativity]
	\label{pro:exact-nonnegativity}
	Let $\bff u$ be an adapted global solution of
	\eqref{eq:error-Ito-equation} satisfying
	\[
	\bff u\in C\bigl([0,T];(H_0^1)^m\bigr)
	\cap L^2\bigl(0,T;\D(A)^m\bigr)
	\qquad\text{a.s.},
	\]
	and $\norm{u_i(t)}{L^2}=1$ for every
	$i=1,\ldots,m$ and $t\in[0,T]$, a.s.
	If $u_{i,0}\geq0$ a.e. in $\mathcal O$
	for all $i=1,\ldots,m$, then for all $i=1,\ldots,m$ and $t\in[0,T]$,
	\begin{equation}\label{eq:exact-nonnegative}
		u_i(t)\geq0\quad\text{almost everywhere in }\mathcal O,
		\qquad\text{a.s.}
	\end{equation}
\end{proposition}

\begin{proof}
	For $i\in\{1,\ldots,m\}$, write
	$u_i^-:=\max\{-u_i,0\}$.
	Recall the componentwise equation
	\eqref{eq:intro-spde}, its It\^o formulation
	\eqref{eq:error-Ito-equation}--\eqref{eq:F-u},
	and the definitions \eqref{eq:lambda}--\eqref{eq:kappa}.
	Both the reaction drift and the noise coefficient are pointwise multiples
	of $u_i$. We prove non-negativity by estimating
	$\bnorm{u_i^-}{L^2}^2$.
	
	For $K>\norm{\bff u_0}{H^1}$, define
	\[
	\theta_K^{(1)}:=
	\inf\left\{
	t\in[0,T]:\norm{\bff u(t)}{H^1}\geq K
	\right\}\wedge T,
	\]
	where $\inf\varnothing=+\infty$.
	By \eqref{eq:lambda}, the unit component norm constraints, and $H_0^1\hookrightarrow L^4$, we have
	\[
	0\leq\lambda_i(\bff u)
	\leq C\left(1+\norm{\bff u}{H^1}^4\right)
	\leq C_K
	\qquad\text{on }\bigl[0,\theta_K^{(1)}\bigr].
	\]
	
	Since $r\mapsto(r^-)^2$ is not twice
	continuously differentiable, we first
	regularize it to justify the It\^o formula.
	For $\epsilon>0$, choose
	$\varphi_\epsilon\in C^\infty(\mathbb R)$
	such that
	\[
	\varphi_\epsilon(0)=\varphi_\epsilon'(0)=0,
	\qquad 0\leq\varphi_\epsilon''\leq2,
	\qquad
	\varphi_\epsilon''(r)=
	\begin{cases}
		2,&r\leq-\epsilon,\\
		0,&r\geq0.
	\end{cases}
	\]
	These functions can be chosen to satisfy
	\begin{align*}
		0\leq\varphi_\epsilon(r)\leq(r^-)^2, \qquad 
		|\varphi_\epsilon'(r)|\leq 2r^-, \qquad  
		0\leq(r^-)^2-\varphi_\epsilon(r) \leq 2\epsilon r^-, \qquad 
		\varphi_\epsilon'(r) \longrightarrow
		2r\mathbf1_{\{r<0\}}.
	\end{align*}
	For fixed $\epsilon>0$, the functional
	$v\mapsto\int_{\mathcal O}\varphi_\epsilon(v)\,\dx$
	is twice continuously Fr\'echet differentiable
	on $H_0^1$, with derivatives
	\[
	\int_{\mathcal O}\varphi_\epsilon'(v)z\,\dx,
	\qquad \text{and }\;
	\int_{\mathcal O}\varphi_\epsilon''(v)z_1z_2\,\dx.
	\]
	Indeed, the boundedness of
	$\varphi_\epsilon'''$ and the embedding
	$H_0^1\hookrightarrow L^3$ give
	\begin{align*}
		\left|
		\int_{\mathcal O}
		\left(\varphi_\epsilon''(v)-\varphi_\epsilon''(w)\right)
		z_1z_2\,\dx
		\right|
		\leq C_\epsilon
		\norm{v-w}{L^3}\norm{z_1}{L^3}\norm{z_2}{L^3}
		\leq C_\epsilon
		\norm{v-w}{H^1}\norm{z_1}{H^1}\norm{z_2}{H^1}.
	\end{align*}
	
	Under the assumed regularity, the drift
	$-Au_i+\mathscr F_i(\bff u)$ belongs to $L^2(0,T;L^2)$ almost surely, but need not
	be $H_0^1$-valued. To justify the It\^o formula,
	we therefore apply it first to the spatially regularized process
	$\mathcal J_\delta u_i(\cdot\wedge\theta_K^{(1)})$, where $\mathcal J_\delta \coloneq (I+\delta A)^{-1}$.
	For fixed $\delta>0$, the regularized drift and diffusion are $H_0^1$-valued.
	Moreover, as $\delta\downarrow0$,
	\[
	\mathcal J_\delta u_i\longrightarrow u_i
	\quad\text{in }C\bigl([0,T];H_0^1\bigr)
	\cap L^2\bigl(0,T;\D(A)\bigr)
	\qquad\text{a.s.}
	\]
	The drift pairings converge by the strong
	convergence of $\mathcal J_\delta$ on $L^2$, while the quadratic-variation terms converge
	by the boundedness and continuity of $\varphi_\epsilon''$.
	The stochastic integrals converge by the Burkholder--Davis--Gundy inequality,
	using $\norm{q_i(u_i)}{L^2}\leq C$.
	Thus, the regularized It\^o formula is valid for $u_i$ up to $\theta_K^{(1)}$.
	
	Since $\varphi_\epsilon'(0)=0$,
	we have $\varphi_\epsilon'(u_i)\in H_0^1$,
	and integration by parts gives
	\[
	-\inpro{Au_i}{\varphi_\epsilon'(u_i)}
	=-\int_{\mathcal O}
	\varphi_\epsilon''(u_i)|\nabla u_i|^2\,\dx.
	\]
	Applying the It\^o formula and using
	$\varphi_\epsilon(u_{i,0})=0$, we obtain
	\begin{equation}\label{eq:regularized-negative-part-Ito}
			\int_{\mathcal O}
			\varphi_\epsilon(u_i(t\wedge\theta_K^{(1)}))\,\dx
			+\int_0^{t\wedge\theta_K^{(1)}}\int_{\mathcal O}
			\varphi_\epsilon''(u_i)|\nabla u_i|^2\,\dx\,\ds
			=I_{1,\epsilon}(t)
			+I_{2,\epsilon}(t)+I_{3,\epsilon}(t),
	\end{equation}
	where
	\begin{align*}
		I_{1,\epsilon}(t)
		&:=\int_0^{t\wedge\theta_K^{(1)}}
		\inpro{\varphi_\epsilon'(u_i)}{\mathscr F_i(\bff u)}\,\ds,\\
		I_{2,\epsilon}(t)
		&:=\frac12\int_0^{t\wedge\theta_K^{(1)}}
		\int_{\mathcal O}
		\varphi_\epsilon''(u_i)q_i(u_i)^2\,\dx\,\ds,\\
		I_{3,\epsilon}(t)
		&:=\int_0^{t\wedge\theta_K^{(1)}}
		\left(\int_{\mathcal O}
		\varphi_\epsilon'(u_i)q_i(u_i)\,\dx\right)
		\mathrm dW^i.
	\end{align*}
	
	We now let $\epsilon\downarrow0$ in \eqref{eq:regularized-negative-part-Ito}.
	By the approximation properties of
	$\varphi_\epsilon$ and the unit component norms, we have
	\[
	\sup_{t\in \bigl[0,\theta_K^{(1)}\bigr]}
	\left|
	\int_{\mathcal O}\varphi_\epsilon(u_i(t))\,\dx
	-\norm{u_i^-(t)}{L^2}^2
	\right|
	\leq 2\epsilon|\mathcal O|^{1/2}.
	\]
	Moreover, the Sobolev chain rule and the dominated convergence theorem give
	\[
	\int_0^{t\wedge\theta_K^{(1)}}\int_{\mathcal O}
	\varphi_\epsilon''(u_i)|\nabla u_i|^2\,\dx\,\ds
	\longrightarrow
	2\int_0^{t\wedge\theta_K^{(1)}}
	\norm{\nabla u_i^-}{L^2}^2\,\ds.
	\]
	
	For $I_{1,\epsilon}(t)$, by noting
	\eqref{eq:F-u}, and using the facts that
	$\lambda_i(\bff u)\leq C_K$ and
	$|\varphi_\epsilon'(u_i)|\leq2|u_i|$, we have
	\[
	|I_{1,\epsilon}(t)|
	\leq C_K\int_0^{t\wedge\theta_K^{(1)}}
	\int_{\mathcal O}
	\left(
	|u_i|^2+|u_i|^4
	+\sum_{\substack{j=1\\j\ne i}}^m u_i^2u_j^2
	\right)\,\dx\,\ds<\infty,
	\]
	where the integrability follows from
	$\bff u\in C([0,T];(H_0^1)^m)$ and $H_0^1\hookrightarrow L^4$.
	Since $\varphi_\epsilon'(u_i)u_i
	\to2(u_i^-)^2$, the dominated convergence theorem yields
	\begin{align*}
		I_{1,\epsilon}(t)\longrightarrow
		2\int_0^{t\wedge\theta_K^{(1)}}
		\int_{\mathcal O}
		\left(
		\lambda_i(\bff u)-V_i-\mu_i u_i^2
		-\sum_{\substack{j=1\\j\ne i}}^m\beta_{ij}u_j^2
		+\frac12(g_i-c_i(u_i))^2
		-\norm{q_i(u_i)}{L^2}^2
		\right)(u_i^-)^2\,\dx\,\ds.
	\end{align*}
	Similarly, since $0\leq\varphi_\epsilon''\leq2$
	and $|q_i(u_i)|\leq C|u_i|$, we obtain
	\[
	|I_{2,\epsilon}(t)|
	\leq C\int_0^{t\wedge\theta_K^{(1)}}
	\norm{u_i}{L^2}^2\,\ds\leq CT,
	\]
	and again, dominated convergence gives
	\[
	I_{2,\epsilon}(t)\longrightarrow
	\int_0^{t\wedge\theta_K^{(1)}}
	\int_{\mathcal O}
	(g_i-c_i(u_i))^2(u_i^-)^2\,\dx\,\ds.
	\]
	
	Finally, by noting \eqref{eq:q}, we get
	$|\varphi_\epsilon'(u_i)q_i(u_i)| \leq C|u_i|^2$.
	Hence, the dominated convergence theorem and the
	Burkholder--Davis--Gundy inequality imply
	\[
	I_{3,\epsilon}\longrightarrow
	2\int_0^{\cdot\wedge\theta_K^{(1)}}
	\left(\int_{\mathcal O}
	(g_i-c_i(u_i))(u_i^-)^2\,\dx\right)
	\mathrm dW^i
	\quad\text{in }L^2(\Omega;C([0,T])).
	\]
	
	Combining these limits in
	\eqref{eq:regularized-negative-part-Ito},
	we obtain
	\begin{align}\label{eq:negative-part-Ito}
			&\norm{u_i^-(t\wedge\theta_K^{(1)})}{L^2}^2
			+2\int_0^{t\wedge\theta_K^{(1)}}
			\norm{\nabla u_i^-}{L^2}^2\,\ds
			\nonumber\\
			&\quad=
			2\int_0^{t\wedge\theta_K^{(1)}}\int_{\mathcal O}
			\left(
			\lambda_i(\bff u)-V_i-\mu_i u_i^2
			-\sum_{\substack{j=1\\j\ne i}}^m\beta_{ij}u_j^2
			+(g_i-c_i(u_i))^2-\norm{q_i(u_i)}{L^2}^2
			\right)(u_i^-)^2\,\dx\,\ds
			\nonumber\\
			&\qquad+
			2\int_0^{t\wedge\theta_K^{(1)}}
			\left(\int_{\mathcal O}
			(g_i-c_i(u_i))(u_i^-)^2\,\dx\right)
			\mathrm dW^i.
	\end{align}
	
	Since $V_i,\mu_i,\beta_{ij}\geq 0$, their contributions, together with
	$-\norm{q_i(u_i)}{L^2}^2$, are non-positive.
	Moreover, we have
	\[
	\lambda_i(\bff u)\leq C_K,
	\qquad
	|g_i-c_i(u_i)|\leq2\norm{g_i}{L^\infty}
	\quad\text{on } \bigl[0,\theta_K^{(1)} \bigr].
	\]
	Note that the stochastic integral in \eqref{eq:negative-part-Ito} has zero
	expectation. Taking expectations in \eqref{eq:negative-part-Ito} and dropping the non-negative gradient term, we obtain
	\begin{align*}
		\mathbb E\left[
		\norm{u_i^-(t\wedge\theta_K^{(1)})}{L^2}^2
		\right]
		&\leq
		C_K\int_0^t\mathbb E\left[
		\mathbf1_{\{s\leq\theta_K^{(1)}\}}
		\norm{u_i^-(s)}{L^2}^2
		\right]\,\ds\\
		&\leq
		C_K\int_0^t\mathbb E\left[
		\norm{u_i^-(s\wedge\theta_K^{(1)})}{L^2}^2
		\right]\,\ds.
	\end{align*}
	Therefore, by the Gronwall inequality, we infer that for all $t\in [0,T]$,
	\[
	\mathbb E\left[
	\norm{u_i^-(t\wedge\theta_K^{(1)})}{L^2}^2
	\right]=0.
	\]
	Applying this conclusion at rational times
	and using the continuity of $u_i$ in $L^2$,
	we obtain $u_i(t)\geq0$ a.e. in $\mathcal O$ for every
	$t\in \bigl[0,\theta_K^{(1)}\bigr]$, almost surely.
	
	Finally, since $\bff u\in C\bigl([0,T];(H_0^1)^m\bigr)$, we have $\theta_K^{(1)}=T$ for all
	sufficiently large $K$, almost surely. Taking the intersection over a countable
	increasing sequence of $K$ and the finitely many components proves \eqref{eq:exact-nonnegative}.
\end{proof}

\begin{remark}[Weaker initial regularity]
	The regularity required in Proposition~\ref{pro:exact-nonnegativity}
	can also be established for deterministic initial data
	$\bff u_0\in(H_0^1)^m$ satisfying
	$\norm{u_{i,0}}{L^2}=1$ for all $i=1,\ldots,m$.
	Indeed, by the embedding $H_0^1\hookrightarrow L^6$ and the definitions
	\eqref{eq:lambda}--\eqref{eq:F-u},
	$\mathscr F$ and $\bff q$ are locally Lipschitz
	from $(H_0^1)^m$ into $(L^2)^m$ and
	$(H_0^1)^m$, respectively.
	The cut-off and semigroup argument of Lemma~\ref{lem:exact-local-regularity}
	thus extends to local solutions in $(H_0^1)^m$.
	
	To obtain global existence, approximate $\bff u_0$
	in $(H_0^1)^m$ by normalized initial data in $\D(A)^m$. The energy and integrated $H^2$-estimates
	in \eqref{eq:exact-energy-moments} are uniform for these approximations, since their initial
	energies remain bounded.
	Together with local $H_0^1$-stability and localization, these estimates yield a unique
	global solution satisfying
	\[
	\bff u\in C\bigl([0,T];(H_0^1)^m\bigr)
	\cap L^2\bigl(0,T;\D(A)^m\bigr)
	\qquad\text{a.s.}
	\]
	The componentwise $L^2$-constraints are preserved,
	so Proposition~\ref{pro:exact-nonnegativity}
	applies whenever the initial components are nonnegative.
\end{remark}


\section{Auxiliary estimates for discrete quantities}\label{sec:aux-est}

In this section, we collect auxiliary estimates for finite element functions which are useful in the numerical analysis. The operators and spaces used were defined in Section~\ref{subsec:finite-elements}. The norms and estimates below apply to vectors by summing the component estimates.

\begin{lemma}\label{lem:discrete-elliptic}
	The following estimates hold uniformly in $h$:
	\begin{alignat}{2}
		\norm{v_h}{L^\infty}+\norm{\nabla v_h}{L^6}
		&\leq C\norm{A_hv_h}{L^2},
		&&\qquad \forall v_h\in\mathcal V_h,
		\label{eq:discrete-elliptic}
		\\
		\norm{v_h}{L^\infty}
		&\leq C\norm{v_h}{L^2}^{1-d/4}\norm{A_hv_h}{L^2}^{d/4},
		&&\qquad \forall v_h\in\mathcal V_h,
		\label{eq:discrete-Agmon}
		\\
		\norm{A_h\Pi_hv}{L^2}&\leq C\norm{v}{H^2},
		&&\qquad \forall v\in\D(A),
		\label{eq:Ah-Ph-stability}
		\\
		\norm{v-R_hv}{L^\infty}&\leq Ch^{2-d/2}\norm{v}{H^2},
		&&\qquad \forall v\in\D(A).
		\label{eq:Ritz-Linfty-error}
	\end{alignat}
\end{lemma}

\begin{proof}
	For $v_h\in\mathcal V_h$, let $v$ be its elliptic reconstruction defined by $Av=A_hv_h$. Then, $R_hv=v_h$ and
	$\norm{v}{H^2}\leq C\norm{A_hv_h}{L^2}$. By interpolation inequalities, the inverse
	estimates, and \eqref{eq:Ritz-approximation}, we have
	\begin{align*}
		\norm{v_h-v}{L^\infty}
		&\leq\norm{I_hv-v}{L^\infty}
		+Ch^{-d/2}\norm{R_hv-I_hv}{L^2}
		\leq Ch^{2-d/2}\norm{v}{H^2},\\
		\norm{\nabla v_h}{L^6}
		&\leq\norm{\nabla I_hv}{L^6}
		+Ch^{-d/3}\norm{\nabla(R_hv-I_hv)}{L^2}
		\leq C\norm{v}{H^2}.
	\end{align*}
	Together with \eqref{eq:H2-embedding}, this proves
	\eqref{eq:discrete-elliptic}; the first line also proves
	\eqref{eq:Ritz-Linfty-error} for arbitrary $v\in\D(A)$.
	Furthermore, by the inverse estimate $\norm{A_hv_h}{L^2}\leq Ch^{-2}\norm{v_h}{L^2}$ and \eqref{eq:Ritz-approximation}, we obtain
	\begin{align*}
		\norm{v_h}{L^\infty}
		&\leq C\norm{v}{L^2}^{1-d/4}\norm{v}{H^2}^{d/4}
		+Ch^{2-d/2}\norm{A_hv_h}{L^2}\\
		&\leq C\norm{v_h}{L^2}^{1-d/4}\norm{A_hv_h}{L^2}^{d/4}
		+C\bigl(h^2\norm{A_hv_h}{L^2}\bigr)^{1-d/4}
		\norm{A_hv_h}{L^2}^{d/4}\\
		&\leq C\norm{v_h}{L^2}^{1-d/4}\norm{A_hv_h}{L^2}^{d/4},
	\end{align*}
	which proves \eqref{eq:discrete-Agmon}. Finally, by writing $A_h\Pi_h v = \Pi_h Av+ (A_h\Pi_h v-\Pi_h Av)$, we have
	\begin{align*}
		\norm{A_h\Pi_hv}{L^2}
		&\leq\norm{\Pi_hAv}{L^2}
		+Ch^{-2}\norm{\Pi_hv-R_hv}{L^2}
		\leq C\norm{v}{H^2},
	\end{align*}
	thus proving \eqref{eq:Ah-Ph-stability}.
\end{proof}

\begin{lemma}[Discrete multiplication by a smooth profile]
	\label{lem:discrete-noise-multiplier}
	Let $g_i\in W^{2,\infty}(\mathcal O)$ and define the linear map
	$\mathscr G_{i,h}v_h:=\Pi_h(g_iv_h)$ on $\mathcal V_h$. For
	$k\in\{0,1,2\}$, where the zeroth power is the identity, one has
	\begin{equation}\label{eq:noise-multiplier-stability}
		\begin{aligned}
			\norm{\mathscr G_{i,h}^kv_h}{H^s}&\leq C\norm{v_h}{H^s},\qquad s\in \{0,1\},
			\\
			\norm{A_h\mathscr G_{i,h}^kv_h}{L^2}&\leq C\norm{A_hv_h}{L^2}.
		\end{aligned}
	\end{equation}
	For $u\in\D(A)$,
	\begin{equation}\label{eq:noise-multiplier-consistency}
		\norm{\mathscr G_{i,h}^kv_h-\Pi_h(g_i^ku)}{L^2}
		\leq C\left(\norm{v_h-u}{L^2}+h^2\norm{u}{H^2}\right).
	\end{equation}
	For $i,j\in\{1,\ldots,m\}$, $k,\ell\in\{0,1,2\}$, and
	$v_h,z_h\in\mathcal V_h$, one also has
	\begin{equation}\label{eq:noise-multiplier-product}
		\norm{(\mathscr G_{i,h}^kv_h)(\mathscr G_{j,h}^\ell z_h)}{L^2}
		\leq C\Bigl(
		\norm{v_hz_h}{L^2}
		+\norm{v_h}{L^2}\norm{z_h}{H^1}
		+\norm{z_h}{L^2}\norm{v_h}{H^1}
		+\norm{v_h}{L^2}\norm{z_h}{L^2}\Bigr).
	\end{equation}
	All constants are independent of $h<1$.
\end{lemma}
\begin{proof}
	We first establish the three stability estimates. By the $L^2$
	contractivity and the $H^1$ stability of $\Pi_h$, we have
	\begin{align*}
		\norm{\mathscr G_{i,h}v_h}{L^2}
		&\leq\norm{g_iv_h}{L^2}
		\leq\norm{g_i}{L^\infty}\norm{v_h}{L^2},\\
		\norm{\mathscr G_{i,h}v_h}{H^1}
		&\leq C\norm{g_iv_h}{H^1}
		\leq C\norm{g_i}{W^{1,\infty}}\norm{v_h}{H^1}.
	\end{align*}
	Applying these inequalities twice gives the assertions for $k=2$;
	the case $k=0$ is immediate.
	
	For the discrete $H^2$ estimate, let $z\in\D(A)$ solve
	$Az=A_hv_h$. Then $R_hz=v_h$, while
	\eqref{eq:elliptic-regularity} and \eqref{eq:Ritz-approximation} give
	\[
	\norm{z}{H^2}\leq C\norm{A_hv_h}{L^2},
	\qquad
	\norm{z-v_h}{L^2}\leq Ch^2\norm{A_hv_h}{L^2}.
	\]
	The product $g_i z$ belongs to $\D(A)$ and satisfies
	$\norm{g_i z}{H^2}\leq C\norm{g_i}{W^{2,\infty}}\norm{z}{H^2}$.
	Consequently, by \eqref{eq:Ah-Ph-stability}, the inverse estimate
	$\norm{A_h\phi_h}{L^2}\leq Ch^{-2}\norm{\phi_h}{L^2}$,
	and $L^2$-stability of $\Pi_h$,
	\begin{align*}
		\norm{A_h\mathscr G_{i,h}v_h}{L^2}
		&\leq\norm{A_h\Pi_h(g_i z)}{L^2}
		+\norm{A_h\Pi_h(g_i(v_h-z))}{L^2}\\
		&\leq C\norm{g_i z}{H^2}
		+Ch^{-2}\norm{g_i(v_h-z)}{L^2}\\
		&\leq C\norm{z}{H^2}
		+Ch^{-2}\norm{v_h-z}{L^2}
		\leq C\norm{A_hv_h}{L^2}.
	\end{align*}
	We apply this inequality to $\mathscr G_{i,h}v_h\in\mathcal V_h$ to
	obtain the estimate for $k=2$. This proves
	\eqref{eq:noise-multiplier-stability}.
	
	For consistency with $k=0$, use
	$v_h-\Pi_hu=\Pi_h(v_h-u)$. For $k=1$, the defining formula gives
	\[
	\norm{\mathscr G_{i,h}v_h-\Pi_h(g_i u)}{L^2}
	=\norm{\Pi_h(g_i(v_h-u))}{L^2}
	\leq C\norm{v_h-u}{L^2}.
	\]
	For $k=2$, insert $\Pi_h(g_i u)$ to obtain the exact identity
	\begin{align*}
		\mathscr G_{i,h}^2v_h-\Pi_h(g_i^2u)
		&=\Pi_h\left[g_i\Pi_h(g_i(v_h-u))\right]+\Pi_h\left[g_i(\Pi_h(g_i u)-g_i u)\right].
	\end{align*}
	Since $g_i u\in\D(A)$, the stability and approximation properties of $\Pi_h$ give
	\begin{align*}
		\norm{\mathscr G_{i,h}^2v_h-\Pi_h(g_i^2u)}{L^2}
		&\leq C\norm{v_h-u}{L^2}
		+C\norm{\Pi_h(g_i u)-g_i u}{L^2}\\
		&\leq C\norm{v_h-u}{L^2}+Ch^2\norm{g_i u}{H^2}\\
		&\leq C\left(\norm{v_h-u}{L^2}+h^2\norm{u}{H^2}\right).
	\end{align*}
	This proves \eqref{eq:noise-multiplier-consistency}.
	
	It remains to prove the product estimate. This requires more than simply
	$L^p$ stability, because the energy controls the overlap of particular
	components rather than the product of their separate $L^4$ norms.
	For a Lipschitz function $g$ and $v_h\in\mathcal V_h$, nodal
	interpolation on an element $K$ gives
	\[
	g(x)v_h(x)-I_h(gv_h)(x)
	=\sum_{a\in\mathcal N(K)}\varphi_a(x)
	(g(x)-g(a))v_h(a),\qquad x\in K,
	\]
	where $\mathcal N(K)$ is the set of vertices of $K$ and $\varphi_a$
	are the corresponding affine basis functions. The bound
	$|g(x)-g(a)|\leq h\norm{\nabla g}{L^\infty(K)}$ and equivalence of
	polynomial and nodal norms on the reference simplex imply
	\[
	\norm{gv_h-I_h(gv_h)}{L^p(K)}
	\leq Ch\norm{g}{W^{1,\infty}}\norm{v_h}{L^p(K)},
	\qquad p\in\{2,\infty\}.
	\]
	Sum over the elements for $p=2$, or take their maximum for $p=\infty$.
	Since $v_h$ has zero boundary trace, $I_h(gv_h)\in\mathcal V_h$.
	Therefore
	\[
	\Pi_h(gv_h)-gv_h
	=\Pi_h(gv_h-I_h(gv_h))+(I_h(gv_h)-gv_h),
	\]
	and the $L^p$ stability of $\Pi_h$ yields
	\begin{equation}\label{eq:multiplier-superapproximation}
		\norm{\Pi_h(gv_h)-gv_h}{L^2}\leq Ch\norm{v_h}{L^2},
		\qquad
		\norm{\Pi_h(gv_h)-gv_h}{L^\infty}\leq Ch\norm{v_h}{L^\infty}.
	\end{equation}
	The constants here depend on $\norm{g}{W^{1,\infty}}$.
	
	These estimates apply to
	$\mathscr G_{i,h}^kv_h-g_i^kv_h$ for $k=0,1,2$.
	The first two cases follow directly. For $k=2$, write
	\[
	\mathscr G_{i,h}^2v_h-g_i^2v_h
	=\Pi_h\left[g_i(\Pi_h(g_i v_h)-g_i v_h)\right]
	+\Pi_h(g_i^2v_h)-g_i^2v_h.
	\]
	Using projection stability and
	\eqref{eq:multiplier-superapproximation} first with $g_i$ and then
	with $g_i^2$, we obtain
	\[
	\norm{\mathscr G_{i,h}^kv_h-g_i^kv_h}{L^p}
	\leq Ch\norm{v_h}{L^p},
	\qquad p\in\{2,\infty\},\quad k\in\{0,1,2\}.
	\]
	In the $L^\infty$ bound, apply the inverse estimate to $v_h$, first
	from $L^6$ and then from $L^2$, to obtain
	\begin{equation}\label{eq:multiplier-remainder-bounds}
		\begin{aligned}
			\norm{\mathscr G_{i,h}^kv_h-g_i^kv_h}{L^2}
			&\leq Ch\norm{v_h}{L^2},\\
			\norm{\mathscr G_{i,h}^kv_h-g_i^kv_h}{L^\infty}
			&\leq Ch^{1-d/6}\norm{v_h}{H^1},\\
			\norm{\mathscr G_{i,h}^kv_h-g_i^kv_h}{L^\infty}
			&\leq Ch^{1-d/2}\norm{v_h}{L^2}.
		\end{aligned}
	\end{equation}
	
	To estimate the product, insert
	$g_i^kv_h+(\mathscr G_{i,h}^kv_h-g_i^kv_h)$ and the analogous
	expression for component $j$. The leading term is bounded by
	$C\norm{v_hz_h}{L^2}$. The two terms containing one difference satisfy
	\begin{align*}
		\norm{g_i^kv_h(\mathscr G_{j,h}^\ell z_h-g_j^\ell z_h)}{L^2}
		&\leq C\norm{v_h}{L^2}
		\norm{\mathscr G_{j,h}^\ell z_h-g_j^\ell z_h}{L^\infty}
		\leq Ch^{1-d/6}\norm{v_h}{L^2}\norm{z_h}{H^1},\\
		\norm{g_j^\ell z_h(\mathscr G_{i,h}^kv_h-g_i^kv_h)}{L^2}
		&\leq Ch^{1-d/6}\norm{z_h}{L^2}\norm{v_h}{H^1}.
	\end{align*}
	For the term containing two differences, we use the last and first bounds
	in \eqref{eq:multiplier-remainder-bounds}, respectively:
	\begin{align*}
		\norm{(\mathscr G_{i,h}^kv_h-g_i^kv_h)
			(\mathscr G_{j,h}^\ell z_h-g_j^\ell z_h)}{L^2}
		&\leq
		\norm{\mathscr G_{i,h}^kv_h-g_i^kv_h}{L^\infty}
		\norm{\mathscr G_{j,h}^\ell z_h-g_j^\ell z_h}{L^2}
		\leq Ch^{2-d/2}\norm{v_h}{L^2}\norm{z_h}{L^2}.
	\end{align*}
	Since $1-d/6\geq0$ and $2-d/2>0$ for $d\leq3$, all powers of $h$
	on these right-hand sides are bounded for $h\leq1$. Adding these
	bounds proves \eqref{eq:noise-multiplier-product}.
\end{proof}


\bibliographystyle{amsplain-doi}

\newcommand{\noopsort}[1]{}\def\cprime{$'$}
\def\soft#1{\leavevmode\setbox0=\hbox{h}\dimen7=\ht0\advance \dimen7
	by-1ex\relax\if t#1\relax\rlap{\raise.6\dimen7
		\hbox{\kern.3ex\char'47}}#1\relax\else\if T#1\relax
	\rlap{\raise.5\dimen7\hbox{\kern1.3ex\char'47}}#1\relax \else\if
	d#1\relax\rlap{\raise.5\dimen7\hbox{\kern.9ex \char'47}}#1\relax\else\if
	D#1\relax\rlap{\raise.5\dimen7 \hbox{\kern1.4ex\char'47}}#1\relax\else\if
	l#1\relax \rlap{\raise.5\dimen7\hbox{\kern.4ex\char'47}}#1\relax \else\if
	L#1\relax\rlap{\raise.5\dimen7\hbox{\kern.7ex
			\char'47}}#1\relax\else\message{accent \string\soft \space #1 not
		defined!}#1\relax\fi\fi\fi\fi\fi\fi}
\providecommand{\bysame}{\leavevmode\hbox to3em{\hrulefill}\thinspace}
\providecommand{\MR}{\relax\ifhmode\unskip\space\fi MR }
\providecommand{\MRhref}[2]{%
	\href{http://www.ams.org/mathscinet-getitem?mr=#1}{#2}
}
\providecommand{\href}[2]{#2}

\end{document}